\documentclass{amsart}
\usepackage{graphicx} % Required for inserting images

\usepackage{amsmath,amssymb,amsfonts,amsthm,mathtools}
\usepackage{enumerate}
\usepackage{xcolor}
\usepackage[margin=2.5cm]{geometry}

\usepackage{tikz-cd}

\usepackage{tikz}
\usetikzlibrary{arrows.meta,decorations.markings}

\usepackage{array}
\usepackage{tabularx}
\newcolumntype{Y}{>{\centering\arraybackslash}X}

\usepackage{hyperref}
\hypersetup{
	colorlinks=true,
	linkcolor=blue,
	citecolor=red,
	filecolor=black,
	urlcolor=black,
}

\numberwithin{equation}{section}
\mathtoolsset{showonlyrefs}

\newtheorem{definition}{Definition}
\newtheorem{theorem}{Theorem}

\newtheorem{corollary}[definition]{Corollary}
\newtheorem{proposition}[definition]{Proposition}
\newtheorem{lemma}[definition]{Lemma}

\author{Isidro Benaroya} \address{Instituto de Ciencias Matem\'aticas, Consejo Superior de Investigaciones Cient\'\i ficas, 28049 Madrid, Spain}
\email{isidro.benaroya@icmat.es}

\author{Alberto Enciso} \address{Instituto de Ciencias Matem\'aticas, Consejo Superior de Investigaciones Cient\'\i ficas, 28049 Madrid, Spain}
\email{aenciso@icmat.es}

\author{Daniel Peralta-Salas} \address{Instituto de Ciencias Matem\'aticas, Consejo Superior de Investigaciones Cient\'\i ficas, 28049 Madrid, Spain}
\email{dperalta@icmat.es}

\title{Generic Anosov Flows are Kinematic Fast Dynamos}

\begin{document}

\begin{abstract}
    We prove that kinematic fast dynamos are $C^\infty$-generic among volume-preserving Anosov flows on closed 3-manifolds. The key idea is to use Pollicott-Ruelle resonances to derive a lower bound for the dynamo growth rate in terms of the periods and orientation signs of closed orbits. We also show that every contact or algebraic Anosov flow in this setting is a kinematic fast dynamo. Finally, we discuss some consequences for the geometry of the magnetic field in the limit of vanishing diffusivity.
\end{abstract}

\maketitle

\setcounter{tocdepth}{1}
\tableofcontents

\section{Introduction}\label{section:introduction}

Let $(M,g)$ be a compact, connected, orientable Riemannian 3-manifold without boundary. The motion of an incompressible fluid or plasma in $M$ is described by a vector field $X=X(t,\mathbf x)$ that is divergence-free, 
\begin{equation}\label{eq:incompressibility}
    \operatorname{div}_g X =0.
\end{equation}
The evolution of a magnetic field $B=B(t,\mathbf x)$ on $M$ under stretching by $X$ is given in the linear regime by the \textit{kinematic dynamo equations}:
\begin{equation}\label{eq:KFD}
    \begin{cases}
        \partial_t B = -\mathcal L_X B + \varepsilon \Delta B,\\
        \operatorname{div}_g B = 0.
    \end{cases}
\end{equation}
The Lie derivative $\mathcal L_X B$ corresponds to the transport of the magnetic field $B$ by the velocity field $X$ while diffusion is modeled using the Hodge Laplacian
\begin{equation}\label{eq:vectorlaplacian}
    \Delta B = \operatorname{grad}_g\operatorname{div}_gB-\operatorname{curl}_g\operatorname{curl}_g B.
\end{equation}
This choice ensures that any divergence-free initial condition remains divergence-free for all times (the metric or rough Laplacian need not preserve this constraint on manifolds with non-zero curvature). The parameter $\varepsilon\geq 0$ is the \textit{diffusivity} of the plasma. When it vanishes, the solution to \eqref{eq:KFD} is given by the pushforward of the initial condition under the time-dependent flow of the velocity field. This is the so-called \textit{Alfvén} or \textit{frozen-in} solution. The kinematic fast dynamo problem is concerned with the amplification of magnetic fields by $X$ in the case of arbitrarily low diffusivities. See, e.g., \cite[Problem 1994-28]{arnold_problems_2005} or \cite[Chapter V]{arnold_topological_2021}.

\begin{definition}\label{def:KFD}
    A field $X=X(t,\mathbf{x})$ is called a kinematic fast dynamo if there exist constants $\gamma,\varepsilon_0>0$ such that, for every
    $\varepsilon\in(0,\varepsilon_0]$, there is a non-zero,
    divergence-free initial field $B_0=B_0(\mathbf x)$ whose solution $B=B(t,\mathbf x)$ to \eqref{eq:KFD}
    satisfies
    \begin{equation}\label{eq:growthexponent}
        \| B\|_{L^2(M)}\geq e^{\gamma t}\|B_0\|_{L^2(M)}
    \end{equation}
    for all $t\geq0$. The dynamo growth rate $\gamma_0$ for the field $X$ is the supremum of the exponents $\gamma$ taken over all divergence-free initial conditions $B_0$.
\end{definition}

Recently, there have been many advances in the theory of kinematic fast dynamos, culminating in a full proof of the so-called kinematic fast dynamo conjecture for a smooth and autonomous flow on the 3-torus with the flat metric by Coti Zelati, Sorella and Villringer \cite{cotizelati_dynamo_2026}. The existence of a Lipschitz, time-independent kinematic fast dynamo in $\mathbb R^3$ was proved by the same authors in \cite{cotizelati_r3_2025}. We also highlight a previous result on $\mathbb T^3$ obtained by Rowan in \cite{rowan_subsequential_2025} for subsequential dynamos and the convex integration approach of Del Nin, Faraco, Lindberg and Mengual in \cite{delnin_dynamo_2026} for bounded domains with boundary conditions. Niebel's work~\cite{niebel_entropy_2026} shows that there are Lipschitz dynamos with zero topological entropy, in contrast to Klapper-Young's upper bound \cite{klapper_rigorous_1995} for the smooth case.

Our goal in this article is to study how \textit{Anosov} or \textit{hyperbolic flows} (see Section \ref{section:description}) relate to kinematic fast dynamos. We refer to \cite[Section 6]{childress_stretch_1995} for an introduction to hyperbolic flows in the dynamo context and \cite{childress_report_1990} for a historical discussion of the geometric aspects of the problem. Define the \textit{metric volume form}
\begin{equation}\label{eq:volumeform}
    \mu:=d\operatorname{vol}_g.
\end{equation}
The divergence-free constraint \eqref{eq:incompressibility} is equivalent to $\mathcal L_X\mu=0$, and so any field $X$ satisfying either condition is called \textit{volume-preserving}. Accordingly, we write
\begin{equation}\label{eq:anosovset}
    \mathcal A_\mu := \{ X\in C^\infty(M;TM): \mathcal L_X\mu =0,\;\text{$X$ is Anosov}\}.
\end{equation}
All throughout the text, fix an atlas and choice of $C^r$-norms on $M$.

\begin{theorem}\label{thm:main}
    Consider $X\in\mathcal A_\mu$.
    \begin{itemize}
        \item There exists a number $\Lambda_{\operatorname{tw}}=\Lambda_{\operatorname{tw}}(X)\geq 0$, depending only on the periods of the closed orbits of $X$ and their orientation signs, such that the dynamo growth rate of $X$ satisfies $\gamma_0\geq \Lambda_{\operatorname{tw}}(X)$.
        \item  Choose $\delta>0$ and an integer $k\geq 1$. There exist a diffeomorphism $\Phi:M\rightarrow M$ isotopic to the identity and a positive function $a\in C^\infty(M)$ such that $Y:=\Phi_\ast(X/a)\in\mathcal A_\mu$ satisfies $\Lambda_{\operatorname{tw}}(Y)>0$ with $\|X-Y\|_{C^k(M)}<\delta$. In particular, the field $Y$ is a kinematic fast dynamo.
    \end{itemize}
    Consequently, the set of kinematic fast dynamos is generic in $\mathcal A_\mu$ with the $C^\infty$-topology, meaning it contains an open and dense set (i.e. it has a nowhere dense complement). 
\end{theorem}

See \cite[Section 4.1.2]{childress_stretch_1995} and \cite{finn_steady_1991} for the physics perspective on whether fast dynamos are ``typical'' among fully chaotic flows. The function $a$ modifies the periods of the orbits of $X$ while the diffeomorphism $\Phi$ serves as a Moser-type correction accounting for the incompressibility constraint. This way, as a corollary, every volume-preserving Anosov flow is smoothly orbit-conjugate to a kinematic fast dynamo. There are two particular cases of Anosov flows that we can show are dynamos without first introducing a perturbation:

\begin{theorem}\label{thm:contact}
    Let $X\in\mathcal A_\mu$ be a contact or an algebraic Anosov field. Then $X$ is a kinematic fast dynamo.
\end{theorem}

The proof for the contact case uses Faure and Tsujii's \cite{faure_bands_2024,faure_weylfractal_2024} band description of the Ruelle spectrum. The statement for algebraic Anosov flows extends Vishik's discussion in \cite[Section 3]{vishik_magnetic_1989}. An important result coming from this case, presented in Proposition \ref{prop:suspensions}, is that every suspension of a volume-preserving Anosov diffeomorphism $f:\mathbb T^2\rightarrow \mathbb T^2$ with constant return time is a kinematic fast dynamo. This, in turn, provides a generalization of the classical cat-map construction of Arnold, Zeldovich, Ruzmaikin and Sokolov from \cite{arnold_magnetic_1981}, later reproduced in \cite[Section V.4.C]{arnold_topological_2021}.

\subsection*{Structure of the paper} In the next section we introduce the number $\Lambda_{\operatorname{tw}}$ and present two additional results that help explain how hyperbolic flows can generate kinematic fast dynamo action. Section \ref{section:preliminaries} gives some preliminaries on the theory of \textit{Pollicott-Ruelle resonances}, our main tool throughout the paper. In Section \ref{section:lowerbound} we prove the lower bound for the dynamo growth rate stated in Theorem \ref{thm:main}, which we then use in Section \ref{section:proofgenericity} to prove the $\mathcal A_\mu$-genericity assertion. Sections \ref{section:contact} and \ref{section:examples} treat the contact and algebraic cases of Theorem \ref{thm:contact}. Finally, in Sections \ref{section:upperbound} and \ref{section:additionalgeometry} we complete the proofs of the remaining statements from Section \ref{section:description}.

We collect the more technical proofs in Appendix \ref{section:appendixA}. From this point onward, the paper deals with the kinematic fast dynamo problem in terms of differential forms. Readers unfamiliar with this formulation may wish to consult Appendix \ref{section:appendixB}, where we explain its equivalence with the vector-field version of the problem. Some comments on distributions are also included therein.

\section{A description of hyperbolic dynamo mechanisms}\label{section:description}

One way to understand fast dynamo action is through the competition between \textit{stretching} and \textit{cancellation}. An Anosov flow stretches the magnetic field along its unstable direction, while diffusion can lead to cancellation between nearby portions of the field that point in opposite directions. In this section, we first discuss how the orientation signs of periodic orbits enter a lower bound for the dynamo growth rate. We then show how stretching is reflected in the alignment of growing magnetic eigenmodes with the unstable direction as the diffusivity vanishes.

\subsection{Negative orbit orientation induces growth cancellation} Let $X$ be a smooth vector field on the manifold $M$. We recall that $X$, or equivalently its flow $\varphi:\mathbb R\times M\rightarrow M$, is Anosov (or hyperbolic) if there exists a continuous, invariant splitting
\begin{equation}\label{eq:invariantbundles}
    TM=\mathbb RX\oplus E_s\oplus E_u
\end{equation}
with constants $C,\eta>0$ such that
\begin{align}\label{eq:splittingconstants}
    \begin{split}
        &\forall t\geq 0,\;\forall v\in E_s,\,\quad |D\varphi_t(v)|_g\leq Ce^{-\eta t}|v|_g,\\
    &\forall t\geq 0,\;\forall v\in E_u,\,\quad |D\varphi_{-t}(v)|_g\leq Ce^{-\eta t}|v|_g.
    \end{split}
\end{align}
See \cite{fisher_hyperbolic_2019} for an overview. The vector bundles $E_s$ and $E_u$ are the \textit{stable} and \textit{unstable} bundles, respectively. In what follows, let us assume that $X$ is in the set of smooth Anosov flows on $M$ preserving the volume form $\mu$, so $X\in \mathcal A_\mu$.

A periodic orbit $\gamma$ of $X$ is called \textit{minimal} or \textit{primitive} if it is only ``traversed once''. This means that its period $T_\gamma>0$ is the \textit{minimal period}, i.e., the least positive number such that $\varphi_{T_\gamma}(x)=x$ for some --and hence every-- point $x\in\gamma$. The set of minimal periodic orbits of $X$ is denoted by $\mathcal P$. The restriction of $E_u$ to the orbit $\gamma\in\mathcal P$ is either trivial or a Möbius line bundle, as in the next figure.

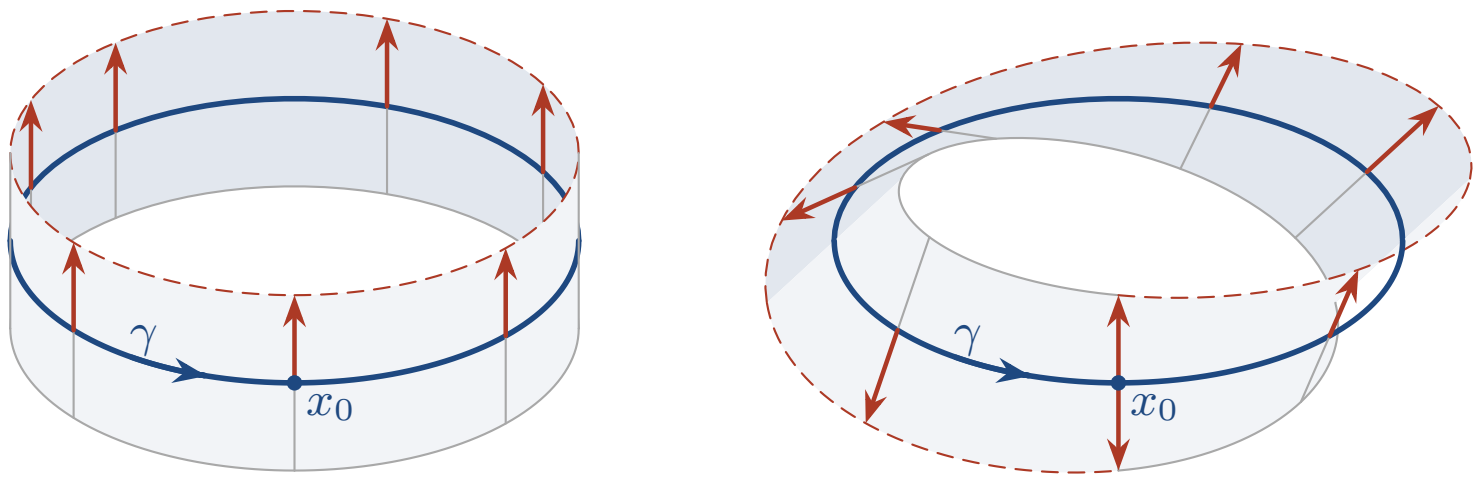
\begin{figure}[htbp]
\centering
\begin{tikzpicture}[
  orbit/.style={draw=orbitblue, line width=1.05pt},
  vector/.style={draw=fiberred, line width=.85pt,
                 -{Stealth[length=2.1mm,width=1.5mm]}},
  edge/.style={draw=black!34,thin},
  tip/.style={draw=fiberred,thin,densely dashed},
  line cap=round, line join=round, font=\small,
  declare function={
    orbX(\a,\r)=(1.88+.63*\r*sin(\twist*\a/2))*sin(\a);
    orbY(\a,\r)=-(.94+.34*\r*sin(\twist*\a/2))*cos(\a)
                 +.58*\r*cos(\twist*\a/2);
  }]
\definecolor{orbitblue}{RGB}{30,72,128}
\definecolor{fiberred}{RGB}{172,57,37}

% r=0 gives the orbit; -1 <= r <= 1 gives a segment of each fiber.
\def\orbpt#1#2{({orbX(#1,#2)},{orbY(#1,#2)})}
\def\curve#1#2#3{plot[domain=#1:#2,samples=46,variable=\t]
                     ({orbX(\t,#3)},{orbY(\t,#3)})}

\foreach \twist/\offset in {0/0,1/5.45}{
  \begin{scope}[xshift=\offset cm]

    % Draw the rear half first, then the two front quarters.
    \foreach \lo/\hi in {90/270,270/360,0/90}{
      \ifnum\lo=90 \def\tint{13}\else \def\tint{6}\fi
      \fill[orbitblue!\tint] \curve{\lo}{\hi}{1} --
        plot[domain=\hi:\lo,samples=46,variable=\t]
          ({orbX(\t,-1)},{orbY(\t,-1)}) -- cycle;

      \draw[edge]  \curve{\lo}{\hi}{-1};
      \draw[tip]   \curve{\lo}{\hi}{1};
      \draw[orbit] \curve{\lo}{\hi}{0};

      \foreach \a in {48,119,161,219,248,309}{
        \ifnum\a>\lo\relax\ifnum\a<\hi\relax
          \draw[edge]   \orbpt{\a}{-1} -- \orbpt{\a}{0};
          \draw[vector] \orbpt{\a}{0}  -- \orbpt{\a}{1};
        \fi\fi
      }
    }

    \ifnum\twist=0
      \foreach \a in {90,270}
        \draw[edge] \orbpt{\a}{-1} -- \orbpt{\a}{1};
    \fi

    % Direction of the flow along the minimal-period orbit.
    \draw[orbit,-{Stealth[length=2.2mm]}] \curve{325}{342}{0};
    \node[orbitblue,above,inner sep=1pt] at \orbpt{328}{0} {$\gamma$};

    % Initial and final directions in the fiber over x_0.
    \draw[edge]   \orbpt{0}{-1} -- \orbpt{0}{0};
    \draw[vector] \orbpt{0}{0}  -- \orbpt{0}{1};
    \ifnum\twist=1
      \draw[vector] \orbpt{0}{0} -- \orbpt{360}{1};
    \fi
    \fill[orbitblue] \orbpt{0}{0} circle (1.45pt)
      node[below right,inner sep=2pt] {$x_0$};
  \end{scope}
}
\end{tikzpicture}
\caption{The two possible unstable line bundles over a periodic orbit $\gamma$.}
\end{figure}
In the right panel, the orientation of $E_u(x_0)$ changes after one traversal of $\gamma$. In the left panel, it stays the same. Accordingly, we define the \textit{orientation sign} of $\gamma\in\mathcal P$ as
\[
    \chi_\gamma :=\operatorname{sgn}\det\left(D_{x_0}\varphi_{T_\gamma}|_{E_u(x_0)}\right)\in\{+1,-1\}.
\]
We say $\gamma$ is \textit{untwisted} if $\chi_\gamma=1$ or \textit{twisted} if $\chi_\gamma=-1$. Now, take the smooth function
\begin{equation}\label{eq:stepfunction}
    \Psi:\mathbb R\rightarrow\mathbb R:t\mapsto \begin{cases}
        e^{-1/t}\;\;&\text{for}\;\; t> 0,\\
        0\;\;&\text{for}\;\;t\leq 0,
    \end{cases}
\end{equation}
and define the \textit{twisted orbit sum} $C_{\operatorname{tw}}:\mathbb R\rightarrow\mathbb R$ given by
\begin{equation}\label{eq:ctw}
    C_{\operatorname{tw}}(t):=\sum_{\gamma,m} \chi_\gamma^mT_\gamma \Psi(t-mT_\gamma).
\end{equation}
This is a sum over all minimal-period closed orbits $\gamma\in\mathcal P$ and their $m$-fold traversals, with $m\geq 1$. For each $t>0$, the number of orbits with $T_\gamma<t$ is finite and so $C_{\operatorname{tw}}$ is a well-defined $C^\infty$ function. It is a ``smoothed version'' of the periodic-orbit distribution whose Laplace transform gives, up to sign, the logarithmic derivative of the Ruelle zeta function weighted by the signs $\chi_\gamma$, see \cite{dang_fried_2020,parry_zeta_1990}. The \textit{twisted orbit growth rate} of $X$ is
\begin{equation}\label{eq:theoremLambda2}
    \Lambda_{\operatorname{tw}}:=\limsup_{t\to \infty} \frac{1}{t}\log\big(1+|C_{\operatorname{tw}}(t)|\big).
\end{equation}
This is the lower bound in Theorem \ref{thm:main}. Since $\Lambda_{\operatorname{tw}}\geq 0$, it rules out negative growth rates for Anosov flows (see \cite{navarro_growth_2026} for results on dynamo energy decay). The question of whether $\Lambda_{\operatorname{tw}}$ is positive for every volume-preserving Anosov flow is related to a classical problem concerning the optimal asymptotic spectral gap of dynamical zeta functions. Motivated by the diagonal approximation, Dolgopyat and Pollicott \cite[Section 2.3]{dolgopyat_addendum_1998} raised this spectral gap question for smooth potentials over geodesic flows of constant negative curvature. Faure and Weich \cite[Conjecture C.6]{faure_global_2017} subsequently formulated a related problem for generic systems and also discussed its relevance to Anosov flows and the particular case of periodic-orbit counting. For a physics perspective on the role of dynamical zeta functions in the dynamo problem, see \cite{balmforth_advection_1993} and \cite[Section 6.3]{childress_stretch_1995}.

When all the periodic orbits of $X\in\mathcal A_\mu$ are untwisted, it turns out, however, that $\Lambda_{\operatorname{tw}}$ coincides with the topological entropy and we can deduce:

\begin{corollary}\label{cor:orientable}
    Let $X\in \mathcal A_\mu$ have an orientable unstable bundle $E_u$. Then, $X$ is a kinematic fast dynamo with maximum growth rate $\gamma_0=h_{\operatorname{top}}(X)>0$.
\end{corollary}

Here, the topological entropy $h_{\operatorname{top}}(X)$ corresponds to that of the time-one map $\varphi_1$, see \cite[Definition 3.1.3]{katok_introduction_1995}. The proof of this corollary relies on a new generalization of Klapper and Young's $L^1$-bound for the dynamo growth rate from \cite{klapper_rigorous_1995}. Our version uses purely geometric and spectral estimates, and is valid for vector fields in $\mathcal A_\mu$ on curved manifolds, see Section \ref{section:upperbound}. In physical terms, the case of an orientable unstable bundle can be interpreted as that of ``zero magnetic self-cancellation''. The presence of twisted orbits can reduce the limiting magnetic growth rate strictly below $h_{\operatorname{top}}(X)$, cf. Proposition \ref{prop:nonorientablegeodesic}. The role of the orientation signs of the orbits in dynamo action was first observed by Oseledets, as reported by Vishik \cite{vishik_magnetic_1989} and later by Childress and Gilbert \cite{childress_stretch_1995}. We cite \cite{bayly_dynamos_1986} for some heuristics on the kinematic fast dynamo problem for Anosov flows in this setup.

\subsection{The magnetic field accumulates along the unstable direction} The geometric techniques we develop in Section \ref{section:upperbound} allow for a description of the solutions to the kinematic fast dynamo equation in the limit $\varepsilon\rightarrow 0^+$.

\begin{figure}[htbp]
\centering
\begin{tikzpicture}[
  font=\small, line cap=round, line join=round,
  unstable/.style={draw=patchblue,line width=.62pt},
  trajectory/.style={draw=black!48,line width=.55pt},
  mode/.style={draw=patchred,line width=.92pt,
               -{Stealth[length=1.65mm,width=1.24mm]}},
  declare function={
    px(\u,\t)=(1+.12*\t)*\u+.13*\t*\t;
    py(\u,\t)=\t+.12*sin(65*\u);
    pz(\u,\t)=.25*sin(75*\u+16*\t)+.13*\u*\t+.13*\t*\t;
  }]
\definecolor{patchblue}{RGB}{30,72,128}
\definecolor{patchred}{RGB}{172,57,37}

% In this local model, varying u follows the unstable direction,
% and varying t follows the flow. The third argument is a vertical offset.
\def\patchpoint#1#2#3{({px(#1,#2)},{py(#1,#2)},{pz(#1,#2)+(#3)})}
\def\unstablecurve#1#2#3{plot[domain=#2:#3,samples=42,variable=\u]
    ({px(\u,#1)},{py(\u,#1)},{pz(\u,#1)})}
\def\flowcurve#1#2#3{plot[domain=#2:#3,samples=28,variable=\t]
    ({px(#1,\t)},{py(#1,\t)},{pz(#1,\t)})}

\foreach \panel/\offset in {1/0,2/6.65}{
  \begin{scope}[xshift=\offset cm,
      x={(1cm,-.14cm)},y={(.55cm,.86cm)},z={(0cm,1cm)}]
    % Two nearby slices of the same flow box, viewed from above.
    \foreach \layer/\height/\leaftint in {0/-.75/13,1/.45/6}{
      \ifnum\layer=1\relax
        \foreach \u in {-1.66,1.66}{
          \draw[black!28,thin,densely dotted]
            \patchpoint{\u}{-1.22}{-.75} -- \patchpoint{\u}{-1.22}{.45};
        }
      \fi
      \begin{scope}[shift={(0,0,\height)}]
        \ifnum\layer=0\relax
          \tikzset{unstable/.append style={draw=patchblue!56},
                   mode/.append style={draw=patchred!62},
                   trajectory/.append style={draw=black!32}}
          \def\rows{0,2,5}
          \def\columns{-.97,.12,1.10}
        \else
          \def\rows{0,...,5}
          \def\columns{-1.15,-.38,.42,1.17}
        \fi
        \fill[patchblue!\leaftint]
          \unstablecurve{-1.22}{-1.66}{1.66} --
          plot[domain=-1.22:1.22,samples=20,variable=\t]
            ({px(1.66,\t)},{py(1.66,\t)},{pz(1.66,\t)}) --
          plot[domain=1.66:-1.66,samples=42,variable=\u]
            ({px(\u,1.22)},{py(\u,1.22)},{pz(\u,1.22)}) --
          plot[domain=1.22:-1.22,samples=20,variable=\t]
            ({px(-1.66,\t)},{py(-1.66,\t)},{pz(-1.66,\t)}) -- cycle;

        % Short, open trajectories recede through the patch.
        \foreach \u in {-1.49,-.58,.42,1.49}{
          \draw[trajectory] \flowcurve{\u}{-1.40}{1.39};
        }
        \draw[trajectory,-{Stealth[length=1.65mm]}] \flowcurve{1.49}{1.18}{1.39};

        \ifnum\layer=0\relax
          \draw[unstable] \unstablecurve{.4}{-1.70}{1.70};
          \ifnum\panel=1\relax
            \def\rise{.16}
          \else
            \def\rise{.008}
          \fi
          \draw[mode] \patchpoint{.85}{.4}{-.5*\rise}
                   -- \patchpoint{1.25}{.4}{.5*\rise};
        \fi

        % Red arrows are centered at the same sample points in both panels.
        \foreach \j in \rows {
          \pgfmathsetmacro{\tval}{-1+.4*\j}
          \draw[unstable] \unstablecurve{\tval}{-1.70}{1.70};
          \ifnum\panel=1\relax
            \pgfmathsetmacro{\du}{.68*sin(60*(\j+.5))}
            \def\dz{.23}
          \else
            % Rows 3 and 4 point left; the other rows point right.
            \pgfmathsetmacro{\du}{(\j==3 || \j==4) ? -.52 : .52}
            \def\dz{.012}
          \fi
          % Reverse the lowest row on the lower leaf in both panels.
          \ifnum\layer=0\relax
            \ifnum\j=0\relax
              \pgfmathsetmacro{\du}{-\du}
              \pgfmathsetmacro{\dz}{-\dz}
            \fi
          \fi
          \foreach \u in \columns {
            \draw[mode] \patchpoint{\u-.5*\du}{\tval}{-.5*\dz}
                     -- \patchpoint{\u+.5*\du}{\tval}{.5*\dz};
          }
        }
      \end{scope}
    }
  \end{scope}
}
\draw[black!65,-{Stealth[length=1.7mm]}]
  (2.79,0) -- node[above=2pt,text=black] {} (3.87,0);

% Shared key for the two panels.
\begin{scope}[shift={(current bounding box.north)},yshift=11pt]
  \draw[trajectory,-{Stealth[length=1.5mm]}]
    (-2.43,0) -- (-1.98,0) node[right=1pt,text=black] {flow};
  \draw[unstable] (-.83,0) -- (-.38,0)
    node[right=1pt,text=black] {$E_u$};
  \draw[mode] (.76,0) -- (1.21,0)
    node[right=1pt,text=black] {$B_\varepsilon$};
\end{scope}
\end{tikzpicture}
\caption{Two local leaves of the weak unstable foliation. The arrows
illustrate schematically the $L^2$-norm alignment of the magnetic field with $E_u$ as the diffusivity $\varepsilon$ vanishes.}
\label{fig:unstable-alignment}
\end{figure}
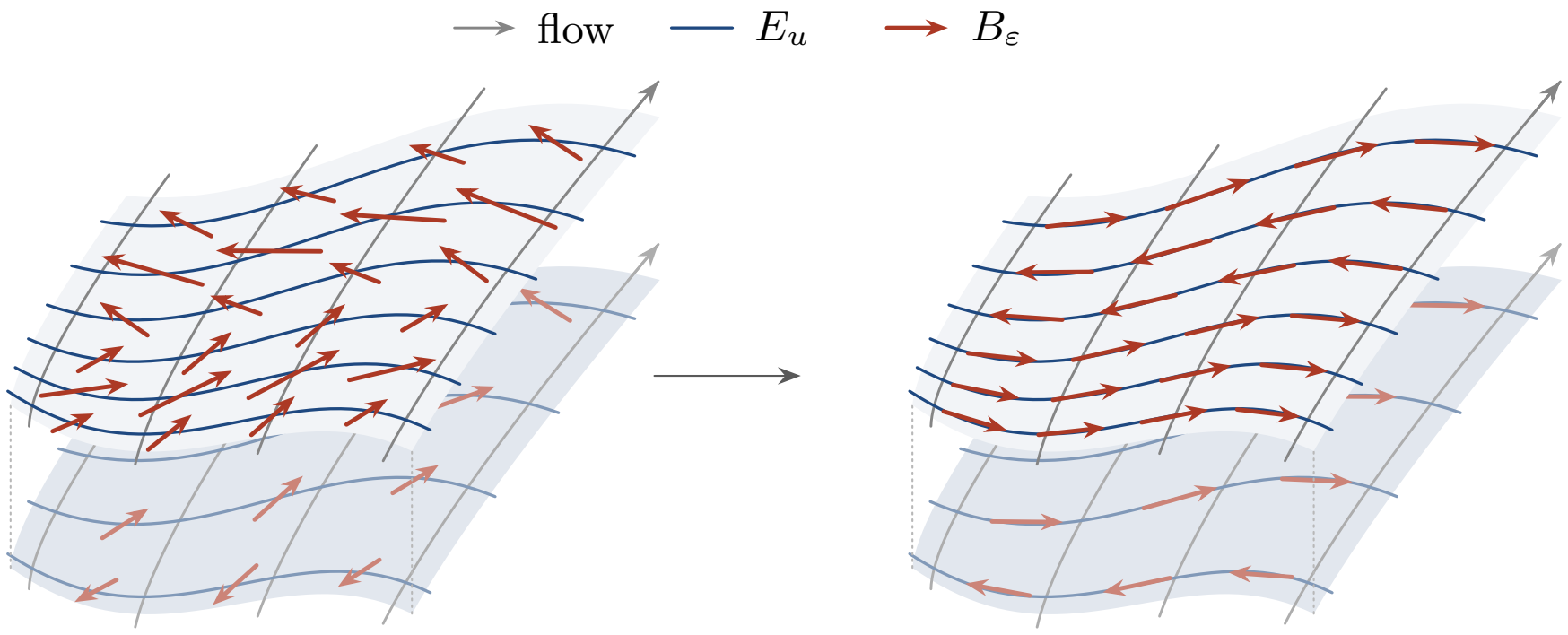

Consider the \textit{induction operator}
\begin{equation}\label{eq:inductionoperator}
    L_\varepsilon:=-\mathcal L_X +\varepsilon \Delta.
\end{equation}
It appears on the right-hand side of Equation \eqref{eq:KFD}. Let
\[
    \mathcal B:=\{B_\varepsilon:0<\varepsilon\leq \varepsilon_0\}
\]
be a one-parameter family of normalized, divergence-free eigenmodes of $L_\varepsilon$, with $\varepsilon_0>0$. Elliptic regularity implies $\mathcal B\subset C^\infty(M;TM)$. We write
\begin{equation}\label{eq:propertiesnormalizedeigemodes}
    L_\varepsilon B_\varepsilon=\lambda_\varepsilon B_\varepsilon\quad\text{and}\quad \|B_\varepsilon\|_{L^2(M)}=1
\end{equation}
with $\lambda_\varepsilon\in\mathbb C$. Suppose the fields $B_\varepsilon$ are amplified by the flow $X$ in the limit of low diffusivities, meaning
\begin{equation}\label{eq:liminfeigenvalue}
    \liminf_{\varepsilon\to0^+}\Re\lambda_\varepsilon=\sigma>0.
\end{equation}
For each $x\in M$, let $P_u(x):T_xM\rightarrow E_u(x)$ be the projection onto $E_u(x)$ along the weak stable plane $E_s(x)\oplus\mathbb RX(x)$. If $X$ generates an algebraic Anosov flow, then $P_u(x)$ extends to a smooth map $P_u:TM\rightarrow E_u$. For general Anosov flows, the map $P_u$ is Hölder continuous, cf. \cite[Section 19.1]{katok_introduction_1995}. Similarly, let $\operatorname{Id}(x):T_x M\rightarrow T_x M$ be the identity map on the tangent space $T_x M$ and denote by $\operatorname{Id}:TM\rightarrow TM$ its extension. Recall that $\mu$ is the metric volume form in \eqref{eq:volumeform}.

\begin{theorem}\label{thm:unstablealignment}
    The eigenmodes $B_{\varepsilon}\in\mathcal B$ satisfy
    \[
        \int_M |P_u B_\varepsilon|^2d\mu\rightarrow 1\quad\text{and}\quad \int_M |(\operatorname{Id}-P_u) B_\varepsilon|^2d\mu\rightarrow 0\quad\text{as}\quad \varepsilon\rightarrow 0^+.
    \]
    Additionally, if the strict inequality $\Lambda_{\operatorname{tw}}<h_{\operatorname{top}}(X)$ holds, then
    \[
        \lim_{\varepsilon\to0^+}\|B_\varepsilon\|_{H^s(M)}=\infty\quad \text{for every}\; s>0.
    \]
\end{theorem}

The proof is in Section \ref{section:additionalgeometry}. In physical terms, this theorem states that the magnetic eigenmodes $B_\varepsilon$ align with the unstable direction of the flow in the $L^2$ sense as the diffusivity vanishes. Moreover, when the twisted orbit growth rate $\Lambda_{\operatorname{tw}}$ does not reach its maximum value, all Sobolev norms of positive order blow up, reflecting the formation of arbitrarily fine magnetic scales. See \cite[Section 6.5]{childress_stretch_1995} for some comments.

\section{Preliminaries on the spectral theory of Anosov flows}\label{section:preliminaries}

In this section, we review the theory of Pollicott-Ruelle resonances
and explain its connection to the kinematic fast dynamo problem for Anosov flows. We follow Lefeuvre's exposition \cite{lefeuvre_microlocal_2025} of the microlocal approach developed by Faure and Sjöstrand \cite{faure_microlocal_2011}. For a complementary treatment from the viewpoint of dynamical systems, we refer to Giulietti,
Liverani and Pollicott's seminal work \cite{giulietti_anosov_2013}.

Consider $X\in\mathcal A_\mu$ and let $T^\ast M$ denote the cotangent bundle of $M$. The \textit{dual unstable bundle} of $X$ is the annihilator
\begin{equation}\label{eq:unstabledual}
    E_u^\ast :=(\mathbb RX\oplus E_u)^\perp\subset T^\ast M.
\end{equation}
Similarly, the \textit{dual stable bundle} is defined as $E_s^\ast :=(\mathbb RX\oplus E_s)^\perp$. Vectors in the stable bundle contract forward in time, so covectors dual to them --those in $E_u^\ast$-- expand. The cotangent bundle and its exterior powers are the setting where Pollicott-Ruelle resonances are defined. Consider the negative of the Lie derivative along $X$ as a first-order differential operator acting on smooth $k$-forms
\[
   -\mathcal L_X: C^\infty(M;\Lambda^k T^\ast M)\rightarrow C^\infty(M;\Lambda^k T^\ast M).
\]
This is also called the \textit{transport generator} for the dynamics induced by $X$ on $\Lambda^k T^\ast M$. The \textit{propagator} is the pushforward under the flow
\[
    e^{-t \mathcal L_X}=(\varphi_t)_\ast : C^\infty(M;\Lambda^k T^\ast M)\rightarrow C^\infty(M;\Lambda^k T^\ast M).
\]
Since this defines a strongly continuous group of operators $L^2(M;\Lambda^k T^\ast M)\rightarrow L^2(M;\Lambda^k T^\ast M)$, there exists $\sigma>0$ such that the \textit{forward resolvent}
\begin{equation}\label{eq:resolvent}
    R(z):=(\mathcal L_X+z)^{-1}=\int_0^{\infty} e^{-tz} e^{-t \mathcal L_X} dt
\end{equation}
is a well-defined operator for all $z\in\mathbb C$ with $\Re(z)>\sigma$. Faure and Sjöstrand's extension theorem \cite[Theorem 1.5]{faure_microlocal_2011}, stated for $k$-forms in \cite[Section 3.2]{dyatlov_ruellezeta_2016}, establishes that $R(z)$ extends meromorphically to the whole complex plane $\mathbb C$ as an operator
\[
    C^\infty(M;\Lambda^k T^\ast M)\rightarrow\mathcal D^\prime(M;\Lambda^k T^\ast M)
\]
with finite-rank polar parts. The poles of this extension are the Pollicott-Ruelle resonances of the flow. Equivalently, these are the eigenvalues $\lambda\in \mathbb C$ of the transport generator $-\mathcal L_X$ on the space of $k$-forms $\omega \in \mathcal D^\prime(M;\Lambda^k T^\ast M)$ with
\begin{equation}\label{eq:wavefrontresonances}
    \operatorname{WF}(\omega)\subset E_u^\ast.
\end{equation}
The Lie derivative on distributions is defined by duality in Equation \eqref{eq:liederivativeduality}. We denote by $\operatorname{WF}(\omega)$ the wavefront set of $\omega$, cf. \cite[Chapter 4]{lefeuvre_microlocal_2025}. Condition \eqref{eq:wavefrontresonances} encodes how the anisotropic spaces used to construct the resolvent $R(z)$ impose regularity away from the dual unstable bundle while allowing distributional singularities along it. The associated eigenform $\omega$ is called a \textit{resonant state}. More precisely, we define the space of $k$-form resonant states with resonance $\lambda\in\mathbb C$ as
\[
    \mathcal R_k(\lambda):=\{\omega\in \mathcal D^\prime(M;\Lambda^k T^\ast M):(\mathcal L_X+\lambda)\omega=0,\; \operatorname{WF}(\omega)\subset E_u^\ast\}.
\]
The exterior derivative $d$ extends to distributional forms by duality (see Equation \eqref{eq:distributionaldifferential}). Consider the supremum
\[
    \Lambda_2:=\sup\{\Re(\lambda):\exists\,0\neq\omega\in \mathcal R_2(\lambda)\;\;\text{with}\;\; d\omega= 0\}.
\]
This plays the role of a ``critical axis abscissa'' for closed 2-forms. We refer to \cite{humbert_critical_2025} for a general discussion of the topic when $E_u$ is orientable. Since $X$ preserves $\mu$, the smooth $2$-form $\iota_X\mu$ satisfies
\[
    d(\iota_X\mu)=\mathcal L_X\mu=0 \quad\text{and}\quad \mathcal L_X(\iota_X\mu)=\iota_X\mathcal L_X\mu=0.
\]
As $X$ is nowhere vanishing, this gives a non-zero closed 2-form resonant state at $\lambda=0$. Since the resolvent $R(z)$ is holomorphic for $\Re z>\sigma$, we conclude that
\begin{equation}\label{eq:firstboundslambda}
    0\leq\Lambda_2\leq\sigma.
\end{equation}
This means that $\Lambda_2$ is finite, hence well-defined, and that it is a non-negative number.

\begin{lemma}\label{lemma:viscous}
    The dynamo growth rate of $X$ satisfies $\Lambda_2\leq \gamma_0$.
\end{lemma}

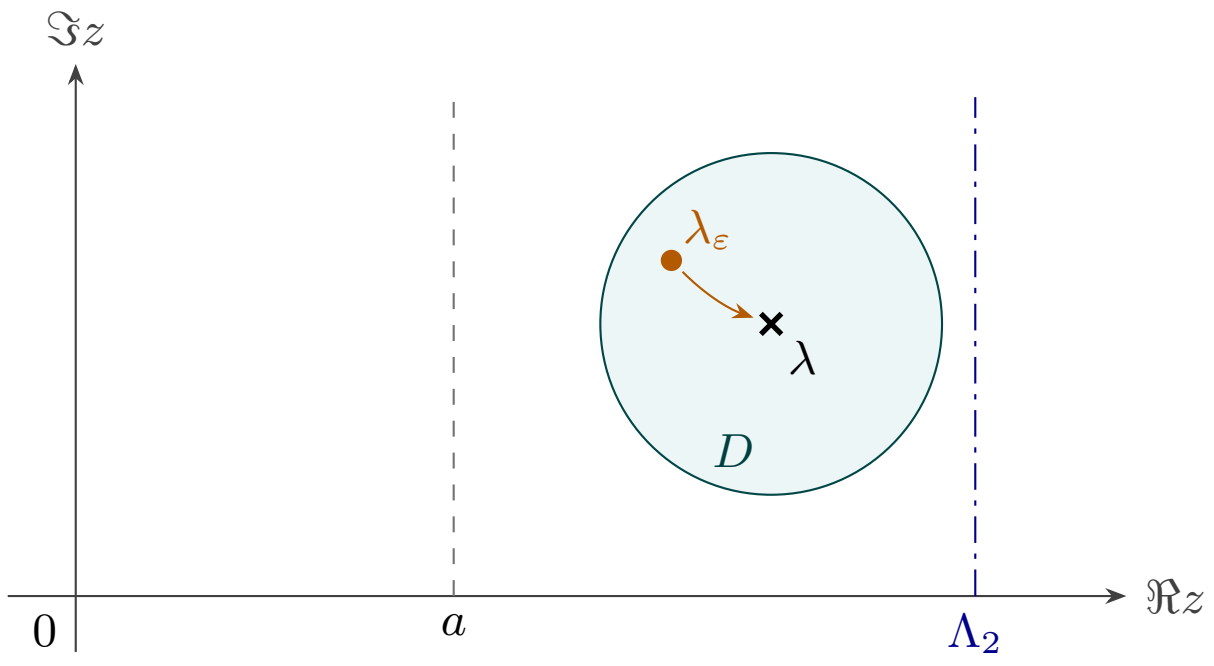
\begin{figure}[htbp]
  \centering
  \begin{tikzpicture}[
    x=1cm,y=1cm, font=\small, >={Stealth[length=4pt]},
    axis/.style={->,black!75,thin},
    threshold/.style={black!55,dashed},
    edge/.style={blue!55!black,dash pattern=on 5pt off 2pt on 1pt off 2pt},
    disk/.style={fill=teal!7,draw=teal!55!black},
    viscous/.style={orange!70!black}]
    \coordinate (L) at (4.60,1.80); % resonance
    \coordinate (V) at (3.94,2.22); % one viscous eigenvalue

    \draw[axis] (-0.45,0) -- (6.95,0) node[right] {$\Re z$};
    \draw[axis] (0,-0.37) -- (0,3.52) node[above] {$\Im z$};
    \node[below left] at (0,0) {$0$};

    \draw[threshold] (2.50,0) -- (2.50,3.30);
    \node[below] at (2.50,0) {$a$};
    \draw[disk] (L) circle[radius=1.13];
    \node[teal!50!black] at (4.35,0.96) {$D$};
    \draw[edge] (5.95,0) -- (5.95,3.30);
    \node[below,blue!55!black] at (5.95,0) {$\Lambda_2$};

    \draw[viscous,->,shorten <=3pt,shorten >=3.5pt]
      (V) to[bend right=13] (L);
    \fill[viscous] (V) circle[radius=2pt]
      node[above right,inner sep=2pt] {$\lambda_\varepsilon$};
    \draw[line width=1pt] (L) ++(-0.068,-0.068) -- ++(0.136,0.136);
    \draw[line width=1pt] (L) ++(-0.068, 0.068) -- ++(0.136,-0.136);
    \node[below right,inner sep=3pt] at (L) {$\lambda$};
  \end{tikzpicture}
  \caption{Stochastic convergence near a Pollicott-Ruelle resonance for $\Lambda_2>0$.}
  \label{fig:stochastic}
\end{figure}

The main tool for proving this lemma is Dyatlov and Zworski's stochastic stability result from \cite{dyatlov_stochastic_2015}. For each fixed 2-form resonance $\lambda$, every sufficiently small disk $D$ centered at $\lambda$ contains at least one eigenvalue $\lambda_\varepsilon$ of the induction operator for all sufficiently small magnetic diffusivities. The details are in Appendix \ref{sub:viscous}, where we separate the cases $\Lambda_2>0$ and $\Lambda_2=0$. Figure \ref{fig:stochastic} illustrates the first case.

In view of Lemma \ref{lemma:viscous}, we only have to prove $\Lambda_{\operatorname{tw}}\leq\Lambda_2$ to obtain the lower bound in Theorem \ref{thm:main}. In fact, we will show the stronger identity
\begin{equation}\label{eq:lambdasarequal}
    \Lambda_{\operatorname{tw}}=\Lambda_2.
\end{equation}
The left-hand side $\Lambda_{\operatorname{tw}}$ is purely dynamical, while the right-hand side $\Lambda_2$ is a spectral quantity. Switching between these two perspectives is one of the important aspects of the proof.

\section{Proof of the lower bound in Theorem \ref{thm:main}}\label{section:lowerbound}

This section proves the equality in \eqref{eq:lambdasarequal}. The next three subsections consist of preliminaries. The first one deals with estimates for the function $\Psi$ and the other two serve to introduce all the microlocal trace machinery needed throughout the paper. In the fourth subsection we prove the lower bound $\Lambda_{\operatorname{tw}}\leq \Lambda_2$ while the fifth shows the reverse inequality $\Lambda_{\operatorname{tw}}\geq\Lambda_2$.

\subsection{Preliminary estimates on the cutoff function $\Psi$}\label{sub:prelipsi} Consider the function $\Psi$ defined in \eqref{eq:stepfunction}. This is the smooth cutoff used in the weighted orbit sum $C_{\operatorname{tw}}$. The objective of this subsection is to prove some basic estimates on $\Psi$ and its Laplace transform that we will need later.

To begin with, an induction argument shows that, for each $j\geq 1$ and $x>0$, the derivative $\Psi^{(j)}(x)$ is a polynomial in $1/x$ times $e^{-1/x}$. Since $e^{-1/x}$ decays faster than any power of $x$ as $x\to0^+$, the extension by zero is smooth and all its derivatives vanish at $x=0$. The same type of argument shows that all derivatives of $\Psi$ are bounded on $\mathbb R$. Now, denote the Laplace transform of $\Psi$ by
\begin{equation}\label{eq:laplacepsi}
    K(s):=\mathcal L\Psi(s) =\int_0^\infty e^{-su}e^{-1/u}\,du.
\end{equation}
Let us see that $K$ is holomorphic in the positive half-plane $\mathbb C_+:=\{z\in\mathbb C:\Re z>0\}$. To start with, fix any compact set $V\subset \mathbb C_+$ and define
\[
    a:=\min_{s\in V}\Re s>0.
\]
For every $s\in V$, $u>0$ and $j\geq 0$ we have
\[
    \left|\frac{d^j}{ds^j}\left(e^{-su}e^{-1/u}\right)\right| =u^j e^{-(\Re s)u-1/u} \leq u^j e^{-au-1/u}.
\]
The right-hand side of this inequality is integrable for $u\in (0,\infty)$. Therefore, differentiation under the integral sign in $K$ is justified and this function is holomorphic on $\mathbb C_+$. We next show that $K$ has no zeros in this half-plane. Fix $s\in\mathbb C_+$ and define the function $J:(0,\infty)\rightarrow\mathbb C$ given by
\[
    J(r):=\int_0^\infty e^{-st-r^2/(4t)}dt.
\]
Since $K(s)=J(2)$, it suffices to prove that $J(r) \neq 0$ for every $r>0$. We proceed by contradiction: suppose there exists $r_0>0$ such that $J(r_0)=0$. The integrand in $J$ decays exponentially fast at the two endpoints, so differentiating under the integral sign yields
\begin{equation}\label{eq:jprime}
    J'(r)=-\frac{r}{2} \int_0^\infty t^{-1}e^{-st-r^2/(4t)}dt.
\end{equation}
Repeating the same argument for the second derivative, we obtain
\[
    J''(r)-\frac{J'(r)}r =\frac{r^2}4\int_0^\infty
    t^{-2}e^{-st-r^2/(4t)} dt.
\]
Integrating by parts in $t$ shows that the right-hand side equals $sJ(r)$. Consequently, the function $J$ satisfies the (complex) differential equation
\begin{equation}\label{eq:kernelODE}
    -\left(\frac{J'(r)}r\right)' + \frac{s}{r}J(r) =0.
\end{equation}
Now, multiply \eqref{eq:kernelODE} by the complex conjugate $\overline J$, integrate over $[r_0,R]$ and take real parts. Since $J(r_0)=0$, this yields the energy identity
\[
    \int_{r_0}^{R}\frac{|J'(r)|^2}{r} dr +(\Re s)\int_{r_0}^{R}\frac{|J(r)|^2}{r} dr =
    \Re\left(\frac{J'(R)\overline{J(R)}}{R}\right).
\]
Since $|J(R)|\leq 1/(\Re s)$, it suffices to show that $J'(R)/R\to0$ as $R\to\infty$. This follows from \eqref{eq:jprime} by dominated convergence, using the integrable majorant
\[
    \frac{1}{2} t^{-1}e^{-(\Re s)t-r_0^2/(4t)}\quad\text{for}\; R\geq r_0.
\]
Thus the right-hand side tends to zero, and we obtain
\[
    \int_{r_0}^\infty\frac{|J'(r)|^2}{r}dr
    +\Re(s)\int_{r_0}^\infty\frac{|J(r)|^2}{r}dr=0.
\]
These two terms are non-negative, and taking into account that $\Re s$ is positive, the function $J$ must be identically zero on $[r_0,\infty)$. Uniqueness for the linear differential equation \eqref{eq:kernelODE} then gives $J\equiv0$ for all $r>0$. However, since
\[
    \lim_{r\to 0^+}J(r)=\int_0^\infty e^{-st} dt=\frac{1}{s}\neq 0,
\]
this gives a contradiction. It follows that $K$ has no zeros on $\mathbb C_+$.

\subsection{The holomorphic trace function}\label{sub:holomorphicityFX}

Define the signed Dirichlet series
\begin{equation}\label{eq:signedorbitsumFX}
    F_X(z)=\sum_{\gamma\in\mathcal P,m\geq 1} \chi^m_\gamma T_\gamma e^{-z m T_\gamma} .
\end{equation}
This sum is over all minimal-period closed orbits $\gamma$ of $X$ and their $m$-fold traversals. We call $F_X$ the \textit{orientation-weighted orbit trace} of $X$, see \cite{dang_fried_2020}. The objective of this subsection is to prove that $F_X$ converges absolutely and locally uniformly, and that it defines a holomorphic function, in the complex half-plane
\[
    \mathbb C_h:=\{z\in\mathbb C:\Re z>h_{\operatorname{top}}(X)\}.
\]
The argument uses the \textit{orbit counting function} given, for $t\geq 0$, by
\begin{equation}\label{eq:orbitnumber}
    N(t):=\#\{\gamma\in\mathcal P:T_\gamma\leq t\}.
\end{equation}
The number of minimal periodic orbits with $T_\gamma\leq t$ is finite for every $t\geq 0$, so $N$ is well-defined. We extend this function by setting $N\equiv 0$ for $t<0$. Since $X$ is Anosov, Bowen's formula --see \cite[Remark 4.2.25]{fisher_hyperbolic_2019}-- states
\begin{equation}\label{eq:entropylimit}
    \lim_{T\to\infty}\frac{1}{T}\log\big(N(T)\big)=h_{\operatorname{top}}(X).
\end{equation}
The flow generated by $X$ is not assumed to be mixing here. Choose real numbers $q$ and $\sigma$ such that $h_{\operatorname{top}}(X)<q<\sigma$. Equation \eqref{eq:entropylimit} and the fact that $N(t)$ is bounded on compact intervals imply there exists a constant $C=C(q)>0$ such that
\begin{equation}\label{eq:countingbound}
    N(t)\leq Ce^{qt}\;\;\text{for all}\;\;t\geq0.
\end{equation}
Consider the auxiliary series
\begin{equation}\label{eq:auxiliaryseries}
    H_X(\sigma):=\sum_{\gamma\in\mathcal P,m\geq1}T_\gamma e^{-\sigma mT_\gamma}.
\end{equation}
Rewriting the exponential factors and applying Tonelli's theorem, we obtain
\begin{equation}\label{eq:auxmajorand1}
        H_X(\sigma)\leq \sigma\int_0^\infty e^{-\sigma t}tN(t)dt \leq C \sigma\int_0^\infty te^{-(\sigma-q)t}dt =C\frac{\sigma}{(\sigma-q)^2}<\infty.
\end{equation}
The second inequality follows from \eqref{eq:countingbound}. Finally, given a compact subset $E\subset\mathbb C_h$, take
\[
    \sigma=\min_{z\in E}\Re z.
\]
The terms in $H_X(\sigma)$ bound the absolute values of the corresponding terms in $F_X(z)$ uniformly on $E$. Since each summand is entire, the Weierstrass theorem gives that $F_X$ is holomorphic on $\mathbb C_h$.

\subsection{An entropy bound on $\boldsymbol{\Lambda_2}$ from signed trace computations}\label{sub:FXestimates} 

This subsection follows Dyatlov and Guillarmou's exposition in \cite{dyatlov_guillarmou_2016}. Consider the vector bundle $\mathcal E_0$ over $M$ with fibers
\begin{equation}\label{eq:covectorbundle}
    \mathcal E_0(x):=\{\eta\in T_x^\ast M:\langle X(x),\eta\rangle =0\}.
\end{equation}
The linearized Poincaré map on covectors is the map
\begin{equation}\label{eq:linearizedpoincare}
    \mathcal P_{x,t}:\mathcal E_0(x)\rightarrow \mathcal E_0(\varphi_t(x))\quad\text{with}\quad \mathcal P_{x,t}=(D\varphi_t)^{-T}|_{\mathcal E_0(x)}.
\end{equation}
Here, we denote by $(D\varphi_t)^{-T}$ the inverse transpose of the derivative $D\varphi_t(x)$. Take an integer $k\geq 0$ and define the exterior powers $\mathcal E_0^{(k)}:=\Lambda^k\mathcal E_0$ with fibers
\begin{equation}\label{eq:contractionbundle}
    \mathcal E_0^{(k)}(x)=\{\eta\in \Lambda^k T_x^\ast M:\iota_{X(x)}\eta=0\}.
\end{equation}
These are all smooth, invariant vector subbundles of $\Lambda^k T^\ast M$ provided the field $X$ has no zeros. This is the case when $X$ is Anosov. Consider the parallel transport of sections
\begin{equation}\label{eq:paralleltransport}
    \alpha_{x,t}^{(k)}:\mathcal E_0^{(k)}(x)\rightarrow\mathcal E_0^{(k)}(\varphi_t(x))
\end{equation}
defined through $\alpha_{x,t}^{(k)}(\omega(x))=(e^{-t\mathcal L_X} \omega)(\varphi_t(x))$ for $\omega\in C^\infty(M;\mathcal E_0^{(k)})$. Let $\gamma$ be a closed orbit of $X$ with minimal period $T_\gamma>0$ and repeated periods $T=m T_\gamma$ for $m\geq 1$. For each such $m$-fold traversal, consider
\[
    \mathcal P_{\gamma(t),T}:\mathcal E_0(\gamma(t))\rightarrow \mathcal E_0(\gamma(t)).
\]
All these maps based at different points of $\gamma$ are conjugate. The same is true for
\[
    \alpha_{\gamma(t),T}^{(k)}:\mathcal E_0^{(k)}(\gamma(t))\rightarrow\mathcal E_0^{(k)}(\gamma(t)).
\]
For the $m$-th repetition of the orbit $\gamma$, we denote these operators by $\mathcal P_{\gamma,m}$ and $\alpha_{\gamma,m}^{(k)}$, respectively, with the choice of base point understood. Define
\[
    F^{(k)}_X(z):=\sum_{\gamma\in\mathcal P,m\geq 1}T_\gamma e^{-z mT_\gamma}\frac{\operatorname{tr}(\alpha^{(k)}_{\gamma,m})}{|\det(I-\mathcal P_{\gamma,m})|}.
\]
The sum is over all minimal-period orbits $\gamma\in\mathcal P$ and integers $m\geq 1$. For each $k\in\{0,1,2\}$, there exists $M_k\in\mathbb R$ such that the series defining $F_X^{(k)}$ converges absolutely and locally uniformly on $\{z\in\mathbb C: \Re z>M_k\}$ and hence it is holomorphic there. First, let us prove that
\begin{equation}\label{eq:signedorbitdecomposition}
    F_X = F_X^{(1)}- F_X^{(0)}-F_X^{(2)}
\end{equation}
for $\Re z>M_\ast :=\max \{h_{\operatorname{top}}(X), M_0,M_1,M_2\}$. After grouping the terms, we only need to show that $c_{\gamma,m}=\chi_\gamma^m$, where
\[
    c_{\gamma,m}:=\frac{\operatorname{tr}(\alpha^{(1)}_{\gamma,m})-\operatorname{tr}(\alpha^{(0)}_{\gamma,m})-\operatorname{tr}(\alpha^{(2)}_{\gamma,m})}{|\det(I-\mathcal P_{\gamma,m})|}.
\]
Since $X$ preserves $\mu$, we have $\det\mathcal P_{\gamma,m}=1$. The two eigenvalues of $\mathcal P_{\gamma,m}$ are real and one has absolute value greater than one; the other one is its inverse and has an absolute value less than one. Their common sign is $\chi^m_\gamma$. Therefore
\begin{equation}\label{eq:signtracedenominator}
    \operatorname{sgn}\det (I-\mathcal P_{\gamma,m})=-\chi^m_\gamma.
\end{equation}
Now, note that the parallel transport \eqref{eq:paralleltransport} on the bundle $\mathcal E_0^{(1)}$ coincides with the linearized Poincaré map \eqref{eq:linearizedpoincare} and in particular $\alpha^{(1)}_{\gamma,m}=\mathcal P_{\gamma,m}$. Taking wedge products gives
\[
    \operatorname{tr}\alpha^{(0)}_{\gamma,m}=1,\quad \operatorname{tr}\alpha^{(1)}_{\gamma,m}=\operatorname{tr}\mathcal P_{\gamma,m}\quad \text{and}\quad \operatorname{tr}\alpha_{\gamma,m}^{(2)}=\det \mathcal P_{\gamma,m}.
\]
We can write
\[
    c_{\gamma,m}=\frac{\operatorname{tr} \mathcal P_{\gamma,m}-1-\det\mathcal P_{\gamma,m}}{|\det (I-\mathcal P_{\gamma,m})|}.
\]
A $2\times 2$ matrix manipulation shows the numerator is equal to $-\det(I-\mathcal P_{\gamma,m})$, and with \eqref{eq:signtracedenominator}, it follows that
\[
    c_{\gamma,m}=\chi^m_\gamma.
\]
This proves the equality in \eqref{eq:signedorbitdecomposition}. Second, apply \cite[Theorem 4]{dyatlov_guillarmou_2016} to the traces $F_X^{(k)}$ with $k\in\{0,1,2\}$. Each has a meromorphic continuation to $\mathbb C$, so their difference does too. Because this difference agrees with $F_X$ on the common half-plane $\{z\in\mathbb C:\Re z>M_\ast\}$, by uniqueness, its meromorphic continuation is that of $F_X$ and their poles are the same. Write
\[
    -\mathcal L_X:\mathcal D^\prime(M;\Lambda^k T^\ast M)\rightarrow \mathcal D^\prime(M;\Lambda^k T^\ast M)
\]
for the transport generator acting on distributional $k$-forms. Let $\mathcal E\subset \Lambda^k T^\ast M$ be any smooth, flow-invariant subbundle of $\Lambda^k T^\ast M$. Consider the space of \textit{generalized $k$-form resonant states}
\[
    \mathcal R_\lambda^\prime(\mathcal E):=\{ \omega\in \mathcal D^\prime(M;\mathcal E):(\mathcal L_X+\lambda)^n\omega =0\;\text{for some}\;n\geq 1,\;\operatorname{WF}(\omega)\subset E_u^\ast\}.
\]

\begin{lemma}\label{lemma:2formresonanceisomorphism}
    The transport generator has no resonances with positive real part on $\Lambda^0 T^\ast M$, $\Lambda^3 T^\ast M$, or $\mathcal E_0^{(2)}$. For every $\lambda\in\mathbb C$ with $\Re\lambda>0$, all generalized 2-form resonant states at $\lambda$ are closed. Moreover, the exterior derivative
    \[
        d:\mathcal R_\lambda^\prime(\mathcal E_0^{(1)})\rightarrow \mathcal R_\lambda^\prime(\Lambda^2 T^\ast M)\cap \ker d
    \]
    is an isomorphism.
\end{lemma}

The proof is in Appendix \ref{sub:resonanceisomorphism}. Let $m^{(k)}(\lambda)$ denote the algebraic multiplicity of $\lambda$ as a resonance for $\mathcal E_0^{(k)}$, with zero multiplicity understood if $\lambda$ is not a resonance on this bundle. Define
\begin{equation}\label{eq:thetamultiplicitycoefficient}
    c_\lambda:=m^{(1)}(\lambda)-m^{(0)}(\lambda)-m^{(2)}(\lambda).
\end{equation}
By \eqref{eq:signedorbitdecomposition} and \cite[Theorem 4]{dyatlov_guillarmou_2016}, the residue of the function $F_X$ at $\lambda$ is $c_\lambda$. If $\lambda$ is a resonance on one of these three bundles with $\Re\lambda>0$, Lemma \ref{lemma:2formresonanceisomorphism} gives $m^{(0)}(\lambda)=m^{(2)}(\lambda)=0$ and
\begin{equation}\label{eq:positivetraceresidue}
    \operatorname*{Res}_{z=\lambda}F_X(z) =c_\lambda=m^{(1)}(\lambda) =\dim\big(\mathcal R'_\lambda(\Lambda^2T^\ast M)\cap\ker d\big)>0.
\end{equation}
Thus, every closed 2-form resonance with positive real part is a pole of $F_X$. Since the trace $F_X$ is holomorphic on $\mathbb C_h$, as proved in Subsection \ref{sub:holomorphicityFX}, it follows that
\begin{equation}\label{eq:upperboundLambda2}
    \Lambda_2\leq h_{\operatorname{top}}(X).
\end{equation}
This is a preliminary bound on $\Lambda_2$ we will need in the next subsection.

\subsection{An additional estimate from Jin and Tao's resonance count}\label{sub:lowerbound} Define the \textit{weighted orbit distribution}
\begin{equation}\label{eq:thetadistribution}
    \Theta_X(t)=\sum_{\gamma\in\mathcal P,m\geq 1} T_\gamma \chi_\gamma^m \delta(t-mT_\gamma).
\end{equation}
This sum is over all minimal-period orbits $\gamma$ of $X$ and their $m$-fold traversals. The Laplace transform of $\Theta_X$ is $F_X$ for $z\in\mathbb C_h$. Our goal is to prove the bound $\Lambda_{\operatorname{tw}}\leq \Lambda_2$.

First, rewrite
\begin{equation}\label{eq:thetadecomposition}
    \Theta_X=\Theta_X^{(1)}-\Theta_X^{(0)}-\Theta_X^{(2)}
\end{equation}
with
\[
    \Theta_X^{(k)}(t):=\sum_{\gamma\in\mathcal P,m\geq 1}T_\gamma \frac{\operatorname{tr}(\alpha^{(k)}_{\gamma,m})}{|\det(I-\mathcal P_{\gamma,m})|}\delta(t-mT_\gamma).
\]
This is the orbitwise identity underlying \eqref{eq:signedorbitdecomposition}. For $t\in(0,\infty)$, each of the summands in \eqref{eq:thetadecomposition} corresponds to the distributional flat trace
\[
    \Theta_X^{(k)}=\operatorname{tr}^\flat\left(e^{-t \mathcal L_X}|_{C^\infty(M;\mathcal E_0^{(k)})}\right)
\]
by the Atiyah--Bott--Guillemin formula \cite{guillemin_spectral_1977}. Jin and Tao use this in \cite[Section 6.1]{jin_counting_2024} to prove that, for every $A>0$, there exists a distribution $G_A^{(k)}\in\mathcal S^\prime(\mathbb R)$ supported in $[0,\infty)$ such that
\begin{equation}\label{eq:thetakremainder}
    \Theta_X^{(k)}(t)=\sum_{\Re\lambda>-A} e^{\lambda t} + G_A^{(k)}\quad\text{in}\;\mathcal D^\prime((0,\infty)).
\end{equation}
The sum is taken over all resonances $\lambda$ for $\mathcal E_0^{(k)}$ with $\Re\lambda>-A$, counted with algebraic multiplicity. The same type of identity holds for $\Theta_X$ if we put
\begin{equation}\label{eq:thetaremainder}
    \Theta_X(t)=\sum_{\Re\lambda>-A} c_\lambda e^{\lambda t} + G_A\quad\text{in}\;\mathcal D^\prime((0,\infty)),
\end{equation}
now with
\begin{equation}\label{eq:GAdistribution}
    G_A := G_A^{(1)} - G_A^{(0)} - G_A^{(2)}\in\mathcal S^\prime (\mathbb R)
\end{equation}
and $c_\lambda$ given by \eqref{eq:thetamultiplicitycoefficient}. The sum in \eqref{eq:thetaremainder} runs over the distinct resonances in the union of the three spectra with $k\in\{0,1,2\}$. Every term with $c_\lambda\neq 0$ satisfies
\[
    -A<\Re\lambda\leq\Lambda_2.
\]
For $\Re\lambda>0$, this follows from \eqref{eq:positivetraceresidue}. For $\Re\lambda\leq0$, it follows from $\Lambda_2\geq0$, cf. Equation \eqref{eq:firstboundslambda}.

Second, fix $A>0$. For each integer $j\geq0$, consider the region
\begin{equation}\label{eq:sectorcounting}
    S_j:=\{z\in\mathbb C:\Re z>-A,\;j\leq|\Im z|<j+1\}.
\end{equation}
By \cite[Equation 6.3]{jin_counting_2024} and complex conjugation symmetry, the number of resonances of each $\mathcal E_0^{(k)}$ in $S_j$, counted with algebraic multiplicity, is bounded by $C(1+j)^3$ for all sufficiently large $j$. Here $C=C(A,k)>0$. The remaining regions contain finitely many resonances by discreteness and the existence of a resonance-free right half-plane for each bundle. Enlarging the constant and using the triangle inequality, we obtain
\begin{equation}\label{eq:boundcLambda}
    \sum_{\lambda\in S_j}|c_\lambda|\lesssim (1+j)^3\quad\text{for all}\;j\geq0.
\end{equation}
This gives an upper bound on the sum of the absolute values of the coefficients $c_\lambda$ for the resonances in the strips $S_j$.

Third, consider
\begin{equation}\label{eq:periodsinfimum}
    T_{\ast}:=\inf_{\gamma\in\mathcal P}T_\gamma>0.
\end{equation}
Choose $0<2\delta<T_{\ast}$ and take a smooth function $\eta:\mathbb R\rightarrow\mathbb R$ such that
\[
    \eta(t)=\begin{cases}
    0&\text{for}\;\;t\leq \delta,\\
    1&\text{for}\;\; t\geq 2\delta.
    \end{cases}
\]
For each time $T>0$, define $f_T:\mathbb R\rightarrow\mathbb R$ by
\[
    f_T(t)= \eta(t) \Psi(T-t).
\]
Since $\eta$ and $\Psi$ are smooth, it follows that $f_T\in C^\infty(\mathbb R)$. The factor $\Psi(T-t)$ is identically zero for $t\geq T$, while $\eta(t)=0$ for $t\leq\delta$, so
\begin{equation}\label{eq:supportfT}
    \operatorname{supp} f_T\subset [\delta, T].
\end{equation}
Since $\eta(mT_\gamma)=1$ for every $\gamma\in\mathcal P$ and $m\geq 1$, it can be checked that Equation \eqref{eq:thetadistribution} gives $\langle\Theta_X,f_T\rangle=C_{\operatorname{tw}}(T)$. Testing \eqref{eq:thetaremainder} against $f_T$ therefore yields
\begin{equation}\label{eq:ctwT}
    C_{\operatorname{tw}}(T)=\sum_{\Re\lambda>-A}c_\lambda I_\lambda(T)+\langle G_A,f_T\rangle\;\;\text{with}\;\; I_\lambda(T)=\int_{\mathbb R}e^{\lambda t} f_T(t) dt.
\end{equation}
All derivatives of the functions $\Psi$ and $\eta$ are bounded. Hence, there exist constants $c_j>0$ such that
\begin{equation}\label{eq:auxbound4}
    \|f_T^{(j)}\|_{L^\infty(\mathbb R)}\leq c_j \quad\text{for all}\, j\geq 0.
\end{equation}
Since the support of $f_T$ has length at most $T$, we have in fact
\begin{equation}\label{eq:auxbound1}
    \|f_T^{(j)}\|_{L^{1}(\mathbb R)}\leq c_j (1+T).
\end{equation}
Now, write $\lambda=u+i\xi$ for each resonance appearing in $\Theta_X$ such that $c_\lambda\neq0$, so $-A<u\leq\Lambda_2$. On the support of $f_T$, it follows that
\begin{equation}\label{eq:auxbound2}
    e^{ut}\leq e^{t\Lambda_2}\leq e^{T\Lambda_2}.
\end{equation}
This is a consequence of \eqref{eq:supportfT} and the fact that $\Lambda_2$ is non-negative. Choose an integer $\ell\geq1$, which will be kept arbitrary up until the end of the argument. The product rule gives
\[
    \partial_t^\ell(e^{ut} f_T)=e^{ut} \sum_{j=0}^\ell \binom{\ell}{j} u^{\ell-j} f_T^{(j)}.
\]
Let $R :=\max\{A, \Lambda_2\}$. For fixed $A$, $\ell$ and $\eta$, the following bounds for $\partial_t^\ell(e^{ut}f_T)$ and $I_\lambda(T)$ are uniform in $T$ and in the resonances under consideration. Taking into account the previous bounds for $f_T$, we get
\begin{align}\label{eq:auxbound3}
        \|\partial_t^\ell(e^{ut} f_T)\|_{L^1(\mathbb R)}&\leq e^{T\Lambda_2} \sum_{j=0}^\ell \binom{\ell}{j}R ^{\ell-j} \|f_T^{(j)}\|_{L^1(\mathbb R)}\lesssim e^{T\Lambda_2}(1+T).
\end{align}
There are two cases to distinguish. Suppose first that $|\xi|<1$. Then, the expression for $I_\lambda$ and \eqref{eq:auxbound1}--\eqref{eq:auxbound2} directly show
\[
    |I_\lambda(T)|\leq \| e^{ut} f_T\|_{L^1(\mathbb R)}\lesssim e^{\Lambda_2 T}(1+T).
\]
Assume now that $|\xi|\geq1$. Integrating by parts $\ell$ times yields
\[
    I_\lambda(T)=\frac{(-1)^\ell}{(i\xi)^\ell}\int_{\mathbb R} e^{i\xi t}\partial_t^\ell(e^{ut} f_T) dt.
\]
There are no boundary terms here because $f_T$ is compactly supported in $\mathbb R$. From \eqref{eq:auxbound3}, it follows that
\[
    |I_\lambda(T)|\lesssim |\xi|^{-\ell} e^{T\Lambda_2}(1+T).
\]
Consequently, in both cases this means
\[
    |I_\lambda(T)|\lesssim (1+T) e^{\Lambda_2 T}(1+|\Im\lambda|)^{-\ell}.
\]
Choosing $\ell=5$ and summing directly over the regions $S_j$, taking into account \eqref{eq:boundcLambda}, we obtain
\begin{align*}
    \sum_{\Re\lambda>-A}|c_\lambda I_\lambda(T)|\lesssim (1+T)e^{\Lambda_2T}
        \sum_{j=0}^\infty(1+j)^{-5}\sum_{\lambda\in S_j}|c_\lambda|\lesssim (1+T)e^{\Lambda_2T}\sum_{j=0}^\infty(1+j)^{-2}.
\end{align*}
Since the last series converges, this shows
\begin{equation}\label{eq:ctwTestimate1}
    \sum_{\Re\lambda>-A}|c_\lambda I_\lambda(T)|\leq C_1(1+T)e^{\Lambda_2 T}
\end{equation}
for some $C_1=C_1(A,\eta)>0$. Let us bound the contribution to $C_{\operatorname{tw}}$ coming from $\langle G_A,f_T\rangle$. For this, recall that $G_A$ is a tempered distribution by \eqref{eq:GAdistribution}, and hence
\[
    |\langle G_A,f\rangle|\lesssim \sum_{j=0}^q\sup_{t\in\mathbb R}\big(1+|t|\big)^q|f^{(j)}(t)|
\]
for some integer $q=q(A)$ and all functions $f\in\mathcal S(\mathbb R)$. Therefore, taking $f=f_T$ and using \eqref{eq:supportfT} and \eqref{eq:auxbound4}, we obtain
\begin{equation}\label{eq:ctwTestimate2}
    |\langle G_A,f_T\rangle|\leq C_2(1+T)^q
\end{equation}
for some $C_2=C_2(A,\eta)>0$. Combining \eqref{eq:ctwTestimate1} and \eqref{eq:ctwTestimate2} thus yields
\begin{equation}\label{eq:ctwTauxbound}
    |C_{\operatorname{tw}}(T)|\leq C_1(1+T)e^{\Lambda_2 T}+C_2(1+T)^q.
\end{equation}
Since $\Lambda_2\geq0$, denoting $q_0:=\max\{1,q\}$, we can write
\[
    |C_{\operatorname{tw}}(T)|\leq C_3 (1+T)^{q_0}e^{\Lambda_2T}.
\]
Taking logarithms in the corresponding bound for $1+|C_{\operatorname{tw}}(T)|$, dividing by $T$ and extracting the upper limit gives
\begin{equation}\label{eq:auxlambdapm1}
    \Lambda_{\operatorname{tw}}=\limsup_{T\to\infty}\frac{1}{T}\log(1+|C_{\operatorname{tw}}(T)|)\leq \Lambda_2.
\end{equation}

\subsection{The reverse inequality coming from $\boldsymbol{\Theta_X}$}\label{sub:upperbound}

It remains to prove the reverse inequality $\Lambda_2\leq \Lambda_{\operatorname{tw}}$. The proof is divided into two steps. The first one is a preliminary estimate on the Laplace transform of $C_{\operatorname{tw}}$ and the second one is a holomorphicity argument.

First, denote the Laplace transform of the function $C_{\operatorname{tw}}$ by
\begin{equation}\label{eq:laplacecpm}
    L(s):=\mathcal L C_{\operatorname{tw}}(s) = \int_0^\infty e^{-st} C_{\operatorname{tw}}(t) dt.
\end{equation}
Let $s\in\mathbb C_h$ and set $\sigma:=\Re s>h_{\operatorname{top}}(X)$. To see that this integral converges absolutely, observe that
\[
    \sum_{\gamma\in\mathcal P,\,m\geq1}T_\gamma
    \int_0^\infty e^{-\sigma t}\Psi(t-mT_\gamma) dt
    =K(\sigma)H_X(\sigma)<\infty.
\]
This uses the change of variable $u=t-mT_\gamma$, taking into account that $\Psi(u)=0$ for $u\leq0$. The sum $H_X(\sigma)$ is finite by \eqref{eq:auxmajorand1}, and $0\leq\Psi\leq1$ gives
\[
    0\leq K(\sigma)\leq\frac{1}{\sigma}<\frac{1}{h_{\operatorname{top}}(X)}.
\]
Since $|\chi_\gamma^m|=1$, Fubini's theorem allows us to integrate the series for $C_{\operatorname{tw}}$ term by term in \eqref{eq:laplacecpm}. The same change of variable gives
\begin{equation}\label{eq:comparisonlaplace}
    L(s)=K(s)F_X(s)\;\;\text{for}\; s\in\mathbb C_h.
\end{equation}
Since $K$ and $F_X$ are both holomorphic on $\mathbb C_h$ by Subsections \ref{sub:prelipsi} and \ref{sub:holomorphicityFX}, this shows that $L$ is holomorphic there.

Second, observe that for every $r>\Lambda_{\operatorname{tw}}$ there exists a constant $C=C(r)>0$ such that
\begin{equation}\label{eq:contradictionaux1}
    |C_{\operatorname{tw}}(t)|\leq Ce^{rt}\;\;\text{for all}\;\; t\geq 0.
\end{equation}
Indeed, by the definition of $\Lambda_{\operatorname{tw}}$, we can find $t_0>0$ such that
\[
    \frac{1}{t}\log\big(1+|C_{\operatorname{tw}}(t)|\big)\leq r\;\;\text{for all}\; t\geq t_0.
\]
Multiplying by $t$ and exponentiating gives \eqref{eq:contradictionaux1} for $t\geq t_0$. Since the sum $C_{\operatorname{tw}}$ is locally bounded, increasing $C$ makes this inequality hold for all $t\geq 0$. Now, let us see that $L$ in \eqref{eq:laplacecpm} is holomorphic on the open half-plane
\[
    \mathbb C_{\Lambda}:=\{s\in\mathbb C:\Re s>\Lambda_{\operatorname{tw}}\}. 
\]
For this, fix a compact set $E\subset\mathbb C_{\Lambda}$ and set
\[
    \sigma_0:=\min_{s\in E}\Re s.
\]
Choose a real number $r>0$ such that $\Lambda_{\operatorname{tw}}<r<\sigma_0$. For every $s \in E$, the estimate in Equation \eqref{eq:contradictionaux1} gives
\[
    |e^{-st}C_{\operatorname{tw}}(t)| \leq Ce^{-(\sigma_0-r)t}\quad\text{for all}\; t\geq 0.
\]
For each fixed $t\geq0$, the integrand appearing in $L$ is entire in the variable $s$, and the right-hand side of this equation gives an integrable majorant independent of $s\in E$. Since $E\subset\mathbb C_\Lambda$ is arbitrary, the theorem on holomorphic parameter integrals shows that $L$ is holomorphic on $\mathbb C_\Lambda$. Now, since $\Lambda_{\operatorname{tw}}\geq0$ by definition and $K$ is holomorphic and non-zero on $\mathbb C_+$, the quotient $L/K$ is holomorphic on $\mathbb C_\Lambda$. By \eqref{eq:comparisonlaplace},
it agrees with $F_X$ on $\mathbb C_h$. By uniqueness of meromorphic
continuation, the function $F_X$ is therefore holomorphic throughout
$\mathbb C_\Lambda$. Since every closed 2-form
resonance with positive real part is a pole of $F_X$ by the spectral
residue formula \eqref{eq:positivetraceresidue}, we conclude that
\begin{equation}\label{eq:auxlambdapm2}
    \Lambda_2\leq\Lambda_{\operatorname{tw}}.
\end{equation}
Together with the inequality from Subsection \ref{sub:lowerbound}, this finally gives
\begin{equation}\label{eq:sup2formccl}
    \Lambda_2=\Lambda_{\operatorname{tw}}.
\end{equation}
Combining this equality with Lemma \ref{lemma:viscous}, we obtain the lower bound $\Lambda_{\operatorname{tw}}\leq \gamma_0$.

\section{Proof of the genericity assertion in Theorem \ref{thm:main}}\label{section:proofgenericity}

The first objective of this section is to show that the set of flows
\[
    \mathcal W_\mu:=\{X\in\mathcal A_\mu:\Lambda_{\operatorname{tw}}(X)>0\}
\]
is open and dense in $\mathcal A_\mu$ with the $C^\infty$-topology. The genericity assertion in Theorem \ref{thm:main} then follows directly from the lower bound $\Lambda_{\operatorname{tw}}(X)\leq \gamma_0$ we just proved. In the first subsection, to obtain openness of $\mathcal W_\mu$, we use the persistence of resonances under small perturbations together with Lemma \ref{lemma:2formresonanceisomorphism}. Then, to prove density, we argue by contradiction in the space of time changes $X/a$. These all preserve the oriented trajectories of $X$ while allowing the periods of its closed orbits to vary. The argument runs from the second to the sixth subsection, using mainly statistical and ergodic ideas. Finally, in the seventh and eighth subsections, we use Moser's trick to restore the metric volume form and an elliptic estimate to control how close the correcting diffeomorphism is to the identity.

\subsection{Setup and persistence of positive resonances under perturbations}\label{sub:positiveclocks} Consider the set of smooth, strictly positive functions on $M$, denoted by
\[
    \mathcal C:=\big\{a\in C^\infty(M): \min_{x\in M} a(x)>0\big\}.
\]
Fix $X\in\mathcal A_\mu$. A \textit{time-change} or \textit{reparametrization} of $X$ is a rescaling
\[
    X_a:= X/a\in C^\infty(M;TM).
\]
The resulting field $X_a$ is automatically Anosov. It has the same orbits as $X$, with possibly different periods, and the local first-return maps are unchanged. The functions $a$ are chosen strictly positive so the orientation signs $\chi_\gamma$ remain the same. Cartan's formula shows that $X_a$ preserves $\mu_a:=a\mu$. The flow generated by $X_a$ is written
\[
    \varphi^a :\mathbb R\times M\rightarrow M.
\]
Let us first prove that $\mathcal W_\mu$ is open in $\mathcal A_\mu$ with the $C^\infty$-topology and that
\[
    \mathcal C_+(X) :=\{a\in \mathcal C:\Lambda_{\operatorname{tw}}(X_a)>0\}
\]
is open in $\mathcal C$.

Let $\mathcal A$ be the set of smooth Anosov vector fields on $M$, volume-preserving or not, and define $\mathcal W$ as the set of fields $X\in \mathcal A$ that have a resonance with positive real part for the transport of 2-forms. Fix $X\in\mathcal W$ and denote by $\lambda_0\in\mathbb C$ one such resonance for $X$. Consider an arbitrary, smooth one-parameter family of vector fields
\[
    \{X(s):s\in\mathbb R\}\subset \mathcal A\quad\text{with}\quad X(0)=X.
\]
Choose a closed disk $D\subset\{z\in\mathbb C:\Re z>0\}$ containing $\lambda_0$ in its interior and no other 2-form resonance of $X$. Take the projectors
\begin{equation}\label{eq:rieszprojectors}
    \Pi_s:=\frac{1}{2\pi i}\oint _{\partial D} (z+\mathcal L_{X(s)})^{-1} dz.
\end{equation}
There exists $s_1>0$ such that, for all $s\in(-s_1,s_1)$, the projector $\Pi_s$ has constant rank equal to the algebraic multiplicity of $\lambda_0$ as a resonance of $-\mathcal L_X$ on 2-forms. See Guedes Bonthonneau's paper \cite{bonthonneau_perturbation_2020} for the basics of perturbation theory for scalar resonances, and Ceki{\'c} and Paternain's extension in \cite[Lemma 6.2]{cekic_resonant_2020} for the precise result. Consequently, every field $X(s)$ with $s\in(-s_1,s_1)$ has at least one resonance in $D$ and belongs to $\mathcal W$. This gives openness of $\mathcal W$ in $\mathcal A$ ``along every smooth curve'' passing through $X$. If $\mathcal W$ were not open in the $C^\infty$-topology, there would be a sequence of vector fields $\{X_n\in \mathcal A:n\in\mathbb N\}$, with $X_n\notin \mathcal W$, converging to $X\in\mathcal W$. After taking a sufficiently rapidly convergent subsequence, one can interpolate these fields by a smooth curve of Anosov vector fields with $X(0)=X$ and $X(t_n)=X_n$, where $t_n\to0$. This contradicts openness along that curve. By Lemma \ref{lemma:2formresonanceisomorphism}, all generalized 2-form states at resonances such as $\lambda_0$ are closed for a volume-preserving field. Thus, by \eqref{eq:sup2formccl}, we have $\mathcal W_\mu=\mathcal W\cap\mathcal A_\mu$. We deduce that $\mathcal W_\mu$ is open in $\mathcal A_\mu$ with the $C^\infty$-topology.

Returning to the case of a fixed field $X\in\mathcal A_\mu$, consider the map
\[
    r:\mathcal C\rightarrow\mathcal A,\quad a\mapsto X/a.
\]
This is continuous in the $C^\infty$-topology. Each field $X_a$ is Anosov and volume-preserving, so the same characterization as in \eqref{eq:sup2formccl} gives
\[
    \mathcal C_+(X)=r^{-1}(\mathcal W).
\]
Since $\mathcal W$ is open in $\mathcal A$, its preimage $\mathcal C_+(X)$ is open in $\mathcal C$. 

\subsection{Temperedness of the orbit distribution}\label{sub:temperedness}

The proof that $\mathcal C_+(X)$ is dense in $\mathcal C$ is organized in several parts. In this subsection, we start with a preliminary estimate. Consider a field $X\in \mathcal A_\mu$ with $\Lambda_{\operatorname{tw}}(X)=0$. Let $\Theta_X$ denote its weighted orbit distribution, defined in Equation \eqref{eq:thetadistribution}. For each $A>0$, we recall that the resonance count in \cite{jin_counting_2024} and the arguments in Section \ref{section:lowerbound} give
\[
    \Theta_X(t)=\sum_{\Re\lambda>-A}c_\lambda e^{\lambda t}+G_A\quad \text{in}\quad \mathcal D^\prime((0,\infty)).
\]
The remainder $G_A\in\mathcal S^\prime(\mathbb R) $ is a distribution supported in $[0,\infty)$. The coefficients $c_\lambda$ are the weights in Equation \eqref{eq:thetamultiplicitycoefficient}. Since we assume $\Lambda_{\operatorname{tw}}(X)$ vanishes, Section \ref{section:lowerbound} shows that all the non-zero coefficients $c_\lambda$ come from resonances whose real part is non-positive. Let us prove that $\Theta_X$ extends to a tempered distribution. For this, recall the infimum $T_\ast>0$ from \eqref{eq:periodsinfimum} and choose a smooth cutoff $\eta:\mathbb R\rightarrow\mathbb R$ satisfying
\[
    \eta(t)=
    \begin{cases}
        0\;\text{for}\; t\leq T_\ast/3,\\
        1\;\text{for}\; t\geq 2 T_\ast /3.
    \end{cases}
\]
Take $\phi\in C^\infty_c(\mathbb R)$ and consider the pairing
\begin{equation}\label{eq:testpairingtheta}
    \langle\eta\Theta_X,\phi\rangle =\sum_{\Re\lambda>-A}c_\lambda \int_{\mathbb R}e^{\lambda t}\eta(t)\phi(t) dt +\langle\eta G_A,\phi\rangle.
\end{equation}
We introduce the cutoff to restrict ourselves to positive times and avoid boundary terms in the next calculations. Since $\eta$ equals one at every orbit period, we have $\eta\Theta_X=\Theta_X$, so the left-hand side is in fact $\langle\Theta_X,\phi\rangle$. We now show that the right-hand side extends continuously to Schwartz functions. For this, let $\phi\in\mathcal S(\mathbb R)$ and define the seminorm
\begin{equation}\label{eq:seminorm}
    p_\ell (\phi):=\sum_{j=0}^\ell \sup_{t\in\mathbb R}\big(1+|t|\big)^\ell|\phi^{(j)}(t)|.
\end{equation}
In what follows, we sum only over the resonances with $c_\lambda\neq 0$. Write each as $\lambda=u+i\xi$ and suppose first that $|\xi|\geq 1$. A computation using integration by parts $k$ times, for an integer $k\geq 1$, shows
\begin{equation}\label{eq:auxthetabound1}
    \left|\int_{\mathbb R}e^{\lambda t}\eta(t)\phi(t) dt\right|\leq |\xi|^{-k}\int_{\mathbb R}\Big |\partial_t^k\big(e^{ut}\eta(t)\phi(t)\big)\Big| dt\lesssim |\xi|^{-k}p_{k+2}(\phi).
\end{equation}
Indeed, all resonances summed in $\Theta_X$ satisfy $|u|\leq A$, the exponential factor satisfies $e^{ut}\leq 1$ on the support of $\eta$, and all derivatives of this cutoff are bounded. Second, consider the case $|\xi|<1$. A direct bound on the integrand then shows
\begin{equation}\label{eq:auxthetabound2}
    \left|\int_{\mathbb R}e^{\lambda t}\eta(t)\phi(t) dt\right|\leq \|\eta\|_\infty\|\phi\|_{L^1(\mathbb R)}\lesssim p_{k+2}(\phi).
\end{equation}
For each integer $j\geq 0$, recall the strips $S_j$ from \eqref{eq:sectorcounting}. Equations \eqref{eq:auxthetabound1} and \eqref{eq:auxthetabound2}, together with \eqref{eq:boundcLambda}, give
\[
        \sum_{\lambda\in S_j} \left|c_\lambda\int_{\mathbb R}e^{\lambda t}\eta(t)\phi(t) dt\right| \lesssim (1+j)^{-k}p_{k+2}(\phi) \sum_{\lambda\in S_j}|c_\lambda| \lesssim (1+j)^{3-k}p_{k+2}(\phi).
\]
For fixed $X$, $A$, $k$ and $\eta$, the implicit constants in these estimates are uniform in $\lambda$, $j$ and $\phi$. Choosing a fixed integer $k>4$ and summing over $j$, we finally obtain
\[
        \sum_{\Re\lambda>-A} \left|c_\lambda\int_{\mathbb R}e^{\lambda t}\eta(t)\phi(t) dt\right| \lesssim p_{k+2}(\phi)\sum_{j=0}^{\infty}(1+j)^{3-k}\lesssim p_{k+2}(\phi).
\]
For the remainder term $\langle \eta G_A,\phi\rangle$, note that the cutoff $\eta$ and all its derivatives are bounded, hence $\eta G_A$ is directly a tempered distribution. The right-hand side of \eqref{eq:testpairingtheta} therefore defines a continuous functional on Schwartz functions, agreeing with $\Theta_X$ on compactly supported smooth test functions. This sum thus extends to a tempered distribution, i.e. $\Theta_X\in\mathcal S^\prime(\mathbb R)$.

\subsection{Uniform bounds for some Gaussian orbit probes}\label{sub:polynomialtracebounds}

The objective of this subsection is to establish one of the key bounds in the proof that $\mathcal W_\mu$ is dense. We proceed in two separate steps. The first one introduces the main object to which this bound applies, and in the second one we show the estimate itself. Throughout, fix an arbitrary $X\in\mathcal A_\mu$.

To start with, for $T>0$ and $b\in\mathbb R$, consider
\[
    \phi_{T,b}:\mathbb R\rightarrow\mathbb C:t\mapsto e^{-(t-T)^2} e^{ibt}.
\]
Recall $p_\ell$ from Equation \eqref{eq:seminorm}. For each $\ell\in\mathbb N$, we have
\begin{equation}\label{eq:normpn}
    p_\ell(\phi_{T,b})\lesssim (1+T)^\ell(1+|b|)^\ell.
\end{equation}
To make the notation easier, introduce an index
\[
    i:=(\gamma,m)\in\mathcal P\times \mathbb N
\]
denoting minimal-period orbits $\gamma$ and their repetitions $m\geq 1$. Let
\[
    r_i:\mathcal C\rightarrow\mathbb R
\]
be the function that assigns to each $a\in\mathcal C$ the period of the orbit indexed by $i$ after $X$ has been rescaled to $X_a$. If $T_i:=m T_\gamma$ denotes the original period of the orbit corresponding to $i$, then $r_i$ can be written as
\begin{equation}\label{eq:periodchange}
    r_i(a)=m\int_0^{T_\gamma}a(\varphi_t(x)) dt,\quad \text{for any}\;x\in\gamma.
\end{equation}
This shows that $r_i$ is a continuous map. Now, we define the \textit{Gaussian orbit probe}
\begin{equation}\label{eq:gaussianclockprobe}
    Q_{T,b}(a):=\sum_{i=(\gamma,m)}\frac{\chi_\gamma^m}{m}r_i(a)e^{-(r_i(a)-T)^2}e^{ibr_i(a)}.
\end{equation}
The Gaussian factor weighs the orbits of $X_a$ whose periods are close to $T$, while the oscillatory factor responds to changes in these periods under time-change perturbations. Let us see that this series does converge and, furthermore, it defines a continuous function
\begin{equation}\label{eq:Qtbfunction}
    Q_{T,b}:\mathcal C\rightarrow\mathbb C.
\end{equation}
Consider the auxiliary series $H_X$ from \eqref{eq:auxiliaryseries}. Choose $\sigma>h_{\operatorname{top}}(X)$. Recall that $H_X(\sigma)$ is then finite by \eqref{eq:auxmajorand1}, and observe that
\begin{equation}\label{eq:repeatedorbitcount}
    \#\{i\in\mathcal P\times\mathbb N:T_i\leq s\}\leq \frac{e^{\sigma s}}{T_\ast}H_X(\sigma)\quad\text{for all }s\geq 0.
\end{equation}
Fix $a_0\in\mathcal C$. This is a strictly positive function. Equation \eqref{eq:periodchange} shows that there exist a $C^0$-neighborhood $\mathcal V$ of $a_0$ in $\mathcal C$ and constants $c,C>0$ such that, uniformly in the orbit index $i$, the rescaled periods satisfy
\begin{equation}\label{eq:scaledperiodbounds}
    cT_i\leq r_i(a)\leq CT_i\quad\text{for every}\,a\in\mathcal V.
\end{equation}
Suppose that $T$ is in a fixed compact interval $[T_-,T_+]$. If $cT_i\geq 2T_+$, then \eqref{eq:scaledperiodbounds} implies that $r_i(a)-T\geq cT_i/2$. Therefore, we have
\begin{equation}\label{eq:Qtbtermbound}
    \left|\frac{\chi_\gamma^m}{m}r_i(a)e^{-(r_i(a)-T)^2}e^{ibr_i(a)}\right|\lesssim T_\gamma e^{-\sigma T_i}.
\end{equation}
The implicit constant here does not depend on $a\in\mathcal V$, $T\in[T_-,T_+]$ and $b\in\mathbb R$. The right-hand side sums to $H_X(\sigma)$. Each summand is continuous in the three parameters, so locally uniform convergence implies joint continuity of $Q_{T,b}(a)$ in $a$, $T$ and $b$. This finishes the preliminary construction.

Now, take a function $a\in\mathcal C$ such that $\Lambda_{\operatorname{tw}}(X_a)=0$. In this case, the sum $\Theta_{X_a}$ defines a tempered distribution by Subsection \ref{sub:temperedness}. Since the seminorms $p_\ell$ generate the Schwartz topology, Equation \eqref{eq:normpn} gives, after increasing the exponent if necessary, constants $C_0,\ell_0>0$ such that
\begin{equation}\label{eq:individualgaussianbound}
    \left|\langle\Theta_{X_a},\phi_{T,b}\rangle\right|\leq C_0(1+T+|b|)^{\ell_0}.
\end{equation}
Here $C_0$ and $\ell_0$ may depend on $X_a$, but are independent of $T$ and $b$. In particular, the pairing $\langle\Theta_{X_a},\phi_{T,b}\rangle$ is well-defined and
\[
    Q_{T,b}(a)=\langle\Theta_{X_a},\phi_{T,b}\rangle.
\]
This identity follows by pairing $\Theta_{X_a}$ with compactly supported cutoffs of $\phi_{T,b}$, then passing to the limit using convergence in the Schwartz topology and absolute convergence of $Q_{T,b}$. Suppose there is a non-empty open set $\mathcal U\subset\mathcal C$ such that $\Lambda_{\operatorname{tw}}(X_a)=0$ for every $a\in\mathcal U$. For each $n\geq1$, now define
\begin{equation}\label{eq:definitionsetsen}
    E_n:=\left\{a\in\mathcal U:|Q_{T,b}(a)|\leq n(1+T+b)^n\;\text{for all}\;T\geq1,\ b\geq0\right\}.
\end{equation}
Continuity of $Q_{T,b}$ makes every $E_n$ closed relative to $\mathcal U$. For each $a\in\mathcal U$, choosing an integer $n\geq\max\{C_0,\ell_0,1\}$ in \eqref{eq:individualgaussianbound} gives $a\in E_n$. Hence
\[
    \mathcal U=\bigcup_{n\geq1}E_n.
\]
Since $\mathcal U$ is an open subset of $C^\infty(M;\mathbb R)$, by Baire's theorem there exists a set $E_n$ with non-empty relative interior $\mathcal U_0$. In other words, there are constants $C,\ell>0$ such that
\begin{equation}\label{eq:uniformgaussianbound}
    |Q_{T,b}(a)|\leq C(1+T+b)^\ell\quad\text{for all}\;a\in\mathcal U_0,\ T\geq1,\ b\geq0.
\end{equation}
It is important to emphasize, for the next parts of the proof, that both $C$ and $\ell$ are independent of the function $a$ on the left-hand side once it is within $\mathcal U_0$.

\subsection{A suitable choice of periodic orbits}\label{sub:separatingorbits}

In this subsection we construct the family of time-change perturbations that we will later insert into $Q_{T,b}$ to obtain a contradiction with \eqref{eq:uniformgaussianbound}. To keep track of the shifts this introduces in the flow, the idea is to use bump functions whose orbit integrals distinguish each selected orbit from every other minimal-period orbit of $X$. This is further refined by making the support radii of the bumps decrease polynomially in the periods of the fixed orbits.

\begin{lemma}\label{lemma:polynomialorbittubes}
    Consider $X\in\mathcal A_\mu$. There exist constants $c>0$ and $q>1$, and a sequence of times $\{T_n:n\in\mathbb N\}$ with $T_n\rightarrow\infty$, such that, for each $n\in\mathbb N$, one can find a finite family of orbits $\mathcal G_n\subset \mathcal P$ satisfying
        \begin{equation}\label{eq:exponentialcount}
            \#\mathcal G_n\geq e^{cT_n} \quad\text{and}\quad |T_\gamma-T_n|\leq\frac{1}{4}\quad\text{for every }\gamma\in\mathcal G_n.
        \end{equation}
    Choose $n\in\mathbb N$ and define $d_n:=T_n^{-q}$. Fix an orbit $\gamma\in\mathcal G_n$ and take its metric neighborhood
    \[
        U_{n}(\gamma):=\{x\in M:\operatorname{dist}_g(x,\gamma)<d_n\}.
    \]
    Then, for every orbit $\gamma^\prime\in\mathcal P$ different from $\gamma$, there exists $x\in\gamma^\prime$ such that $\operatorname{dist}_g(x,\gamma)\geq d_n$. That is, no minimal-period orbit other than $\gamma$ is entirely contained in the metric neighborhood $U_{n}(\gamma)$.
\end{lemma}

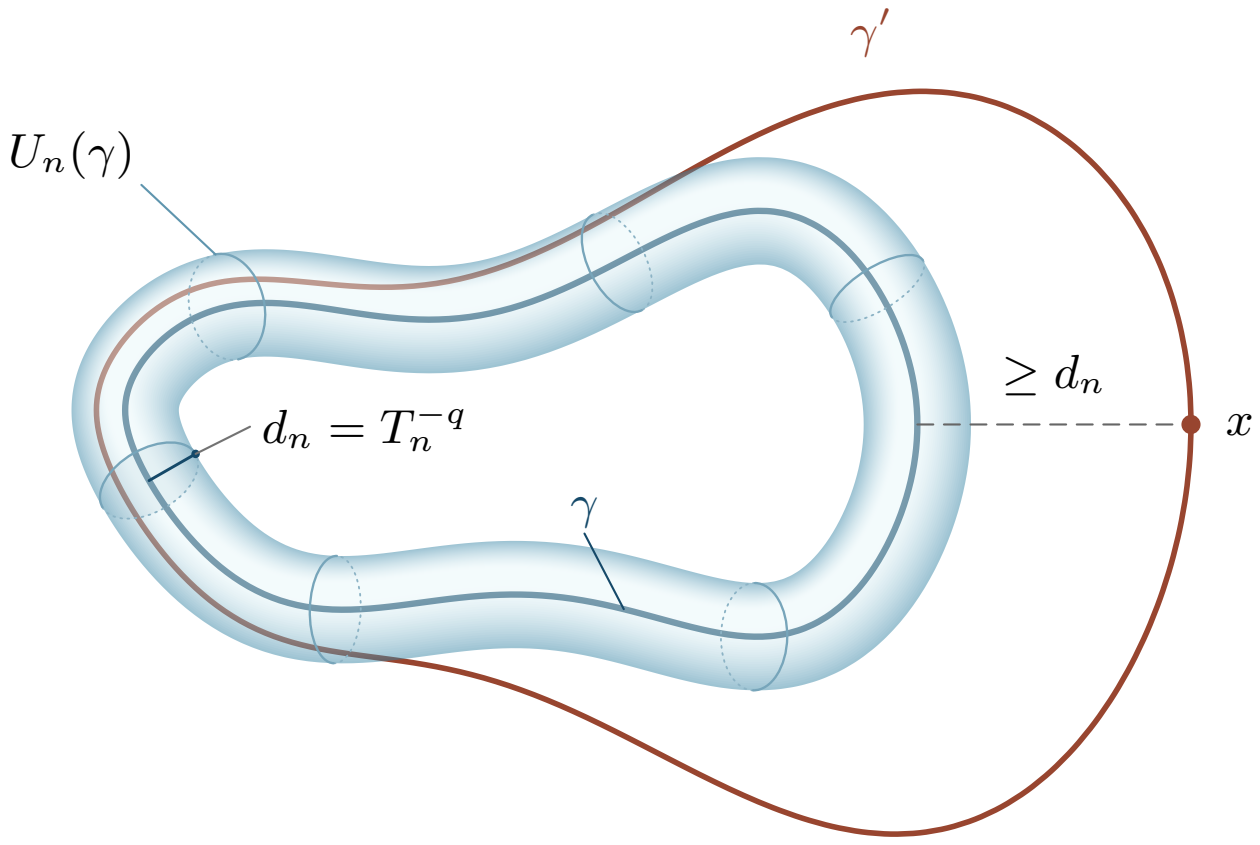
\begin{figure}[htbp]
  \centering
  \begin{tikzpicture}[font=\small,line cap=round,line join=round,
    declare function={
      % Elevation of the orthographic view; all angles are in degrees.
      orbEl=40;
      orbUp(\y,\z)=sin(orbEl)*\y+cos(orbEl)*\z;
      orbHeight(\t)=.32*sin(2*\t+26)+.11*sin(3*\t-34)
                     +.46*sin(\t)^2*sin(3*\t-14);
      orbSlope(\t)=.64*cos(2*\t+26)+.33*cos(3*\t-34)
                    +.46*(sin(2*\t)*sin(3*\t-14)+3*sin(\t)^2*cos(3*\t-14));
      orbBump(\t)=((1+cos(\t))/2)^2;
      orbOffset(\t)=.19+1.62*orbBump(\t);
      orbLift(\t)=.11*sin(\t)+(.70*sin(2*\t)-.43*(1-cos(2*\t)))*orbBump(\t);
    }]
    \definecolor{coreblue}{HTML}{154969}
    \definecolor{orbitred}{HTML}{98452F}
    \definecolor{tubeshadow}{HTML}{3684A5}
    \definecolor{tubelight}{HTML}{E7F7FA}
    \definecolor{sectionblue}{HTML}{5F95AE}
    \def\tuberadius{.355} % Euclidean radius in model units (cm).

    % gamma(t) = (2.62 cos t, 2.13 sin t, orbHeight(t)).
    % Its horizontal projection is a simple ellipse, so it is an unknot.
    % The viewing map is (x,y,z) -> (x, orbUp(y,z)).
    \path[save path=\orbTubeProjectedCore]
      plot[smooth cycle,domain=0:357,samples=120,variable=\t]
      ({2.62*cos(\t)},{orbUp(2.13*sin(\t),orbHeight(\t))});
    \draw[coreblue,line width=1.2pt,use path=\orbTubeProjectedCore];
    \draw[orbitred,line width=1.05pt]
      plot[smooth cycle,domain=0:357,samples=120,variable=\t]
      ({(2.62+orbOffset(\t))*cos(\t)},
       {orbUp((2.13+orbOffset(\t))*sin(\t),orbHeight(\t)+orbLift(\t))});
    \coordinate (witness) at (4.43,{orbUp(0,orbHeight(0))});
    \coordinate (nearest) at (2.62,{orbUp(0,orbHeight(0))});
    \coordinate (corelabel) at
      ({2.62*cos(285)},{orbUp(2.13*sin(285),orbHeight(285))});
    \coordinate (otherlabel) at
      ({(2.62+orbOffset(53))*cos(53)},
       {orbUp((2.13+orbOffset(53))*sin(53),orbHeight(53)+orbLift(53))});

    % The projected tube is the radius-r envelope of the projected core.
    % Composite the surface in one transparent layer so both orbits show through.
    \begin{scope}[transparency group,opacity=.48]
      \draw[tubeshadow,line width={2*\tuberadius cm},use path=\orbTubeProjectedCore];
      \foreach \k in {1,...,26}{
        \pgfmathsetmacro{\blend}{100*(1-(1-\k/26)^1.55)}
        \pgfmathsetlengthmacro{\bandwidth}{2*\tuberadius cm*(1-.82*\k/26)}
        \pgfmathsetlengthmacro{\shineX}{-.055cm*\k/26}
        \pgfmathsetlengthmacro{\shineY}{ .115cm*\k/26}
        \draw[tubelight!\blend!tubeshadow,line width=\bandwidth,
          transform canvas={xshift=\shineX,yshift=\shineY},use path=\orbTubeProjectedCore];
      }
    \end{scope}

    % Project selected normal circles.  Solid and dotted arcs distinguish
    % the facing and rear halves. (u,v) is the projected unit tangent and
    % h is the component of the spatial unit tangent toward the viewer.
    \foreach \t in {26,76,138,200,242,306}{
      \pgfmathsetmacro{\cx}{2.62*cos(\t)}
      \pgfmathsetmacro{\cy}{sin(orbEl)*2.13*sin(\t)+cos(orbEl)*orbHeight(\t)}
      \pgfmathsetmacro{\vx}{-2.62*sin(\t)}
      \pgfmathsetmacro{\vy}{sin(orbEl)*2.13*cos(\t)+cos(orbEl)*orbSlope(\t)}
      \pgfmathsetmacro{\vz}{-cos(orbEl)*2.13*cos(\t)+sin(orbEl)*orbSlope(\t)}
      \pgfmathsetmacro{\speed}{veclen(\vx,\vy)}
      \pgfmathsetmacro{\ux}{\vx/\speed}
      \pgfmathsetmacro{\uy}{\vy/\speed}
      \pgfmathsetmacro{\h}{\vz/veclen(\speed,\vz)}
      \pgfmathsetmacro{\ax}{-\tuberadius*\uy}
      \pgfmathsetmacro{\ay}{ \tuberadius*\ux}
      \pgfmathsetmacro{\bx}{-\tuberadius*\h*\ux}
      \pgfmathsetmacro{\by}{-\tuberadius*\h*\uy}
      \begin{scope}[cm={\ax,\ay,\bx,\by,(\cx,\cy)}]
        \ifnum\t=200
          \fill[sectionblue,opacity=.10] (0,0) circle[radius=1];
        \fi
        \draw[sectionblue!72,densely dotted,line width=.35pt]
          (-1,0) arc[start angle=180,end angle=360,radius=1];
        \draw[sectionblue!85,line width=.44pt]
          (1,0) arc[start angle=0,end angle=180,radius=1];
      \end{scope}
      \ifnum\t=200
        \coordinate (radiuscore) at (\cx,\cy);
        \coordinate (radiusrim) at ({\cx+\ax},{\cy+\ay});
      \fi
      \ifnum\t=138
        \coordinate (tubeanchor) at ({\cx-\ax},{\cy-\ay});
      \fi
    }

    \draw[black!60,thin,densely dashed] (nearest) -- (witness)
      node[midway,above=2pt,text=black] {$\geq d_n$};
    \fill[orbitred] (witness) circle[radius=1.8pt] node[right=3pt,text=black] {$x$};
    \node[orbitred,above=4pt] at (otherlabel) {$\gamma'$};
    \draw[coreblue,thin] (corelabel) -- ++(-.26,.50)
      node[above,inner sep=1pt] {$\gamma$};
    \draw[sectionblue,thin] (tubeanchor) -- ++(-.49,.46)
      node[above left,inner sep=1pt,text=black] {$U_n(\gamma)$};
    \draw[coreblue,line width=.55pt] (radiuscore) -- (radiusrim);
    \fill[coreblue] (radiusrim) circle[radius=.8pt];
    \draw[black!55,thin] (radiusrim) -- ++(.36,.18)
      node[right,inner sep=2pt,text=black] {$d_n=T_n^{-q}$};
  \end{tikzpicture}
    \caption{For fixed $n$, the family $\mathcal G_n$ contains at least $e^{cT_n}$ minimal-period orbits, all with periods in $[T_n-1/4,T_n+1/4]$. The shaded band represents the metric
    neighborhood of one selected orbit $\gamma\in\mathcal G_n$. A different minimal-period orbit $\gamma'$ may enter this neighborhood, as drawn, but always contains a point $x$ with $\operatorname{dist}_g(x,\gamma)\geq d_n$.}
\end{figure}

The proof of this lemma is in Appendix \ref{sub:tubesproof}. The main idea is to use symbolic dynamics to keep track of the returns to a transverse section of a suspended horseshoe of $X$ and to construct $\mathcal G_n$ from this coding. See \cite[Section 2.5]{katok_introduction_1995} for a short overview of the topic. Now, choose $n$ sufficiently large and put $\delta_n:=d_n/5$. Take a maximal $\delta_n$-separated family of points, which we denote by
\begin{equation}\label{eq:separatedpoints}
    \mathcal V_n:=\{x_1,x_2,\ldots,x_{r(n)}\}\subset M.
\end{equation}
For each $j\in\{1,2,\ldots,r(n)\}$, let $\phi_j\in C^\infty_c(M)$ be a function such that
\begin{equation}\label{eq:separatedbumps}
    0\leq \phi_j\leq 1\quad\text{and}\quad \phi_j(x)=\begin{cases}
        1\;&\text{if}\; x\in B(x_j,2\delta_n),\\
        0\;&\text{if}\; x\notin B(x_j,3\delta_n).
    \end{cases}
\end{equation}
These bump functions can be chosen with uniformly bounded overlap and derivative estimates such that
\begin{equation}\label{eq:separatingbumpbounds}
    \sum_{j=1}^{r(n)}\phi_j(x)^2\leq C_1\quad\text{and}\quad  \sum_{j=1}^{r(n)}|\nabla^k\phi_j(x)|\leq C_2 \delta_n^{-k}, \quad k\geq 0.
\end{equation}
The constants $C_1,C_2>0$ are independent of $n$ and $x$ for fixed $k$. For each index $i=(\gamma,m)\in\mathcal P\times\mathbb N$, choose a point $x\in\gamma$ and define the vector $\mathbf{v_i}\in\mathbb R^{r(n)}$ whose components are
\[
    (\mathbf{v_i})_j :=m\int_0^{T_\gamma} \phi_j(\varphi_t(x))dt.
\]
It can be checked that $\mathbf{v_i}$ does not depend on the choice of base point $x$. Also, it is clear that
\begin{equation}\label{eq:boundintegralvectors}
    |\mathbf{v_i}|\lesssim mT_\gamma
\end{equation}
by Equation \eqref{eq:separatingbumpbounds}. Set 
\[
    V_0:=\max_{x\in M}|X(x)|_g>0.
\]
We claim that, for all $i=(\gamma,1)$ with $\gamma\in\mathcal G_n$, there is a ``bump separation'' between orbits
\begin{equation}\label{eq:orbitintegralseparation}
    |\mathbf{v_i}-\mathbf{v_k}|\geq \delta_n/V_0\quad\text{for every}\;k\in\mathcal P\times \mathbb N,\; k\neq i.
\end{equation}
Here, we denote by $|\,\cdot\,|$ the Euclidean $\mathbb R^{r(n)}$-norm. Let us write $k=(\gamma^\prime,m)$ and first suppose that $\gamma^\prime$ is a geometric orbit different from $\gamma$. Lemma \ref{lemma:polynomialorbittubes} gives $z\in\gamma^\prime$ such that $\operatorname{dist}_g(z,\gamma)\geq d_n$. Choose $x_\ell\in \mathcal V_n$ such that $\operatorname{dist}_g(x_\ell,z)\leq \delta_n$. By the triangle inequality,
\[
    \operatorname{dist}_g(x_\ell,\gamma)\ge d_n-\delta_n=4\delta_n.
\]
Therefore, the support of $\phi_\ell$ is disjoint from $\gamma$ and
\[
    \int_\gamma\phi_\ell dt=0.
\]
Consider the orbit segment $\{\varphi_t(z):|t|\leq\delta_n/(2V_0)\}\subset\gamma^\prime$. All its points have
\[
    \operatorname{dist}_g(\varphi_t(z),x_\ell) \leq V_0|t|+\delta_n \leq \tfrac32\delta_n<2\delta_n.
\]
Therefore, $\phi_\ell\equiv 1$ on this segment, whose duration is $\delta_n/V_0$. For our sufficiently large choice of $n$, we can suppose $\delta_n/V_0<T_\ast$. It follows that
\begin{equation}\label{eq:integralgammaprime}
    |\mathbf{v_i}-\mathbf{v_k}| \geq m\int_{\gamma'}\phi_\ell dt \geq\delta_n/V_0.
\end{equation}
Assume now that $k=(\gamma,m)$ with $m\geq 2$, i.e. that $k$ denotes a repetition of the minimal-period orbit $\gamma$. Choosing a point of $\mathcal V_n$ within a distance $\delta_n$ of $\gamma$, the same orbit-segment argument now gives a coordinate of $\mathbf{v_i}$ that is at least $\delta_n/V_0$. Taking into account $\mathbf{v_k}=m\mathbf{v_i}$, we obtain
\[
    |\mathbf{v_k}-\mathbf{v_i}|=(m-1)|\mathbf{v_i}|\geq\delta_n/V_0.
\]
This proves \eqref{eq:orbitintegralseparation} in all cases, independently of $n$ and the orbit indices. 

\subsection{Random time-change perturbations}\label{sub:densityclocks}

We now start the main part of the contradiction argument, which will run throughout this subsection and the next. Assume that $\mathcal C_+(X)$ is not dense, and hence that there exists a non-empty open set of time changes $\mathcal U\subset \mathcal C$ such that $\Lambda_{\operatorname{tw}}(X_a)=0$ for every $a\in\mathcal U$. Subsection \ref{sub:polynomialtracebounds} gives a non-empty open set $\mathcal U_0\subset \mathcal U$ on which every $a$ satisfies \eqref{eq:uniformgaussianbound} for some uniform constants.

Take a fixed $a_0\in \mathcal U_0$ and set $X_0:= X/a_0$. Note that $X_0$ is Anosov and preserves the volume form $\mu_0:=a_0\mu$. From now on, the periods $T_\gamma$ and $T_i=mT_\gamma$, the bump functions $\phi_j$ and their orbit integrals refer to $X_0$. We still use $r_i$ and $Q_{T,b}$ for time changes relative to $X$, so $T_i=r_i(a_0)$. Now, apply Lemma \ref{lemma:polynomialorbittubes} and the subsequent construction from Subsection \ref{sub:separatingorbits} to $X_0\in\mathcal A_{\mu_0}$. This gives a sequence of times $\{T_n:n\in\mathbb N\}$, an associated family of minimal-period orbits $\mathcal G_n$, a set of $\delta_n$-separated points $\mathcal V_n$ as in \eqref{eq:separatedpoints} and the bumps $\phi_j$ in \eqref{eq:separatedbumps} with $j\in\{1,2,\ldots, r(n)\}$. The number of these points satisfies
\begin{equation}\label{eq:indexbound}
    r(n)\leq C T_n^{3q}
\end{equation}
for some $C=C(M,g)>0$. Indeed, since the center points in $\mathcal V_n$ are $\delta_n$-separated, the balls of radius $\delta_n/2$ about them are pairwise disjoint. By compactness of $M$, their volumes satisfy $\delta_n^3\lesssim\operatorname{vol}_g(B(x_j,\delta_n/2))$. Therefore, we have
\[
    r(n)\delta_n^3\lesssim\operatorname{vol}_g(M)
\]
and substituting $\delta_n=T_n^{-q}/5$ gives \eqref{eq:indexbound}. Now, let $\nu=\mathcal N(0,1)$ denote the standard Gaussian measure on $\mathbb R$. In all that follows, we fix a sufficiently large $n$ and work on the probability space
\[
    (\Omega_n,\mathcal F_n,\mathbb P_n) := \big(\mathbb R^{r(n)},\mathcal B(\mathbb R^{r(n)}) ,\nu^{\otimes r(n)}\big).
\]
For $1\leq j\leq r(n)$, let $Z_j:\Omega_n\to\mathbb R$ be the coordinate projection $Z_j(\omega)=\omega_j$. Under $\mathbb P_n$, this just defines a set of independent standard Gaussians. Set
\[
    \sigma_n:=e^{-(\log T_n)^2}
\]
and define $f_n:\Omega_n\to C^\infty(M;\mathbb R)$ by
\[
    f_n(\omega)(x):=\sigma_n\sum_{j=1}^{r(n)}Z_j(\omega)\phi_j(x).
\]
Consider the event
\[
    \mathcal E_n:=\big\{\omega\in\Omega_n:\max_{j}|Z_j(\omega)|\leq T_n^2 \big\}.
\]
A Gaussian tail estimate and Equation \eqref{eq:indexbound} show
\begin{equation}\label{eq:complementprob}
    \mathbb P_n(\mathcal E_n^c) \leq 2r(n) e^{-T_n^4 /2} \lesssim T_n^{3q} e^{-T_n^4/2}.
\end{equation}
On $\mathcal E_n$, every coefficient $Z_j$ has absolute value at most $T_n^2$. Thus, for each fixed integer $k\geq 0$, the bounded overlap and derivative estimates in \eqref{eq:separatingbumpbounds} give
\begin{equation}\label{eq:fnlimit}
        \sup_{\omega\in\mathcal E_n}\|f_n(\omega)\|_{C^k(M)} \lesssim \sigma_n T_n^2\delta_n^{-k}\lesssim \exp\left(-(\log T_n)^2+(2+qk)\log T_n\right) \rightarrow 0 \quad\text{as}\; n\to\infty.
\end{equation}
Define the random function
\begin{equation}\label{eq:perturbedclock}
    a_n(\omega):=a_0(1+f_n(\omega)).
\end{equation}
Since multiplication by $a_0$ is continuous in $C^\infty(M)$ and $\mathcal U_0$ is an open neighborhood of $a_0$, there exists $n_0$ such that
\[
    a_n(\omega)\in\mathcal U_0 \quad\text{for every }n\ge n_0 \text{ and every }\omega\in\mathcal E_n.
\]
Now, for each $i=(\gamma,m)\in\mathcal P\times\mathbb N$, define
\begin{equation}\label{eq:periodsrandom}
    R_i:\Omega_n\rightarrow \mathbb R:\omega\mapsto T_i+\sigma_n\mathbf {v_i}\cdot\mathbf Z(\omega), \quad \mathbf Z:=(Z_1,\ldots,Z_{r(n)}).
\end{equation}
For $n\geq n_0$ and $\omega\in \mathcal E_n$, the period-change formula \eqref{eq:periodchange} gives
\[
    r_i(a_n(\omega))=T_i+m\int_\gamma f_n(\omega)\,dt_0=R_i(\omega),
\]
where $dt_0$ denotes time along the flow of $X_0$. Thus we can identify $R_i$ with the periods for the field $X_0$ under the random perturbations coming from $f_n$ whenever $\omega\in \mathcal E_n$. Choose
\[
    b_n:=\sigma_n^{-1}T_n^{q+2}
\]
and define the set of indices
\[
    I_n:=\{i=(\gamma,m)\in\mathcal P\times\mathbb N:mT_\gamma\le3T_n\}.
\]
Fix $H>3h_{\operatorname{top}}(X_0)$ and let $T_\ast$ denote the infimum in \eqref{eq:periodsinfimum} for the field $X_0$. Since each minimal-period orbit contributes at most $3T_n/T_\ast$ repetitions to $I_n$, Bowen's formula in \eqref{eq:entropylimit} gives
\begin{equation}\label{eq:incount}
    \# I_n\leq C_0e^{HT_n}
\end{equation}
for some constant $C_0=C_0(X_0,H)>0$. Define $S_n:\Omega_n\to\mathbb C$ by
\[
    S_n(\omega):=\sum_{i\in I_n} W_i(\omega)\quad\text{with}\quad W_i(\omega):=\frac{\chi_\gamma^m}{m} R_i(\omega) e^{-(R_i(\omega)-T_n)^2} e^{ib_n R_i(\omega)}.
\]
For $n\geq n_0$ and $\omega\in\mathcal E_n$, this is the truncation of $Q_{T_n,b_n}(a_n(\omega))$ to indices with total period $mT_\gamma\leq 3T_n$.

\subsection{Density of positive spectrum among time changes}\label{sub:expestimates} We denote by $\mathbb E_n$ the expectation with respect to $\mathbb P_n$. To start with, define the set of \textit{selected} indices
\[
    \mathcal S_n:=\{i=(\gamma,1)\in \mathcal P\times\mathbb N:\gamma\in\mathcal G_n\}.
\]
By \eqref{eq:periodsrandom}, each difference $R_i-T_i$ is a centered Gaussian random variable with variance $\sigma_n^2|\mathbf{v_i}|^2$. For $i\in\mathcal S_n$, let
\[
    A_i:=\big\{\omega\in\Omega_n:|R_i(\omega)-T_i|\leq 1/4\big\}.
\]
Selected indices satisfy $|T_i-T_n|\leq 1/4$ because of our choice of $\mathcal G_n$ in Lemma \ref{lemma:polynomialorbittubes}. By \eqref{eq:boundintegralvectors}, it follows that
\[
    \mathbb E_n\big(|R_i-T_i|^2\big) =\sigma_n^2|\mathbf{v_i}|^2 \lesssim \sigma_n^2T_n^2.
\]
Chebyshev's inequality then yields
\[
    \mathbb P_n(A_i^c)\lesssim \sigma_n^2 T_n^2\rightarrow 0\quad\text{as}\quad n\rightarrow\infty.
\]
Therefore, for all sufficiently large $n$, we have $\mathbb P_n(A_i)\geq 1/2$ for every selected index $i$. Now, on the event $A_i$, the triangle inequality gives $|R_i-T_n|\leq 1/2$, so $R_i\geq T_n-1/2\geq T_n/2$. Since $m=1$ and $|\chi_\gamma|=1$, we obtain
\[
    |W_i|^2=R_i^2 e^{-2(R_i-T_n)^2} \geq \frac{e^{-1/2}}{4}T_n^2 \quad\text{on}\;A_i.
\]
It follows that
\begin{equation}\label{eq:expwi}
    \mathbb E_n\big(|W_i|^2\big) \geq \frac{e^{-1/2}}{4}T_n^2\,\mathbb P_n(A_i) \geq \frac{e^{-1/2}}{8}T_n^2.
\end{equation}
We now make use of the following technical lemma:

\begin{lemma}\label{lemma:technicalwi}
    There exist constants $C_1,C_2>0$ such that, for all sufficiently large $n$, for every pair of indices $i\in\mathcal S_n$ and $k\in I_n$ with $k\neq i$, one has
    \begin{equation}\label{eq:momentswi}
        |\mathbb E_n(W_i \overline{W_k})|\leq \exp(C_1 (\log T_n)^2-C_2 T_n^4).
    \end{equation}
\end{lemma}

The proof is in Appendix \ref{sub:proofwis}. Consider the sum
\[
    G_n(\omega ):=\sum_{i\in\mathcal S_n} W_i(\omega)
\]
and define $B_n(\omega):= S_n(\omega)-G_n(\omega)$. Expanding the second moment of $S_n$ gives
\[
    \mathbb E_n\big(|S_n|^2\big)= \sum_{i\in\mathcal S_n} \mathbb E_n\big(|W_i|^2\big) + \sum_{\substack{i,k\in\mathcal S_n\\i\neq k}}\mathbb E_n\big(W_i\overline{W_k}\big) + 2 \Re \mathbb E_n(G_n \overline{B_n}) + \mathbb E_n\big(|B_n|^2\big).
\]
The last term is non-negative. Write $s_n:=\#\mathcal S_n$ and $N_n:=\#I_n$. Equation \eqref{eq:expwi} gives a lower bound for the first term of this expectation. The second one has $s_n(s_n-1)$ summands, and the expectation $\mathbb E_n(G_n\overline{B_n})$ has $s_n(N_n-s_n)$ summands. Each of these off-diagonal terms is bounded in absolute value by \eqref{eq:momentswi}. Since
\[
    s_n(s_n-1)+2s_n(N_n-s_n)\leq N_n^2,
\]
the triangle inequality and \eqref{eq:incount} give
\[
    \mathbb E_n\big(|S_n|^2\big) \geq \frac{1}{8} e^{-1/2}T_n^2(\#\mathcal G_n) - C_0^2\exp\big(2HT_n+C_1(\log T_n)^2-C_2T_n^4\big).
\]
The negative term on the right-hand side tends to zero in the limit $n\rightarrow\infty$. Hence, by the lower bound on the number of orbits in $\mathcal G_n$ appearing in Lemma \ref{lemma:polynomialorbittubes}, we obtain
\begin{equation}\label{eq:contradictionexpectation}
    \mathbb E_n\big(|S_n|^2\big)
    \geq \frac{e^{-1/2}}{16} T_n^2 e^{cT_n},
\end{equation}
where $c>0$ is the exponent appearing in Equation \eqref{eq:exponentialcount}.

Now, there are two cases that we must distinguish. First, consider an outcome $\omega\in\mathcal E_n$. The perturbed time-change $a_n$ from \eqref{eq:perturbedclock} then belongs to $\mathcal U_0$. By \eqref{eq:fnlimit}, for all sufficiently large $n$, we have
\[
    \|f_n(\omega)\|_{C^0(M)}\leq 1/4,\quad \omega\in\mathcal E_n.
\]
Integrating $3/4\leq1+f_n(\omega)\leq5/4$ along each orbit in $X_0$-time gives
\[
    \frac34 T_i\leq R_i(\omega)\leq\frac54 T_i \quad\text{for every}\;i\in\mathcal P\times\mathbb N.
\]
If $i\notin I_n$, then $T_i>3T_n$ and
\[
    R_i(\omega)-T_n\geq\frac34T_i-T_n\geq\frac5{12}T_i.
\]
Set $\kappa:=(5/12)^2$. The definition of the Gaussian probe in \eqref{eq:gaussianclockprobe} gives
\begin{equation}\label{eq:gaussianprobetruncation}
    \begin{aligned}
    \big|Q_{T_n,b_n}(a_n(\omega))-S_n(\omega)\big| &\leq \frac54\sum_{T_i>3T_n}T_i e^{-\kappa T_i^2}\\
    &\leq \frac54 e^{-(9\kappa/2)T_n^2} \sum_{i\in\mathcal P\times\mathbb N}T_i e^{-\kappa T_i^2/2} \lesssim e^{-(9\kappa/2)T_n^2}.
    \end{aligned}
\end{equation}
The sum in the last line is finite by \eqref{eq:repeatedorbitcount}. Since $a_n(\omega)\in\mathcal U_0$ on the event $\mathcal E_n$, this estimate and the uniform bound \eqref{eq:uniformgaussianbound} give a constant $C_3>0$ such that, for all sufficiently large $n$, we have
\begin{equation}\label{eq:probeupperonevent}
    |S_n(\omega)| \leq C(1+T_n+b_n)^\ell+1
    \leq e^{C_3(\log T_n)^2}
    \quad\text{for each}\;\omega\in\mathcal E_n.
\end{equation}
Second, consider an outcome $\omega\notin\mathcal E_n$. To estimate the contribution of $\mathcal E_n^c$ to $\mathbb E_n(|S_n|^2)$, observe that for
every $x\in\mathbb R$,
\[
    |x|e^{-(x-T_n)^2} \leq T_n+\sup_{u\in\mathbb R}|u|e^{-u^2}\leq T_n+1.
\]
Thus, Equation \eqref{eq:incount} gives the bound
\[
    |S_n(\omega)|\leq (T_n+1)\#I_n
    \leq C_0(T_n+1)e^{HT_n}
    \quad\text{for every }\omega\in\Omega_n.
\]
Splitting the second moment over $\mathcal E_n$ and its complement, and using \eqref{eq:probeupperonevent} and \eqref{eq:complementprob}, we obtain
\[
    \begin{aligned}
    \mathbb E_n\big(|S_n|^2\big)
    &=\int_{\mathcal E_n}|S_n|^2 d\mathbb P_n
      +\int_{\mathcal E_n^c}|S_n|^2 d\mathbb P_n\\
    &\lesssim e^{2C_3(\log T_n)^2}
      +(T_n+1)^2T_n^{3q}\exp\big(2HT_n-T_n^4/2\big).
    \end{aligned}
\]
The second term tends to zero, and $(\log T_n)^2=o(T_n)$. This subexponential upper bound contradicts \eqref{eq:contradictionexpectation}. Therefore, no non-empty open set of time changes can have $\Lambda_{\operatorname{tw}}$ identically zero, and $\mathcal C_+(X)$ is dense in $\mathcal C$.

\subsection{Restoring the prescribed volume}\label{sub:mosercorrection}

The preceding argument applies a time-change to the field $X$, which in turn changes the preserved volume $\mu$. In this subsection, we use Moser's construction \cite[Theorem 5.1.27]{katok_introduction_1995} to restore it, keeping track of the smallness of the correction. For the setup, consider $a\in\mathcal C$ and set
\[
    \bar a:=\frac{\int_Ma d\mu}{\int_Md\mu}>0\quad\text{and}\quad  \nu_a:=\frac a{\bar a}\mu\in C^\infty(M;\Lambda^3 T^\ast M).
\]
The form $\nu_a$ has the same total volume as $\mu$. If we define
\[
    q_a:=\frac a{\bar a}-1,
\]
it follows that
\begin{equation}\label{eq:mosermeanzero}
    \int_Mq_a d\mu=0.
\end{equation}
Additionally, it is clear that $q_a$ tends to zero as $a$ tends to one, i.e. 
\begin{equation}\label{eq:qaestimate}
    q_a\rightarrow 0\;\text{in}\; C^\infty(M)\quad\text{as}\quad a\rightarrow 1\;\text{in}\; C^\infty(M).
\end{equation}
To begin with the argument itself, consider the scalar equation
\begin{equation}\label{eq:laplacianua}
    \Delta u_a=-q_a\quad\text{with zero-mean condition}\quad \int_M u_a d\mu=0.
\end{equation}
As before, we denote by $\Delta=\operatorname{div}_g\nabla$ the non-positive scalar Laplacian. The unknown is $u_a:M\rightarrow\mathbb R$ and the function $q_a$ acts as the inhomogeneous term. Since $M$ is closed and connected, the kernel of $\Delta$ consists only of constants. Its range on $C^\infty(M)$ is the set of functions with zero $\mu$-mean. Therefore, Equation \eqref{eq:mosermeanzero} gives a unique $C^\infty$ solution to \eqref{eq:laplacianua}. Set
\[
    W_a:M\rightarrow TM,\quad W_a(x):=\nabla_g u_a(x).
\]
It is immediate that $\operatorname{div}_g W_a=-q_a$. Elliptic estimates and the Sobolev embedding theorem imply that, for each fixed integer $k\geq 0$,
\begin{equation}\label{eq:waestimate}
    \|W_a\|_{C^k(M)}\lesssim \|q_a\|_{C^{k+2}(M)}.
\end{equation}
Now, fix $a\in\mathcal C$. For $s\in[0,1]$, define the ``interpolating'' volume form $\nu^s_a$ given by
\[
    \nu^s_a:=(1+sq_a)\mu.
\]
Consider 
\[
    V^s_a:M\to TM:x\mapsto \frac{W_a(x)}{1+sq_a(x)}.
\]
Both $\nu^s_a$ and $V^s_a$ are well defined for every $s\in[0,1]$, since
\[
    1+sq_a(x)=(1-s)+s\frac{a(x)}{\bar a}>0.
\]
Let $\psi^s_a:M\rightarrow M$, where $s\in[0,1]$, be the time-dependent flow defined by the differential equation
\begin{equation}\label{eq:psias}
    \partial_s \psi^s_a = V^s_a\circ\psi^s_a\quad\text{with}\quad \psi^0_a=\operatorname{Id}.
\end{equation}
Compactness of $M$ gives existence on all of $[0,1]$. By construction, we have
\[
    \iota_{V^s_a}\nu^s_a=\iota_{W_a}\mu.
\]
Hence, Cartan's formula gives
\[
    \partial_s\nu^s_a+\mathcal L_{V^s_a}\nu^s_a =q_a\mu+d(\iota_{W_a}\mu) =(q_a+\operatorname{div}_g W_a)\mu=0.
\]
It follows that
\[
    \frac{d}{ds}(\psi^s_a)^\ast \nu_a^s =(\psi^s_a)^\ast (\partial_s\nu^s_a+\mathcal L_{V^s_a}\nu^s_a)=0.
\]
Since $\nu^0_a=\mu$ and $\nu^1_a=\nu_a$, we obtain $(\psi^1_a)^*\nu_a=\mu$. Define the diffeomorphism
\[
    \Phi_a:=(\psi^1_a)^{-1}:M\rightarrow M.
\]
By construction, it is isotopic to the identity through $(\psi^s_a)^{-1}$ and satisfies
\begin{equation}\label{eq:moservolumerestoration}
    \Phi_a^\ast \mu=\nu_a,\;\text{or equivalently,}\; (\Phi_a)_*\nu_a=\mu.
\end{equation}
That is, the diffeomorphism $\Phi_a$ sends $\nu_a$ to $\mu$. We now want to show that it can be made arbitrarily close to the identity in the $C^\infty$-topology. The estimates \eqref{eq:qaestimate} and \eqref{eq:waestimate}, together with the definition of $V^s_a$, give, for every integer $k\geq0$,
\[
    \sup_{s\in[0,1]}\|V^s_a\|_{C^k(M)}\rightarrow 0 \quad\text{as}\quad a\rightarrow 1\;\text{in}\; C^\infty(M).
\]
Integrating the flow equation in \eqref{eq:psias} then gives $\psi^{s}_a\rightarrow \operatorname{Id}$ in $C^0(M;M)$, uniformly in $s$. In local coordinates, its first derivative satisfies
\[
    \partial_s D\psi^s_a=(DV^s_a\circ\psi^s_a)D\psi^s_a\quad\text{with}\quad D\psi_a^0=I.
\]
Gronwall's inequality gives $D\psi^{s}_a\to I$ uniformly in $s$. A short induction then yields $\psi^{s}_a\to\operatorname{Id}$ in $C^k(M;M)$ for every $k\geq 0$, uniformly in $s$. By continuity of inversion, we obtain in fact
\begin{equation}\label{eq:mosersmallness}
    \Phi_a\rightarrow \operatorname{Id}\;\text{in}\; C^\infty(M;M)\quad\text{as}\quad a\rightarrow  1\;\text{in}\; C^\infty(M).
\end{equation}

\subsection{Concluding the proof} Define the corrected field
\begin{equation}\label{eq:correctedvectorfield}
    Y_a:M\rightarrow  TM,\quad
    Y_a:=(\Phi_a)_*\left(\frac Xa\right).
\end{equation}
Since $\mathcal L_X\mu=0$, the identity
\[
    \iota_{X/a}\nu_a=\frac{1}{\bar a}\iota_X \mu
\]
gives $\mathcal L_{X/a}\nu_a=0$. By \eqref{eq:moservolumerestoration}, we then have
\[
    \mathcal L_{Y_a}\mu
    =(\Phi_a)_*\big(\mathcal L_{X/a}\nu_a\big)=0.
\]
We deduce that the field $Y_a$ preserves $\mu$. Positive smooth time changes and smooth conjugacies preserve the Anosov property, so $Y_a\in\mathcal A_\mu$. Moreover, from \eqref{eq:mosersmallness} and the pushforward formula
\[
    Y_a=\left(D\Phi_a\left(\frac{X}{a}\right)\right)\circ\Phi_a^{-1},
\]
we obtain
\[
     Y_a \rightarrow X\;\text{in}\; C^\infty(M;TM)\quad\text{as}\quad a\rightarrow  1\;\text{in}\; C^\infty(M).
\]
The diffeomorphism $\Phi_a$ conjugates the flows of $X/a$ and $Y_a$ with the same time parameter. Corresponding periodic orbits therefore have the same minimal period and the same orientation sign $\chi_\gamma$. Their signed orbit sums $C_{\operatorname{tw}}$ agree, and hence
\begin{equation}\label{eq:moserspectralinvariance}
    \Lambda_{\operatorname{tw}}(Y_a)=\Lambda_{\operatorname{tw}}(X/a).
\end{equation}
By the density of $\mathcal C_+(X)\subset\mathcal C$ proved in Subsection \ref{sub:expestimates}, we can choose a sequence of functions $a_j\in\mathcal C_+(X)$ with $a_j\rightarrow 1$ in $C^\infty(M)$. The corresponding fields $Y_{a_j}\in\mathcal A_\mu$ then satisfy, for every $k\geq 0$,
\[
    \|Y_{a_j}- X\|_{C^k(M)} \rightarrow 0\quad \text{with}\quad 
    \Lambda_{\operatorname{tw}}(Y_{a_j})>0.
\]
Thus, the set $\mathcal W_\mu$ is dense in $\mathcal A_\mu$. Taking into account Subsection \ref{sub:positiveclocks}, the lower bound in Section \ref{section:lowerbound} shows that kinematic fast dynamo action holds on the open and dense subset $\mathcal W_\mu$ of $\mathcal A_\mu$. This proves the genericity claim. For the second item in Theorem \ref{thm:main}, given $\delta>0$ and an integer $k\geq 1$, it suffices to choose $j$ large enough that $\|Y_{a_j}-X\|_{C^k(M)}<\delta$. By construction, we have $Y_{a_j}=(\Phi_{a_j})_*(X/a_j)$ and the diffeomorphism $\Phi_{a_j}$ is isotopic to the identity.

\section{Theorem \ref{thm:contact}: the contact Anosov case}\label{section:contact}

In this section, we prove that every contact Anosov vector field in $\mathcal A_\mu$ is a kinematic fast dynamo. The first two subsections introduce the contact splitting and establish the corresponding rates of expansion and contraction. The third subsection separates the two transverse covector lines for the time-one operator, modulo compact operators. In the fourth, we use the band structure on smooth line bundles to show that the essential spectrum of this operator has a non-empty expanding part. The fifth subsection proves that the absence of resonances with real part greater than some positive threshold would yield a growth estimate. In the final subsection, we use the lower bound for the spectral radius at time one to obtain a contradiction and deduce the existence of the desired 2-form resonance.

The argument will be easier to follow for readers familiar with the wave-packet transform and the microlocal description of contact Anosov flows due to Faure and Tsujii in \cite{faure_weylfractal_2024,faure_bands_2024}. For background on microlocal and semiclassical analysis, we refer to \cite{lefeuvre_microlocal_2025, zworski_semiclassical_2012}. As for the notation, we use $O(f)$ for a quantity bounded in absolute value, or in the indicated norm, by a constant times $|f|$. A subscript indicates parameters on which the constant may depend. We write $o(1)$ for a quantity tending to zero in the specified limit.

\subsection{The contact setup}\label{sub:contact-pairing}

Consider $X\in\mathcal A_\mu$ and suppose that it is the Reeb field of a contact form $\alpha\in C^\infty(M;T^\ast M)$. Since $\alpha(X)=1$ and $\iota_Xd\alpha=0$, Cartan's formula gives $\mathcal L_X\alpha=0$. By invariance, for $v_s\in E_s(x)$ we have
\[
    \alpha_x(v_s)=\alpha_{\varphi_t(x)}(D_x\varphi_t(v_s))\rightarrow 0
    \quad\text{as}\quad t\rightarrow \infty.
\]
Applying the same argument backward in time to $v_u\in E_u(x)$ and using the splitting \eqref{eq:invariantbundles}, we obtain
\[
    \ker\alpha=E_s\oplus E_u.
\]
Fix $x\in M$. The restriction of $g$ gives a norm $|\,\cdot\,|_u$ on the unstable line $E_u(x)$. Since $d\alpha$ is nondegenerate on $E_s\oplus E_u$, it determines a unique norm $|\,\cdot\,|_s$ on $E_s(x)$ through the pairing
\begin{equation}\label{eq:metricpairing}
    |d\alpha_x(v_s,v_u)|=|v_s|_s|v_u|_u
\end{equation}
for $v_s\in E_s(x)$ and $v_u\in E_u(x)$. The \textit{expansion factor} of the unstable line bundle is defined by
\begin{equation}\label{eq:contactexpansionfactor}
    q_t(x):=\frac{|D_x\varphi_t v_u|_u}{|v_u|_u}
\end{equation}
for any non-zero $v_u\in E_u(x)$. Since $E_u(x)$ is one-dimensional, the quotient is independent of the choice of $v_u$. The flow also preserves $d\alpha$, so \eqref{eq:metricpairing} gives
\begin{equation}\label{eq:ct-contraction}
    |D_x\varphi_t (v_s)|_s=q_t(x)^{-1}|v_s|_s.
\end{equation}
Take the bundle $\mathcal E_0$ from \eqref{eq:covectorbundle} and let $\mathcal P_{x,t}$ denote the Poincaré map on covectors, defined in \eqref{eq:linearizedpoincare}. With the convention of \eqref{eq:unstabledual}, the dual unstable bundle $E_u^\ast$ pairs with $E_s$ and the dual stable bundle $E_s^\ast$ with $E_u$. In the corresponding dual norms, Equations \eqref{eq:contactexpansionfactor} and \eqref{eq:ct-contraction} therefore give
\begin{equation}\label{eq:expansioncontractionxi}
    |\mathcal P_{x,t}(\xi_u)|_\ast=  q_t(x)|\xi_u|_\ast\quad\text{and}\quad
    |\mathcal P_{x,t}(\xi_s)|_\ast =q_t(x)^{-1}|\xi_s|_\ast
\end{equation}
for $\xi_u\in E_u^\ast(x)$ and $\xi_s\in E_s^\ast(x)$. Thus $q_t(x)$ determines both transverse covector rates. For the hyperbolicity exponent $\eta>0$ from Equation \eqref{eq:splittingconstants}, there is a constant $C\geq1$ such that
\begin{equation}\label{eq:ct-uniform-expansion}
    q_t(x)\geq C^{-1}e^{\eta t}\quad \text{for all}\; x\in M,\, t\geq0.
\end{equation}
By the chain rule and the invariance of $E_u$ under the flow, the expansion factor in \eqref{eq:contactexpansionfactor} satisfies the identity
\begin{equation}\label{eq:cocycles}
    q_{t+s}(x)=q_t(x) q_s(\varphi_t(x)).
\end{equation}
Taking logarithms, differentiating at $s=0$ and integrating in $t$, we obtain
\begin{equation}\label{eq:contactlogs}
    \log q_t(x)=\int_0^t J(\varphi_s(x))ds, \quad\text{where}\; J(x):=\frac{d}{dt}\bigg|_{t=0}\log q_t(x).
\end{equation}
We have $X^kJ\in C^0(M)$ for every $k\geq0$. Indeed, choosing $v_u$ in \eqref{eq:contactexpansionfactor} to be a local continuous unit section of $E_u$, we see that $q_t(x)$ is smooth in $t$ with all time derivatives continuous in $x$. Equation \eqref{eq:cocycles} then gives
\[
    J(\varphi_t(x))=\frac{\partial}{\partial t}\log q_t(x).
\]

\subsection{An expanding line in Taylor degree zero}\label{sub:contact-normal}

The trapped set of the cotangent flow away from the zero section is
\[
    \Sigma=\{(x,s\alpha_x):x\in M,\ s\neq 0\}.
\]
On $\Sigma$, the tautological 1-form is $s\alpha$, so the canonical symplectic form $\Omega$ on $T^\ast M$ restricts to $\Omega_\Sigma:=d(s\alpha)\in C^\infty(\Sigma;\Lambda^2T^\ast\Sigma)$. Its square is
\[
    \Omega_\Sigma\wedge\Omega_\Sigma=2s\,ds\wedge\alpha\wedge d\alpha,
\]
which is nowhere vanishing on $\Sigma$. Put $Y=-X$, so that $Y$ is the Reeb field of $\alpha_Y:=-\alpha$. We apply the construction of Faure and Tsujii in \cite[Sections 4.3-4.5]{faure_bands_2024} to $Y$, whose action on 1-forms is generated by $\mathcal L_Y=-\mathcal L_X$ and hence corresponds to forward transport. Given $\rho\in\Sigma$ over $x\in M$, let $N_\rho$ be the symplectic normal plane to $\Sigma$ at $\rho$, meaning
\[
    N_\rho:=(T_\rho\Sigma)^\Omega=\{v\in T_\rho(T^\ast M): \Omega_\rho(v,w)=0\ \text{for all }w\in T_\rho\Sigma\}.
\]
Let $\pi:T^\ast M\to M$ be the cotangent bundle projection and $D_\rho\pi:T_\rho(T^\ast M)\to T_xM$ its differential at $\rho$. There is a splitting $N_\rho=N_s(\rho)\oplus N_u(\rho)$ characterized by
\[
    D_\rho\pi(N_s(\rho))=E_s(Y,x)=E_u(x)\quad\text{and}\quad  D_\rho\pi(N_u(\rho))=E_u(Y,x)=E_s(x),
\]
where the restrictions of $D_\rho\pi$ to $N_s(\rho)$ and $N_u(\rho)$ are isomorphisms onto the indicated lines, see \cite[Lemma 4.9]{faure_bands_2024}. Since $N_s(\rho)$ and $N_u(\rho)$ are complementary Lagrangian subspaces, the symplectic form identifies $N_u(\rho)$ with the dual space of $N_s(\rho)$. Thus, we may write
\[
    N_\rho\simeq N_s(\rho)\oplus N_s(\rho)^\ast \simeq T^\ast N_s(\rho).
\]
In this way, the symplectic normal plane can be regarded as a phase space with position variable $v\in N_s(\rho)$ and frequency variable $\zeta\in N_s(\rho)^\ast$. Using the Bargmann transform, a special case of the FBI transform discussed in \cite[Section 13.1]{zworski_semiclassical_2012}, Faure and Tsujii express the normal dynamics in terms of an operator acting on functions of $v$, see \cite[Equations 4.29-4.32]{faure_bands_2024}. We will refer to $v$ as the \textit{normal variable}.

With the identification of $N_s(\rho)$ with $E_u(x)$ and the rescaling in \cite[Equation 3.23]{faure_bands_2024} on a fixed frequency level, we now consider the bundle
\begin{equation}\label{eq:ct-taylor}
    \mathcal F_j=|\det E_u|^{-1/2}\otimes\operatorname{Pol}_j(E_u) \otimes\mathcal E_0.
\end{equation}
Here, we denote by $\operatorname{Pol}_j(E_u(x))$ the vector space of homogeneous polynomials of degree $j$ in the normal variable $v\in E_u(x)$. The degree-$j$ term in the Taylor expansion of a smooth function of $v$ is such a polynomial. The first factor is the dual half-density line, and the last one carries the value of the transported 1-forms. For each $j\geq0$, let
\[
    G_x(t):\mathcal F_j(x)\to\mathcal F_j(\varphi_t(x))
\]
denote the transport induced on these coefficients by $e^{-t\mathcal L_X}$. Let $e_x$ be the positive unit element in the dual half-density line given by $|\,\cdot\,|_u$. It is transported according to
\[
    e_x\longmapsto q_t(x)^{-1/2}e_{\varphi_t(x)},
\]
see \cite[Equation 4.29]{faure_bands_2024}. The transport of a polynomial $p_j\in\operatorname{Pol}_j(E_u(x))$ is given by
\[
    p_j\longmapsto p_j\circ L_{x,t}^{-1},
\]
where
\[
    L_{x,t}:=D_x\varphi_t|_{E_u(x)}:E_u(x)\to E_u(\varphi_t(x)).
\]
Meanwhile, a covector $\beta\in\mathcal E_0(x)$ is transported by $\mathcal P_{x,t}$. Combining these three factors gives
\[
    G_x(t)(e_x\otimes p_j\otimes\beta) =q_t(x)^{-1/2}e_{\varphi_t(x)}\otimes(p_j\circ L_{x,t}^{-1})\otimes\mathcal P_{x,t}(\beta).
\]
Composition with $L_{x,t}^{-1}$ multiplies the norm of $p_j$ on unit vectors by $q_t(x)^{-j}$. Hence, for any non-zero $w=e_x\otimes p_j\otimes\beta$ with $\beta\in E_u^\ast(x)\cup E_s^\ast(x)$, Equation \eqref{eq:expansioncontractionxi} gives
\begin{equation}\label{eq:ct-model-factors}
    \frac{|G_x(t)w|}{|w|}=
    \begin{cases}
        q_t(x)^{1/2-j} & \text{if}\; \beta\in E_u^\ast(x),\\
        q_t(x)^{-3/2-j} & \text{if}\; \beta\in E_s^\ast(x).
    \end{cases}
\end{equation}
The norm on $\mathcal F_j(x)$ here is induced by $|\,\cdot\,|_u$ in the normal variable and by the dual norms on the two covector lines $E_u^\ast(x)$ and $E_s^\ast(x)$, which we take to be orthogonal. This way, the unique expanding invariant line has degree $j=0$ and covector component in the dual unstable direction $E_u^\ast$.

Fix $x\in M$. Since the polynomials of degree zero are constant, we can identify
\[
    \mathcal F_0 \simeq |\det E_u|^{-1/2}\otimes\mathcal E_0.
\]
A smooth \textit{normal profile} at $x$ is a function
\[
    h:E_u(x)\rightarrow\mathcal F_0(x).
\]
The degree-$j$ Taylor projector
\[
    T_j: C^\infty(E_u(x); \mathcal F_0(x)) \rightarrow\mathcal F_j(x)
\]
is the operator that gives the homogeneous term of degree $j$ in the Taylor expansion of $h$ at $v=0$. Explicitly,
\[
    (T_jh)(v)=\frac{1}{j!} \left(\frac{d^j}{dt^j}h(tv)\right)\bigg|_{t=0}\quad\text{for}\,v\in E_u(x).
\]
In particular, $T_0h$ is the constant profile $v\mapsto h(0)$. Identifying $\mathcal F_0(x)$ with $\mathcal E_0(x)$ by means of $e_x$, let $p_x$ be the projection onto $E_u^\ast(x)$ along $E_s^\ast(x)$. This operator is well-defined even when the unstable bundle $E_u$ is non-orientable.

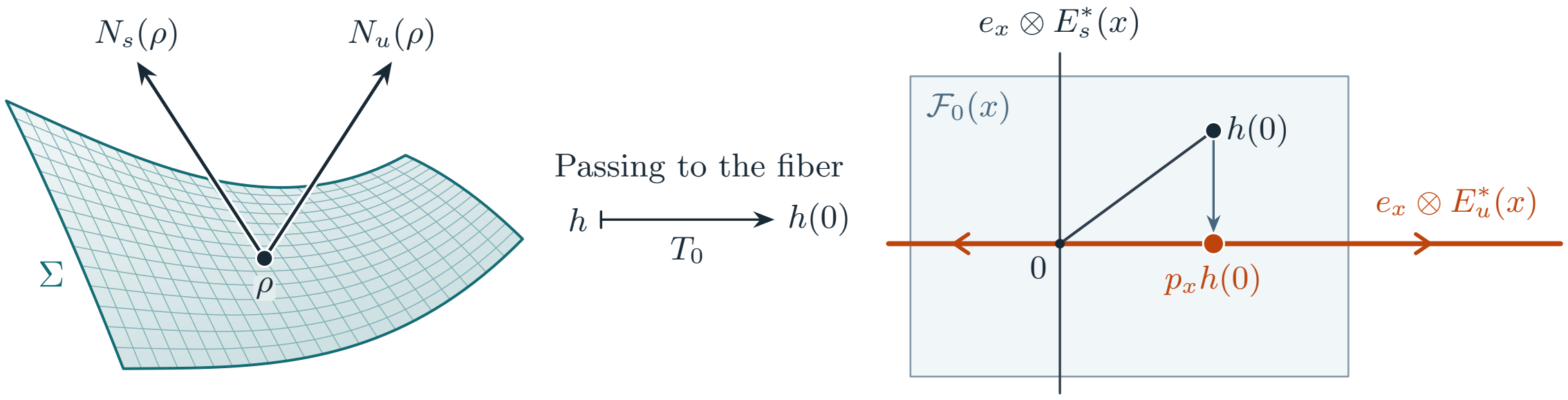
\begin{figure}[htbp]
  \centering
\begin{tikzpicture}[
   line cap=round,line join=round,
   every node/.style={inner sep=1.3pt, text=ink, font=\small},
   smallhead/.style={-{Stealth[length=4.8pt,width=3.8pt]}},
   normal/.style={ink,line width=.9pt,-{Stealth[length=6.2pt,width=5pt]},
       preaction={draw=white,line width=2.2pt}},
   wire/.style={sea!53,line width=.28pt},
   axis/.style={ink!90,line width=.64pt},
   dot/.style={circle,fill=ink, draw=white, line width=.55pt,inner sep=0pt,minimum size=4.6pt}]
\definecolor{ink}{HTML}{182936}
\definecolor{sea}{HTML}{146C75}
\definecolor{slate}{HTML}{48667D}
\definecolor{fire}{HTML}{BD440D}
\definecolor{ice}{HTML}{F1F6F9}

% Local picture of the symplectic trapped set.
\coordinate (rho) at (0,-.39);
\begin{scope}[declare function={
   xx(\u,\v)=1.91*\u-.56*\v;
   yy(\u,\v)=-.39+.48*\u*\u+.18*\u*\u*\u+.84*\v-.44*\u*\v-.075*\v*\v;}]
  \def\surface{plot[domain=-1:1,variable=\t,samples=42]
      ({xx(\t,-1)},{yy(\t,-1)}) --
    plot[domain=-1:1,variable=\t,samples=14]
      ({xx(1,\t)},{yy(1,\t)}) --
    plot[domain=1:-1,variable=\t,samples=42]
      ({xx(\t,1)},{yy(\t,1)}) --
    plot[domain=1:-1,variable=\t,samples=14]
      ({xx(-1,\t)},{yy(-1,\t)}) --cycle}
  \path[top color=sea!7,bottom color=sea!23,shading angle=18] \surface;
  \foreach \k in {-6,...,6}
    \draw[wire] plot[domain=-1:1,variable=\t,samples=42,smooth]
      ({xx(\t,\k/7)},{yy(\t,\k/7)});
  \foreach \k in {-10,...,10}
    \draw[wire] plot[domain=-1:1,variable=\t,samples=8,smooth]
      ({xx(\k/11,\t)},{yy(\k/11,\t)});
  \draw[sea,line width=.74pt] \surface;
\end{scope}
\node[text=sea,font=\normalsize] at (-2.04,-.54) {$\Sigma$};

% Each arrow represents a vector in one of the two normal lines at rho.
% The symplectic orthogonal is defined by Omega, independently of angles.
\draw[normal] (rho)--(-1.22,1.49) node[above=1pt] {$N_s(\rho)$};
\draw[normal] (rho)--( 1.22,1.49) node[above=1pt] {$N_u(\rho)$};
\node[dot] at (rho) {};
\node[below=4.5pt,fill=sea!12,inner sep=.65pt,rounded corners=1.2pt] at (rho) {$\rho$};

% The arrow acts on a normal profile, not on a normal vector.
\begin{scope}[shift={(4.16,-.02)}]
  \node[font=\small] at (0,.49) {Passing to the fiber};
  \draw[ink,line width=.65pt,-{Stealth[length=5.8pt,width=4.5pt]}] (-.94,0)--(.72,0)
    node[pos=0,left=2pt] {$h$} node[pos=1,right=2pt] {$h(0)$}
    node[midway,below=3pt] {$T_0$};
  \draw[ink,line width=.65pt] (-.94,-.078)--(-.94,.078);
\end{scope}

% Degree zero. The two axes in the coefficient fiber are the covector lines
% tensored with the chosen positive unit dual half-density.
\begin{scope}[shift={(7.61,-.25)}]
  \path[fill=ice,draw=slate!65,line width=.5pt] (-1.43,-1.27) rectangle (2.76,1.60);
  \node[anchor=north west,text=slate] at (-1.33,1.51) {$\mathcal F_0(x)$};
  \draw[axis] (0,-1.43)--(0,1.82) node[above=2pt] {$e_x\otimes E_s^\ast(x)$};
  % The two arrows indicate expansion without choosing an orientation.
  \draw[fire,line width=1.35pt] (-1.64,0)--(4.79,0);
  \foreach \x/\side in {-1.01/1,3.54/-1}
    \draw[fire,line width=1.05pt] ({\x+\side*.135},.092)--(\x,0)--({\x+\side*.135},-.092);
  \coordinate (H) at (1.47,1.08);
  \coordinate (U) at (1.47,0);
  \draw[axis,line width=.76pt] (0,0)--(H);
  % Projection parallel to the stable covector line.
  \draw[slate,smallhead,line width=.63pt,shorten >=3pt]
    (H)--(U);
  \node[dot] at (H) {};
  \node[right=2pt] at (H) {$h(0)$};
  \node[dot,fill=fire,minimum size=5.7pt] at (U) {};
  \node[below=4pt,text=fire] at (U) {$p_xh(0)$};
  \fill[ink] (0,0) circle (1.32pt);
  \node[below left=2pt] at (0,0) {$0$};
  \node[above=5pt,text=fire] at (3.80,0) {$e_x\otimes E_u^\ast(x)$};
\end{scope}
\end{tikzpicture}
    \caption{At $\rho=(x,s\alpha_x)\in\Sigma$, the Taylor coefficient of degree zero of the normal profile $h$ is $h(0)\in\mathcal F_0(x)$. The projection $p_x$ extracts its component along the expanding line $e_x\otimes E_u^\ast(x)$, shown in orange. On this line, transport multiplies the norm by $q_t(x)^{1/2}$.}
\end{figure}

In Taylor degree $j=0$, Equation \eqref{eq:ct-model-factors} gives, for $t\geq0$,
\[
\begin{aligned}
    \|G_x(-t)p_x\|&\leq Ce^{-\eta t/2},\\
    \|G_x(t)(\operatorname{Id}-p_x)\|&\leq Ce^{-3\eta t/2},
\end{aligned}
\]
uniformly over $x\in M$. The norms are the operator norms
between the corresponding fibers of $\mathcal F_0$ and $\eta$ is the same as in \eqref{eq:ct-uniform-expansion}. For each $j>0$, this also yields a forward growth rate of at most $-\eta/2$.

\subsection{The splitting of transverse 1-forms modulo compact operators}\label{sub:contact-gap}

Our first objective is to separate the two covector components of the time-one operator
\[
    T:=e^A,\quad \text{with}\;A:=-\mathcal L_X|_{\mathcal E_0}.
\]
The difficulty is that, although the directions of $E_u^\ast$ and $E_s^\ast$ vary smoothly along the flow, these bundles need not be smooth transversely to it.

Given a smooth coefficient bundle $F\to M$, write $H(F):=\mathcal H_W(M;F)$ for the anisotropic space of \cite[Theorem 4.8]{faure_bands_2024} and put $H:=H(\mathcal E_0)$. Throughout, we complexify the coefficient bundles when needed. We will choose the order of the scalar weight $W$ defined in \cite[Equations 4.15-4.16]{faure_bands_2024} sufficiently large for $A$ and the transport generators on the two orientation line bundles introduced below, so that the scalar band estimates apply and the spectrum of $A$ in $\{z\in\mathbb C:\Re z\geq c\}$ consists of discrete Pollicott-Ruelle resonances, with $c$ as in Subsection \ref{sub:contact-packets}. The propagator $e^{tA}=e^{-t\mathcal L_X}$ then forms a strongly continuous group on $H$. Let $F_1,F_2\to M$ be two such bundles, put $H_i:=H(F_i)$ for $i\in\{1,2\}$ and consider:
\begin{itemize}
    \item $\mathcal L(H_1,H_2)$, the space of bounded linear operators from $H_1$ to $H_2$,
    \item $\mathcal K(H_1,H_2)$, the closed subspace of compact linear operators.
\end{itemize}
For $B\in\mathcal L(H_1,H_2)$, write $[B]$ for its class modulo compact operators, i.e.
\[
    [B]:=\{B+K: K\in \mathcal K(H_1,H_2)\}\in \frac{\mathcal L(H_1,H_2)}{\mathcal K(H_1,H_2)}.
\]
The quotient norm is given by
\[
    \|[B]\|=\inf\{\|B-K\|:K\in \mathcal K(H_1,H_2)\}.
\]
When $H_1=H_2$, this quotient is a Banach algebra under composition, called the \textit{Calkin algebra}. In this case, the essential spectrum of $B$ is defined as the spectrum of its class, that is,
\[
    \sigma_{\operatorname{ess}}(B):=\sigma([B]).
\]
Given a smooth bundle map $f:F_1\to F_2$ over the identity, let $M_f$ denote pointwise multiplication by $f$. Fix smooth connections and set
\[
    p_{m,X}(f):=\sum_{k=0}^m\|\nabla_X^k f\|_\infty .
\]
Here, the connection acts on $\operatorname{Hom}(F_1,F_2)$, and for scalar functions we take $\nabla_X=X$.

\begin{lemma}\label{lemma:contact-aux}
    There are $m\in\mathbb N$ and $C>0$, independent of $f$, such that
    \begin{equation}\label{eq:ct-essential-multiplier}
        \|[M_f]\|\leq C p_{m,X}(f).
    \end{equation}
\end{lemma}

The proof is in Appendix \ref{sub:proofcontact} and uses the wave-packet transform $\mathcal T$ of \cite[Section 2.5]{faure_bands_2024}. Consider a finite covering of $M$ by flow boxes. In the $j$-th one, write $\rho=(x,\xi)$ and take coordinates $x=(y,z)$ in which the flow of $Y=-X$ acts by $(y,z)\mapsto(y,z+t)$. For $|\xi|\gg1$, the \textit{wave packet} $\Phi_{j,\rho}$ centered at $\rho$ has the local model
\[
    \Phi_{j,\rho}(x')\sim a_\rho\chi(x'-x) \exp\left(i\xi\cdot(x'-x)-\|x'-x\|_{g_\rho}^2\right),
\]
see \cite[Equation 2.32]{faure_bands_2024}. Here, $a_\rho$ is a normalization factor, $\chi$ is a local cutoff, and $g_\rho$ denotes the packet metric defined in \cite[Equation 2.25]{faure_bands_2024} restricted to the position variables. The symbol $\sim$ indicates the oscillatory (complex) phase and the localization scales of the packet at high frequency. Transversely to the flow, its spatial and frequency widths are of orders $\langle\xi\rangle^{-1/2}$ and $\langle\xi\rangle^{1/2}$, respectively, where we use the Japanese bracket
\[
    \langle\xi\rangle:=\big(1+|\xi|^2\big)^{1/2}.
\]
Along the flow, both widths are of order one. In a local orthonormal frame for $F$, the wave-packet coefficients of a section $u\in C^\infty(M;F)$ are obtained by testing $u$ against the packets $\Phi_{j,\rho}$, i.e.
\[
    (\mathcal Tu)_j(\rho)=\langle\Phi_{j,\rho},u\rangle,\quad \rho\in T^\ast M,
\]
where the pairing is taken componentwise. The transform satisfies
\begin{equation}\label{eq:ct-wave-transform}
    \mathcal T^\dagger \mathcal T=\operatorname{Id}: L^2(M;F)\rightarrow L^2(M;F),
\end{equation}
where $\mathcal T^\dagger$ denotes the $L^2$-adjoint of $\mathcal T$. In the reverse order, the operator $\mathcal T\mathcal T^\dagger$ is the orthogonal projection onto the range of $\mathcal T$ in the space of packet coefficients, cf. \cite[Equations 2.33-2.35]{faure_bands_2024}. For the analogous property of the Euclidean FBI transform, see \cite[Theorem 13.7]{zworski_semiclassical_2012}. The norm defining the anisotropic space $H(F)$ is
\[
     \|u\|_{H(F)}=\|W\mathcal Tu\|_{L^2(T^\ast M)},
\]
where we suppress the sum over charts and fiber components, cf. \cite[Equation 4.17]{faure_bands_2024}. Now, suppose that the bundle map $f$ and its first $m$ covariant derivatives along $X$ are continuous. In each flow box, multiply its matrix by a smooth partition function supported inside the box and convolve with a smooth approximate identity. In these coordinates, differentiation of the matrix entries along the direction of the flow commutes with convolution. Since the connection coefficients are smooth, the resulting smooth maps $f_i$ converge to $f$ in $p_{m,X}$. By Equation \eqref{eq:ct-essential-multiplier}, we may define
\[
    \mathcal M(f):=\lim_{i\to\infty}[M_{f_i}].
\]
Note that this makes $\mathcal M(f)$ independent of the choice of the flow-box partition. The product rule gives $\mathcal M(fg)=\mathcal M(f)\mathcal M(g)$ for composable bundle maps. In particular, if $f$ and $f^{-1}$ have this regularity, their classes are mutually inverse. Our objective is to decompose the time-one operator $T$, modulo compact operators, into two independent transport operators corresponding to the two invariant covector lines. However, the limited transverse regularity of these lines prevents us from directly applying the corresponding change of frame on the anisotropic spaces. The advantage of passing to the quotient by compact operators is that, by Lemma \ref{lemma:contact-aux}, we only need to control derivatives along the direction of the flow.

To this end, consider the splitting $\mathcal E_0=E_u^\ast\oplus E_s^\ast$. Let $L_+$ and $L_-$ be the complexified orientation line bundles associated with $E_u^\ast$ and $E_s^\ast$, respectively. Local orientations give reference frames for these and, on overlaps, the change of frame is a locally constant sign. Thus, each line $L_\pm$ admits a canonical flat connection $\nabla^\pm$. Since the wave-packet transform acts componentwise and we use the same scalar weight $W$ on both bundles, we have
\[
    H(L_+\oplus L_-)=H(L_+)\oplus H(L_-).
\]
Fix $x\in M$ and choose orientations of the real lines $E_u^\ast(x)$ and $E_s^\ast(x)$. Denote by $e_\pm$ the corresponding generators of $L_\pm(x)$, and let $\xi_u\in E_u^\ast(x)$ and $\xi_s\in E_s^\ast(x)$ be the unique positively oriented unit covectors with respect to the adapted norms introduced in Subsection \ref{sub:contact-pairing}. Define
\[
    U_x:L_+(x)\oplus L_-(x)\rightarrow\mathcal E_0(x):(ae_+,be_-)\mapsto a\xi_u+b\xi_s,
\]
for $a,b\in\mathbb C$. Reversing either orientation changes the sign of both the corresponding generator and its associated unit covector. Hence $U_x$ is independent of these choices and defines a continuous bundle isomorphism
\[
    U:L_+\oplus L_-\rightarrow\mathcal E_0.
\]
Let $\tau^\pm_{x,t}:L_\pm(x)\to L_\pm(\varphi_t(x))$ denote flat parallel transport along the orbit segment from $x$ to $\varphi_t(x)$. By \eqref{eq:expansioncontractionxi}, we have
\[
    \mathcal P_{x,t}\circ U_x =U_{\varphi_t(x)}\circ\big(q_t(x)\tau^+_{x,t}\oplus q_t(x)^{-1}\tau^-_{x,t} \big).
\]
Differentiating in $t$ shows that $U$ has continuous derivatives of every order along $X$, as does $U^{-1}$. The class $\mathcal M(U)$ is therefore invertible even when the covector lines are non-orientable, with
\[
    \mathcal M(U)^{-1}=\mathcal M(U^{-1}).
\]
Let $S_{\pm,t}:C^\infty(M;L_\pm)\rightarrow C^\infty(M;L_\pm)$ denote the transport on sections of $L_\pm$. Explicitly,
\[
    (S_{\pm,t}u)(\varphi_t(x))=\tau^\pm_{x,t}u(x).
\]
By \cite[Theorem 4.8]{faure_bands_2024}, these operators extend to a strongly continuous group on $H(L_\pm)$. For a potential $V:M\rightarrow\mathbb R$ with continuous derivatives along $X$ of every order, set
\begin{equation}\label{eq:linetransport}
    I_tV(x):= \int_0^t V(\varphi_s(x))ds\quad \text{and}\quad \mathcal S_\pm(V):=[S_{\pm,1}]\mathcal M(e^{I_1 V}).
\end{equation}
When $V\in C^\infty(M;\mathbb R)$, consider the generator
\begin{equation}\label{eq:connectionpotential}
    A_\pm(V):=-\nabla_X^\pm+V.
\end{equation}
Solving the corresponding transport equation along the flow gives
\[
    (e^{tA_\pm(V)}u)(\varphi_t(x))=e^{I_tV(x)}\tau^\pm_{x,t}u(x).
\]
Consequently, we have the identity
\[
    e^{tA_\pm(V)}=S_{\pm,t}M_{e^{I_tV}},
\]
and passing to the quotient by compact operators, after taking $t=1$, we obtain
\[
    \mathcal S_\pm(V)=[e^{A_\pm(V)}].
\]
The advantage of the definition in \eqref{eq:linetransport} over this identity is that it makes sense for potentials with weaker transverse regularity, such as the expansion rate $J$ introduced in \eqref{eq:contactlogs}. Let us now express the original time-one operator $T$ in terms of these classes. Using the identity for $\mathcal P_{x,t}\circ U_x$ above and \eqref{eq:contactlogs}, we obtain
\begin{equation}\label{eq:contactsplits}
    \mathcal M(U)^{-1} [T] \mathcal M(U) = \mathcal S_+(J) \oplus \mathcal S_{-} (-J).
\end{equation}
To see this, write $S_{0,t}:=S_{+,t}\oplus S_{-,t}$. Take smooth bundle maps $U_i$ converging to $U$ in $p_{m,X}$. The operator $T M_{U_i}S_{0,1}^{-1}$ is multiplication by a bundle map. At the endpoint $\varphi_1(x)$, this map is $\mathcal P_{x,1}U_i(x)$ composed with the inverse transport back to $x$. At this fixed time, its coefficients converge with their first $m$ derivatives along the flow. In the limit, its two components are those of $U(\varphi_1(x))$ multiplied by $q_1(x)$ and $q_1(x)^{-1}$, respectively. Passing to the quotient finally proves Equation \eqref{eq:contactsplits}.

\subsection{The essential spectrum of the time-one operator}\label{sub:contact-packets}

Fix two real numbers $c,\ell>0$ such that $c<\ell<\eta/2$. Choose $\delta>0$ small enough that $\ell<\eta/2-2\delta$, and take a smooth potential $V:M\rightarrow\mathbb R$ satisfying
\[
    \|V-J\|_\infty<\delta,
\]
where $J$ is the expansion rate in \eqref{eq:contactlogs}. With $c$ and $V$ now fixed, we choose the order of $W$ as specified in Subsection \ref{sub:contact-gap}. Put
\[
    b:=\frac{\eta}{2}-\delta \quad\text{and}\quad a:=b-\delta.
\]
In particular, we have $0<c<\ell<a<b$. We write $r(B)$ for the spectral radius of a bounded operator or of an element of the Calkin algebra. We will prove that
\begin{equation}\label{eq:contactspectrum}
    \sigma_{\operatorname{ess}}(T) \subset \{|z|\leq e^{-a}\}\cup\{|z|\geq e^a\}\quad\text{and}\quad \sigma_{\operatorname{ess}}(T)\cap\{|z|\geq e^a\} \neq \varnothing.
\end{equation}
The first assertion gives a gap in the essential spectrum of $T$ on transverse 1-forms. The second ensures that there is spectrum on the expanding side of that gap.

To begin with, consider the transport generator $A_+(V)$ defined in \eqref{eq:connectionpotential} for the line $L_+$. Take the bundle $\mathcal F_j$ as in \eqref{eq:ct-taylor} but with $L_+$ instead of $\mathcal E_0$. The dual half-density contributes a factor $q_t(x)^{-1/2}$ to the transport of sections, while the polynomial of degree $j$ contributes $q_t(x)^{-j}$. Since flat transport on $L_+$ is isometric, the same computation as in \eqref{eq:ct-model-factors} gives
\[
    \frac{|G_x(t)w|}{|w|}=
    \begin{cases}
        q_t(x)^{-1/2} e^{I_t V(x)} & \text{if}\;w\in\mathcal F_0(x),\\
        q_t(x)^{-3/2} e^{I_t V(x)} & \text{if}\;w\in\mathcal F_1(x),
    \end{cases}
\]
where $w\neq 0$ and $G_x(t)$ now denotes the transport induced by $e^{tA_+(V)}$ on the Taylor coefficients. By the choice of $V$ and Equation \eqref{eq:contactlogs}, we have, for $t\geq0$,
\begin{equation}\label{eq:ct-potential-bound} 
    q_t(x)e^{-\delta t}\leq e^{I_tV(x)}\leq q_t(x)e^{\delta t}.
\end{equation}
Together with \eqref{eq:ct-uniform-expansion}, these inequalities place the zeroth resonance band for $A_+(V)$ in the half-plane $\{z\in\mathbb C:\Re z\geq b\}$ and the first band in $\{z\in\mathbb C:\Re z\leq-b\}$, see \cite[Equations 1.5-1.6]{faure_bands_2024}. Each higher degree carries a further factor $q_t^{-1}$ relative to the preceding degree, so all higher bands also lie in $\{z\in\mathbb C:\Re z\leq-b\}$. Thus, the zeroth band is isolated. By \cite[Theorem 1.8]{faure_bands_2024}, the open annulus $\{z\in\mathbb C:e^{-b}<|z|<e^b\}$ is disjoint from the spectrum of $\mathcal S_+(V)$. Define the projections
\begin{equation}\label{eq:contourprojectors}
    Q:=\frac{1}{2\pi i}\oint_{|z|=1}(z-\mathcal S_+(V))^{-1}dz\quad\text{and}\quad P:=\operatorname{Id}-Q,
\end{equation}
where the integration contour is positively oriented. The projections $Q$ and $P$ correspond to the parts of the spectrum of $\mathcal S_+(V)$ inside and outside the unit circle, respectively. On the part selected by $P$, the spectral values of $\mathcal S_+(V)^{-1}$ are the reciprocals of those of $\mathcal S_+(V)$. Consequently, taking spectral radii, we obtain
\begin{equation}\label{eq:contactradius}
    r(\mathcal S_+(V)Q)\leq e^{-b}\quad\text{and}\quad r(\mathcal S_+(V)^{-1}P)\leq e^{-b}.
\end{equation}
Let us check that $P\neq0$. Otherwise, $Q$ would be the identity and, by Equation \eqref{eq:contactradius}, the essential spectral radius of the operator $e^{A_+(V)}$ on $H(L_+)$ would satisfy
\[
    r(\mathcal S_+(V))\leq e^{-b}<1.
\]
Consequently, its spectrum outside the closed unit disk would consist of finitely many eigenvalues of finite algebraic multiplicity. On the other hand, the Weyl law for isolated bands in \cite[Theorem 1.11]{faure_bands_2024}, applied in degree $j=0$ with $0<\varepsilon<b/2$, gives infinitely many distinct eigenvalues $\lambda$ of $A_+(V)$ with $\Re\lambda>b/2$. Taking a non-zero eigenvector $u_\lambda$ for each of them, we have
\[
    e^{A_+(V)}u_\lambda=e^\lambda u_\lambda,\quad \text{with}\quad |e^\lambda|>e^{b/2}>1.
\]
Since these eigenvectors are linearly independent, we obtain a contradiction even if some of the exponentials coincide. Thus, $P$ is non-zero.

Now, let us pass from the smooth approximation $V$ to the original expansion rate $J$. To this end, we prove that $P$ commutes with $\mathcal M(f)$ for every scalar function $f$ whose derivatives along $X$ are continuous up to order $m$. Applying the transport formula and then approximating by smooth functions using \eqref{eq:ct-essential-multiplier}, we obtain
\begin{equation}\label{eq:ct-conjugation}
    \mathcal S_+(V)^n\mathcal M(f)\mathcal S_+(V)^{-n}=\mathcal M(f\circ\varphi_{-n}),\quad n\in\mathbb Z.
\end{equation}
The family on the left-hand side is bounded uniformly in $n$. Indeed, since
\[
    X^k(f\circ\varphi_{-n})=(X^kf)\circ\varphi_{-n},
\]
we have $p_{m,X}(f\circ\varphi_{-n})=p_{m,X}(f)$, and the claim follows from \eqref{eq:ct-essential-multiplier} by approximation. Taking into account that $\mathcal S_+(V)$ commutes with its spectral projections, we may write
\[
    P\mathcal M(f)Q =(\mathcal S_+(V)^{-n}P)\,\mathcal M(f\circ\varphi_{-n})\,(\mathcal S_+(V)^nQ).
\]
The first and last factors tend to zero in norm as $n\to\infty$ by \eqref{eq:contactradius}. Hence $P\mathcal M(f)Q=0$. Applying the same argument to $Q\mathcal M(f)P$ with $-n$ in place of $n$, we obtain $Q\mathcal M(f)P=0$. Since $P+Q=\operatorname{Id}$, we conclude that
\begin{equation}\label{eq:ct-band-commutes}
    P\mathcal M(f)=P\mathcal M(f)P=\mathcal M(f)P.
\end{equation}
Now, define $D:=J-V$ and, with the notation of \eqref{eq:linetransport}, write
\[
    h_n:=e^{I_n D}\quad \text{for}\;n\geq1.
\]
Using Equations \eqref{eq:linetransport} and \eqref{eq:ct-conjugation}, we obtain by induction
\[
    \mathcal S_+(J)^n=\mathcal S_+(V)^n \mathcal M(h_n)\quad\text{and}\quad \mathcal S_+(J)^{-n}=\mathcal M(h_n^{-1})\mathcal S_+(V)^{-n}.
\]
Taking $n=1$ in the first identity, we see that $P$ commutes with $\mathcal S_+(J)$. Indeed, $P$ commutes with $\mathcal S_+(V)$ by construction and with $\mathcal M(h_1)$ by Equation \eqref{eq:ct-band-commutes}. The same is true for $Q$. Moreover, we have $|I_n D|\leq\delta n$ and, for $1\leq k\leq m$,
\[
    X^k I_n D=(X^{k-1}D)\circ\varphi_n-X^{k-1}D,
\]
where the left-hand side is bounded independently of $n$. Differentiating $e^{\pm I_n D}$ along $X$ and using \eqref{eq:ct-essential-multiplier} by approximation, we obtain
\[
    \|\mathcal M(h_n)\|+\|\mathcal M(h_n^{-1})\|\leq C_D e^{\delta n},
\]
where $C_D>0$ is independent of $n$. It follows that
\[
\begin{aligned}
    \|(\mathcal S_+(J)Q)^n\| &\leq C_D e^{\delta n}\|(\mathcal S_+(V)Q)^n\|,\\
    \|(\mathcal S_+(J)^{-1}P)^n\| &\leq C_D e^{\delta n}\|(\mathcal S_+(V)^{-1}P)^n\|.
\end{aligned}
\]
Taking $n$-th roots and letting $n\to\infty$, we obtain from the spectral radius formula and \eqref{eq:contactradius}
\[
    r(\mathcal S_+(J)Q)\leq e^{-b+\delta}=e^{-a}\quad\text{and}\quad r(\mathcal S_+(J)^{-1}P)\leq e^{-a}.
\]
This concludes the analysis of the transport on $L_+$.

It remains to estimate the spectral radius of $\mathcal S_{-}(-J)$. For the smooth potential $-V$, Equations \eqref{eq:ct-potential-bound} and \eqref{eq:ct-uniform-expansion} give the following estimate for the norm factor in degree zero:
\[
    q_t(x)^{-1/2} e^{-I_t V(x)} \leq q_t(x)^{-3/2} e^{\delta t} \leq C e^{(-3\eta/2+\delta) t}.
\]
Thus, the zeroth resonance band for $A_-(-V)$ lies in the half-plane $\{z\in\mathbb C:\Re z\leq-3\eta/2+\delta\}$. By \cite[Theorem 1.8]{faure_bands_2024}, we consequently have
\[
    r(\mathcal S_{-}(-V))\leq e^{-3\eta/2+\delta}.
\]
As before, we now have to pass from $-V$ to $-J$. Since $-J=-V-D$, the argument for $L_+$ with $D$ replaced by $-D$ gives
\[
    \mathcal S_{-}(-J)^n=\mathcal S_{-}(-V)^n\mathcal M(h_n^{-1}).
\]
Enlarging $C_D$ if necessary, we obtain
\[
    \|\mathcal S_{-}(-J)^n\|\leq C_D e^{\delta n}\|\mathcal S_{-}(-V)^n\|.
\]
Taking $n$-th roots and letting $n\to\infty$, we finally obtain by the spectral radius formula
\[
    r(\mathcal S_{-}(-J))\leq e^\delta r(\mathcal S_{-}(-V)) \leq e^{-3\eta/2 + 2\delta}=e^{-\eta-a}<e^{-a}.
\]
To summarize, on the part selected by $P$ in \eqref{eq:contourprojectors}, the inverse of $\mathcal S_+(J)$ has spectral radius at most $e^{-a}$. Since $P \neq 0$, the spectrum of $\mathcal S_+(J)$ on this part is non-empty and lies in $\{|z|\geq e^a\}$. Both the spectrum on the complementary part and that of $\mathcal S_{-}(-J)$ lie in $\{|z|\leq e^{-a}\}$. The conjugacy in \eqref{eq:contactsplits} then proves \eqref{eq:contactspectrum}.

\subsection{From a resonance-free half-plane to a growth bound}\label{sub:contact-strip}

Let $c$ and $\ell$ be as in Subsection \ref{sub:contact-packets}, so that $0<c<\ell<a$. Throughout this subsection, we denote by $\|\cdot\|$ both the norm on $H$ and the induced operator norm on $\mathcal L(H)$, depending on the context. Suppose, for a contradiction, that the generator $A=-\mathcal L_X$ on transverse 1-forms has no resonances in the half-plane $\{z\in\mathbb C:\Re z>c\}$. Our objective is to prove that
\begin{equation}\label{eq:ct-semigroup}
    \|e^{-t\mathcal L_X}\|\leq C_\ell e^{\ell t}
\end{equation}
for all $t\geq0$ and some constant $C_\ell>0$. Recall from \eqref{eq:resolvent} that, for $\Re z$ sufficiently large, the forward resolvent is given by
\[
    R(z)=(z-A)^{-1}=\int_0^\infty e^{-zt}e^{-t\mathcal L_X}\,dt.
\]
The proof is divided into two parts.

First, under this assumption, let us show that
\begin{equation}\label{eq:ct-gap}
    \sup_{\nu\in\mathbb R}\|R(\ell+i\nu)\|<\infty.
\end{equation}
In this case, the resolvent is holomorphic on $\{z\in\mathbb C:\Re z>c\}$ and hence bounded on every compact segment of the vertical line $\{z\in\mathbb C:\Re z=\ell\}$. If Equation \eqref{eq:ct-gap} failed, we could therefore choose a sequence of real numbers $\{\nu_j:j\in\mathbb N\}$ with $|\nu_j|\to\infty$ such that
\[
    \|R(z_j)\|\to\infty\quad\text{for}\; z_j:=\ell+i\nu_j.
\]
For each $j\in\mathbb N$, take a unit vector $v_j\in H$ with $\|R(z_j)v_j\|\geq\|R(z_j)\|/2$ and define
\[
    u_j:=\frac{R(z_j)v_j}{\|R(z_j)v_j\|}.
\]
This gives a sequence of normalized vectors $u_j\in D(A)$, where $D(A)$ denotes the domain of $A$ in $H$, satisfying
\[
    \|(z_j-A)u_j\|=\frac{1}{\|R(z_j)v_j\|}\leq\frac{2}{\|R(z_j)\|}=o(1)\quad\text{as}\quad j\to\infty.
\]
The sequence $\{u_j:j\in\mathbb N\}$ converges weakly to zero in $H$. To see this, let $A^\ast$ denote the adjoint of $A$ in $H$ and test $(z_j-A)u_j$ against $v\in D(A^\ast)$. We obtain
\[
    |z_j|\,|\langle u_j,v\rangle|\leq\|A^\ast v\|+o(1)\|v\|.
\]
Since $|z_j|\to\infty$, the pairing tends to zero for every $v\in D(A^\ast)$. As $\|u_j\|=1$ and $D(A^\ast)$ is dense in $H$, the weak convergence follows. Now, differentiate
\[
    e^{(1-t)z_j}e^{tA}u_j
\]
with respect to $t$ and integrate between $t=0$ and $t=1$. This gives
\[
    (T-e^{z_j})u_j=\int_0^1 e^{(1-t)z_j}e^{tA}(A-z_j)u_j\,dt\rightarrow0.
\]
Pass to a subsequence such that $e^{z_j}\to\zeta$, where $|\zeta|=e^\ell$. As $0<\ell<a$, Equation \eqref{eq:contactspectrum} implies that the class $[T-\zeta I]$ in the Calkin algebra of $H$ is invertible. This means that there exist a bounded operator $B$ and a compact operator $K$ with
\[
    B(T-\zeta I)=I+K.
\]
Applying both sides to $u_j$, we obtain
\[
    u_j=B(T-\zeta I)u_j-Ku_j\rightarrow0
\]
in $H$, since $(T-\zeta I)u_j\rightarrow0$ and compactness of $K$ implies that $Ku_j\rightarrow0$ by weak convergence. This contradicts $\|u_j\|=1$ and proves \eqref{eq:ct-gap}.

Second, on the anisotropic space $H$ there are constants $M>0$ and $\omega_H\in\mathbb R$ such that
\[
    \|e^{tA}\|\leq M e^{\omega_Ht},\quad t\geq0.
\]
Choose $r>\max\{\ell,\omega_H\}$. The Laplace formula for the resolvent, see \cite[Section 9.1]{lefeuvre_microlocal_2025}, gives
\begin{equation}\label{eq:contactlaplace}
    \sup_{\Re z\geq r}\|R(z)\|\leq \frac{M}{r-\omega_H}.
\end{equation}
With this and \eqref{eq:ct-gap}, the only region in which we still need a uniform bound for the resolvent is the strip $\{z\in\mathbb C:\ell\leq\Re z\leq r\}$. Let $S_0$ denote an open rectangle of height $1/2$ centered on the real axis, containing $[\ell,r]$ in its interior and with closure contained in $\{z\in\mathbb C:\Re z>c\}$. For $\nu\in\mathbb R$, consider the translated version $S_\nu:=S_0+i\nu$. Following \cite[Equations 5.35-5.38]{faure_weylfractal_2024}, we introduce the absorber
\[
    K_\nu:=\Lambda\operatorname{Op}(\varpi_\nu)
\]
and write the resolvent of the modified operator $A'_\nu:=A-K_\nu$ as
\[
    R_{\operatorname{abs},\nu}(z):=(z-A'_\nu)^{-1}.
\]
Here, we denote by $\Lambda$ the decay rate of $W$, chosen so that the lower bound on $\Re z$ in \cite[Equation 5.33]{faure_weylfractal_2024} is less than $c$. For the rectangle $S_\nu$ centered at height $\nu$, take the frequency parameter in \cite[Equations 5.33-5.35]{faure_weylfractal_2024} to be $\nu-1/2$. The function $\varpi_\nu$ is a slowly varying scalar cutoff to a neighborhood, in packet units, of the slice $\omega=\nu-1/2$ of $\Sigma$, where $\omega(x,\xi)=\xi(Y_x)$. It acts on the transverse covector factor by the identity. We write $\operatorname{Op}$ for the wave-packet quantization of \cite[Equation 4.67]{faure_weylfractal_2024}, i.e.
\[
    \operatorname{Op}(\varpi_\nu)u=\mathcal T^\dagger(\varpi_\nu\mathcal Tu).
\]
Fix a sufficiently large cutoff radius. By \cite[Equation 5.37 and Lemma 5.16]{faure_weylfractal_2024}, we have
\[
    \|R_{\operatorname{abs},\nu}(z)\|\leq C\quad\text{and}\quad \|K_\nu\|_1\leq M_\nu:=C(1+|\nu|)^N.
\]
Here the constants $C,N>0$ can be chosen uniformly for all sufficiently large $|\nu|$ and all $z\in S_\nu$, and $\|\cdot\|_1$ denotes the trace norm on $H$. Set
\[
    D_\nu(z):=I-R_{\operatorname{abs},\nu}(z)K_\nu,\quad z\in S_\nu.
\]
Rewriting $z-A=(z-A+K_\nu)D_\nu(z)$ yields
\begin{equation}\label{eq:ct-factor}
    R(z)=D_\nu(z)^{-1}R_{\operatorname{abs},\nu}(z)\quad\text{and}\quad D_\nu(z)^{-1}=I+R(z)K_\nu.
\end{equation}
Since $D_\nu(z)-I$ is a holomorphic family of trace-class operators, the Fredholm determinant $f_\nu(z):=\det D_\nu(z)$ is well-defined and holomorphic on $S_\nu$. Moreover, it has no zeros there by our initial assumption. The trace-norm determinant bound then gives
\[
    \log|f_\nu(z)|\leq C M_\nu\quad\text{for all}\; z\in S_\nu.
\]
At $z_\ast =r+i\nu$, we can use the second identity in \eqref{eq:ct-factor} and the resolvent bound on the line $\Re z=r$ to obtain the estimate
\[
    |f_\nu(z_\ast )|^{-1}=|\det(I+R(z_\ast )K_\nu)| \leq \exp \big( \|R(z_\ast )\| \, \|K_\nu\|_1 \big)\leq e^{C M_\nu}.
\]
It follows that $g_\nu:=1+CM_\nu-\log|f_\nu|$ is a positive real-valued harmonic function on $S_\nu$, with $g_\nu(z_\ast )\leq 1+C^\prime M_\nu$ for some constant $C^\prime>0$. Now, fix a chain of disks in $S_0$ covering the interval $[\ell,r]$ and translate it by $i\nu$. Applying Harnack's inequality along this chain yields
\[
    \log|f_\nu(x+i\nu)|\geq -C^{\prime\prime} M_\nu
\]
for all $\ell\leq x\leq r$, with a constant $C^{\prime\prime}>0$ independent of $\nu$. The Fredholm determinant inequality
\[
    |f_\nu(z)|\,\|D_\nu(z)^{-1}\| \leq\exp\big(\|R_{\operatorname{abs},\nu}(z)K_\nu\|_1\big)
\]
and Equation \eqref{eq:ct-factor} imply
\begin{equation}\label{eq:ct-strip-growth}
    \|R(x+i\nu)\|\leq\exp\big(C(1+|\nu|)^N\big),\quad \ell\leq x\leq r.
\end{equation}
By compactness, we may enlarge $C$ to cover the remaining values of $\nu$.

To conclude the proof, we use the fact that the resolvent is uniformly bounded on both vertical boundaries of the strip. Together with the growth estimate \eqref{eq:ct-strip-growth}, this allows us to apply the Phragmén--Lindelöf principle to each scalar matrix element of $R(z)$. Taking the supremum over unit vectors and combining the resulting estimate with \eqref{eq:contactlaplace}, we deduce that
\[
    \sup_{\Re z\geq\ell}\|R(z)\|<\infty.
\]
Finally, applying the Gearhart--Prüss theorem to $A-\ell$, cf. \cite[Chapter V, Theorem 1.11]{engel_heat_2000}, yields \eqref{eq:ct-semigroup}.

\subsection{The 2-form resonance and the dynamo bound}\label{sub:contact-finish}

Under the assumption made for contradiction in Subsection \ref{sub:contact-strip}, Equation \eqref{eq:ct-semigroup} at integer times implies $\|T^n\|\leq C_\ell e^{\ell n}$. The spectral radius formula therefore yields
\[
    r(T)=\lim_{n\to\infty}\|T^n\|^{1/n}\leq e^\ell.
\]
On the other hand, \eqref{eq:contactspectrum} gives a point of $\sigma_{\operatorname{ess}}(T)\subset\sigma(T)$ of modulus at least $e^a$. Since $\ell<a$, the two bounds are incompatible. Consequently, there is a resonance $\lambda$ of $-\mathcal L_X$ on transverse 1-forms such that $\Re\lambda>c$. Take a non-zero resonant eigenform $u$ at $\lambda$. Since $\iota_Xu=0$, Cartan's formula gives
\[
    \iota_Xdu=\mathcal L_Xu-d(\iota_Xu)=-\lambda u\neq0.
\]
Thus $du$ is a non-zero exact 2-form, and commutation of $d$ with $\mathcal L_X$ gives $-\mathcal L_Xdu=\lambda du$, as in Lemma \ref{lemma:2formresonanceisomorphism}. Moreover, since differential operators do not enlarge the wavefront set, we have $\operatorname{WF}(du)\subseteq\operatorname{WF}(u)\subseteq E_u^\ast$. The definition of $\Lambda_2$ and Lemma \ref{lemma:viscous} give
\[
    0<c<\Re\lambda\leq\Lambda_2\leq\gamma_0.
\]
Thus, $X$ is a kinematic fast dynamo. This proves the first part of Theorem \ref{thm:contact}.

\section{Theorem \ref{thm:contact}: the algebraic Anosov case}\label{section:examples}

The objective of this section is to prove that every algebraic Anosov flow $X\in\mathcal A_\mu$ is a kinematic fast dynamo. Up to finite covers, there are two options:
\begin{itemize}
    \item $X$ is the suspension of a hyperbolic toral automorphism with constant return time, or
    \item $X$ is the unit-speed geodesic flow on a compact surface $\Sigma$ of constant negative curvature without boundary.
\end{itemize}
We omit the details of the reduction to these two models and treat each in turn. In the first subsection, we prove the more general statement that every suspension of a volume-preserving Anosov diffeomorphism of the 2-torus with constant return time is a kinematic fast dynamo. For geodesic flows, if $\Sigma$ is orientable, then the unstable bundle of $X$ is orientable too and hence Corollary \ref{cor:orientable} gives the conclusion. This case was also solved in \cite{vishik_magnetic_1989} and \cite[Section V.4.D]{arnold_topological_2021}. For non-orientable $\Sigma$, the second subsection provides an explicit construction of a growing resonant state and yields the lower bound $\gamma_0\geq 1/2$ in curvature $-1$.

\subsection{Suspensions of toral Anosov diffeomorphisms} Denote the 2-torus by $\mathbb T^2:=\mathbb R^2/\mathbb Z^2$ and consider a smooth Anosov diffeomorphism $f:\mathbb T^2\rightarrow\mathbb T^2$. Suppose $f$ preserves a smooth area form $\nu$ on $\mathbb T^2$, i.e.,
\begin{equation}\label{eq:fvolumepreserving}
    f^\ast\nu=\nu.
\end{equation}
Fix $T>0$. The suspension manifold for the diffeomorphism $f$ with return time $T$ is the quotient
\[
    M:=(\mathbb T^2 \times [0,T])/\sim
\]
under the equivalence relation $(x,T)\sim (f(x),0)$. The elements of $M$ are equivalence classes $[x,z]$ with $x\in \mathbb T^2$ and $z\in[0,T]$. The quotient map is denoted $\pi:\mathbb T^2\times [0,T]\rightarrow M$. Equation \eqref{eq:fvolumepreserving} implies that $\nu\wedge dz$ descends to a smooth volume form $\mu$ on $M$ uniquely characterized by
\[
    \pi^\ast\mu=\nu\wedge dz.
\]
Consider the vector field
\[
    X:=\partial_z\in C^\infty(M;TM)
\]
with flow given, using the convention $[x,z+T]=[f(x),z]$ for $z\in\mathbb R$, by
\[
    \varphi_t:M\rightarrow M:[x,z]\mapsto [x,z+t].
\]
As for its dynamics:
\begin{itemize}
    \item The suspension flow of an Anosov diffeomorphism with constant return time is Anosov, see \cite[Section 18.3]{katok_introduction_1995} or \cite[Lemma 8.2.5]{lefeuvre_microlocal_2025}.
    \item Translations of $z$ by $t$ preserve $\nu\wedge dz$ in $\mathbb T^2\times \mathbb R$, and therefore $\mathcal L_X\mu=0$. To ensure \eqref{eq:incompressibility}, we choose any metric $g$ on $M$ such that $d\operatorname{vol}_g = \mu$.
\end{itemize}
When $f$ is the Arnold's cat map, this gives his classical construction, cf. \cite[Section V.4.C]{arnold_topological_2021}.

\begin{proposition}\label{prop:suspensions}
    Let $f:\mathbb T^2\rightarrow\mathbb T^2$ be a smooth, volume-preserving Anosov diffeomorphism. Its suspension $X$ with constant return time $T$ is a kinematic fast dynamo with growth rate $\gamma_0=h_{\operatorname{top}}(X)>0$.
\end{proposition}

\begin{proof}
In view of Theorem \ref{thm:main} and Proposition \ref{prop:uppergrowth}, the latter proved in the next section, it suffices to show that $\Lambda_{\operatorname{tw}}(X)=h_{\operatorname{top}}(X)$. Consider the action induced by $f$ on the first homology group of the 2-torus
\begin{equation}\label{eq:fhomology}
    f_{\ast,1}:H_1(\mathbb T^2;\mathbb Z)\rightarrow H_1(\mathbb T^2;\mathbb Z).
\end{equation}
Choose the homology classes of the two coordinate circles as a basis and write $f_{\ast,1}$ as a $2\times 2$ matrix. Let $A:\mathbb T^2\rightarrow\mathbb T^2$ be the toral automorphism whose coefficients match those of $f_{\ast,1}$. Now:
\begin{itemize}
    \item The map $f$ is a diffeomorphism and preserves the area form $\nu$, hence orientation. This implies $\det(A)=+1$ and $A\in \operatorname{SL}(2,\mathbb Z)$.
    \item The map $A$ is hyperbolic and topologically conjugate to $f$ by \cite[Theorem 18.6.1]{katok_introduction_1995}.
\end{itemize}
Therefore, the eigenvalues of $A$ are
\begin{equation}\label{eq:eigenvaluesAT2}
    \lambda_u:= \sigma\rho \quad\text{and}\quad \lambda_s:=\sigma \rho^{-1}
\end{equation}
for some $\rho>1$ and a sign $\sigma\in\{-1,1\}$ which is positive if $A$ preserves the orientation of its unstable line and negative if it reverses it. Invariance of entropy under topological conjugacy, see \cite[Corollary 3.1.4]{katok_introduction_1995}, yields
\[
    h_{\operatorname{top}}(A)=h_{\operatorname{top}}(f).
\]
The entropy formula for hyperbolic toral automorphisms in \cite[Proposition 2.6.1]{brin_introduction_2002} then gives
\begin{equation}\label{eq:toralentropy}
    h_{\operatorname{top}}(A)=\log\rho>0.
\end{equation}
Since the return time is $T$, the entropy of the suspension is $h_{\operatorname{top}}(X)=h_{\operatorname{top}}(f)/T$. The idea now is to compute the poles of the orientation-weighted orbit trace $F_X$ using $A$, cf. Equation \eqref{eq:signedorbitsumFX}.

First, let us rewrite $F_X$ in terms of the periodic points of $f$. Observe that a periodic orbit of $f$ with least period $k\geq 1$ corresponds to an orbit $\gamma$ of $X$ with minimal period $T_\gamma=kT$ and orientation sign $\chi_\gamma=\sigma^k$. The $k$ points of this orbit of $f$ are fixed by $f^n$ whenever $n=mk$. The corresponding $m$-fold traversal of $\gamma$ has orientation sign $\chi_\gamma^m=\sigma^n$. All in all, we get
\[
    F_X(z) =T\sum_{n\geq1}\sigma^n e^{-znT}\,\#\operatorname{Fix}(f^n)\quad\text{for}\quad z\in\mathbb C,\; \Re z>h_{\operatorname{top}}(X).
\]
This rearrangement is justified by the absolute convergence of $F_X$ in $\mathbb C_h$, see Subsection \ref{sub:holomorphicityFX}. The \textit{Lefschetz number} of $f^n$ is the sum
\[
    L(f^n):=\sum_{x\in\operatorname{Fix}(f^n)}\operatorname{sgn}\det(I-Df^n(x)).
\]
Each determinant on the right-hand side is negative if and only if the eigenvalue of $Df^n(x)$ with modulus greater than one is positive, so
\[
    L(f^n)=\sum_{x\in\operatorname{Fix}(f^n)}-\sigma^n= -\sigma^n\#\operatorname{Fix}(f^n).
\]
As in \eqref{eq:fhomology}, let $f_{\ast,\ell}: H_\ell(\mathbb T^2;\mathbb Z)\rightarrow  H_\ell(\mathbb T^2;\mathbb Z)$ be the induced action of $f$ on the $\ell$-th homology group of $\mathbb T^2$. Lefschetz's fixed point formula then gives
\[
    L(f^n)=\sum_{\ell \geq 0} (-1)^\ell \operatorname{tr}((f_{\ast,\ell})^n) =1-\operatorname{tr}(A^n)+1. 
\]
The two contributions other than the trace of $A^n$ come from the induced maps on $H_0(\mathbb T^2;\mathbb Z)$ and $H_2(\mathbb T^2;\mathbb Z)$. Indeed, for $H_0$ note that the 2-torus is connected and for $H_2$ that $f$ preserves its orientation. Substituting into the preceding expression for $F_X$, we obtain
\[
    F_X(z)=T\sum_{n\geq1}e^{-znT}\big(\operatorname{tr}(A^n)-2\big),\quad \Re z>h_{\operatorname{top}}(X).
\]
The eigenvalues of $A$ are those of Equation \eqref{eq:eigenvaluesAT2} and thus
\[
    \operatorname{tr}(A^n)=(\sigma\rho)^n+(\sigma\rho^{-1})^n.
\]
Summing and reorganizing terms then gives
\begin{equation}\label{eq:toralFX}
    F_X(z) =T\left(\frac{\sigma\rho}{e^{zT}-\sigma\rho} +\frac{\sigma\rho^{-1}}{e^{zT}-\sigma\rho^{-1}} -\frac{2}{e^{zT}-1} \right).
\end{equation}
This is already the expression for the meromorphic continuation of $F_X$. The argument with the Lefschetz fixed point formula is inspired by Oseledets' construction, cf. \cite[Section V.2.D]{arnold_topological_2021}. 

Second, define
\begin{equation}\label{eq:suspensionresonances}
     z_0=
    \begin{cases}
        \dfrac{\log\rho}{T}&\text{if}\;\sigma=1\\[1.4ex]
        \dfrac{\log\rho+i\pi}{T}&\text{if}\;\sigma=-1.
    \end{cases}
\end{equation}
We then have $e^{z_0T}=\sigma\rho$. Comparing with \eqref{eq:toralFX}, we see that the first term of $F_X$ has a simple pole at $z=z_0$ with residue
\[
     \operatorname*{Res}_{z=z_0}F_X(z)
    =\lim_{z\to z_0}(z-z_0)F_X(z)=\frac{T\sigma\rho}{Te^{z_0T}}=1.
\]
The other two terms of $F_X$ are holomorphic at $z_0$ since $\rho>1$, and therefore do not cancel this pole. The identification in Section \ref{section:lowerbound} shows that $z_0$ is a resonance with positive real part for the transport of 2-forms, so $h_{\operatorname{top}}(X)=\Re z_0\leq\Lambda_{\operatorname{tw}}$. With the upper bound from Proposition \ref{prop:uppergrowth}, the conclusion is $\gamma_0=h_{\operatorname{top}}(X)>0$.
\end{proof}

Equation \eqref{eq:suspensionresonances} shows how the unstable orientation affects the leading resonances. If $\sigma=-1$ and $f$ reverses the unstable direction at each point, then the unstable bundle of $X$ is non-orientable. Since the return time to the section is $T$, a closed orbit that makes $n$ returns has period $nT$ and orientation sign $(-1)^n$. The effect of the twist is therefore to shift the family of leading resonances by $i\pi/T$ in the positive imaginary direction. The shift is purely imaginary, so the dynamo growth exponent remains equal to $h_{\operatorname{top}}(X)$.

\subsection{Geodesic flows with non-orientable $\boldsymbol{E_u}$}

Let $(\Sigma,h)$ be a compact, connected, boundaryless, non-orientable surface with constant negative curvature. Without loss of generality, take $K_h\equiv-1$. The argument applies to every curvature $K_h\equiv-\kappa^2$ with $\kappa>0$ by a constant rescaling of geodesic time. The unit tangent bundle of $\Sigma$ is the three-dimensional manifold
\[
    M:=S\Sigma=\{(x,v)\in T\Sigma:h_x(v,v)=1\}.
\]
The projection is written $\pi :M\rightarrow\Sigma$. Given $(x,v)\in M$, let $c_{x,v}$ be the unit-speed geodesic on $\Sigma$ with initial conditions $c_{x,v}(0)=x$ and $\dot c_{x,v}(0)=v$. The geodesic flow on the bundle $M$ is the map
\[
    \varphi_t:M\rightarrow M,\quad \varphi_t(x,v):=(c_{x,v}(t),\dot c_{x,v}(t)).
\]
The generator is denoted $X\in C^\infty(M;TM)$. We equip $M$ with the Sasaki metric $g$, cf. \cite[Section 13.1.1.3]{lefeuvre_microlocal_2025}. The Liouville or canonical 1-form for the geodesic flow is defined at $(x,v)\in M$ by
\[
    \eta_{(x,v)}(\xi):= h_x(v, D_{(x,v)}\pi (\xi)).
\]
It satisfies $\eta(X)\equiv 1$ and $\iota_X d\eta=0$, so Cartan's formula gives $\mathcal L_X\eta=0$. Consequently, the nowhere-vanishing form
\[
    \mu:=\eta\wedge d\eta\in C^\infty(M;\Lambda^3 T^\ast M)
\]
is preserved by the flow generated by $X$. This form determines an orientation on $M$ for which it coincides with the Riemannian volume form of $g$. The incompressibility condition in \eqref{eq:incompressibility} is hence satisfied. As for the dynamics of the geodesic flow:
\begin{itemize}
    \item The constant negative curvature of $\Sigma$ makes $\varphi_t$ Anosov, see \cite[Theorem 17.6.2]{katok_introduction_1995}.
    \item Its topological entropy is $h_{\operatorname{top}}(X)=1$. The classical reference for this result is \cite{manning_entropy_1979}.
\end{itemize}
The stable and unstable line bundles of $X$ are non-orientable because $\Sigma$ is non-orientable, so Corollary \ref{cor:orientable} does not apply directly. However, we can establish the following:

\begin{proposition}\label{prop:nonorientablegeodesic}
    The field $X$ is a kinematic fast dynamo on $M$ with growth rate $\gamma_0\geq 1/2$.
\end{proposition}

\begin{proof}
Consider the orientation double cover of the surface $\Sigma$ given by
\[
    \tilde\Sigma:=\{(x,\mathfrak o_x):x\in\Sigma,\,\mathfrak o_x\text{ is an orientation of}\,T_x\Sigma\}.
\]
Since $\Sigma$ is connected and non-orientable, the cover $\tilde\Sigma$ is connected. The projection is denoted $\pi_\Sigma:\tilde\Sigma\rightarrow\Sigma$ and the corresponding deck transformation is
\[
    \sigma:\tilde\Sigma\rightarrow\tilde\Sigma: (x,\mathfrak o_x)\mapsto (x,-\mathfrak o_x).
\]
The lifted metric $\tilde h:=\pi_\Sigma^\ast h$ also has curvature $-1$, and $\sigma$ acts as an orientation-reversing isometry. Consider now the cover $\tilde M:=S\tilde \Sigma$ with projection
\[
    \pi_M:\tilde M\rightarrow M\quad\text{given by}\quad \pi_M(\tilde x,\tilde v):=\big(\pi_\Sigma(\tilde x),D\pi_\Sigma(\tilde x)\tilde v\big).
\]
It fits into the pullback diagram
\[
    \begin{tikzcd}
        M \arrow{d}[swap]{\pi} & \tilde M \arrow[dashed]{l}[swap]{\pi_M} \arrow[dashed]{d}{} \\
        \Sigma  & \tilde \Sigma\arrow{l}{\pi_\Sigma}
    \end{tikzcd}
\]
The deck transformation corresponding to $\tilde M$ is
\[
    \tau:\tilde M\rightarrow\tilde M: (\tilde x,\tilde v)\mapsto (\sigma(\tilde x),D_{\tilde x} \sigma (\tilde v)).
\]
Denote the lifted geodesic generator by $\tilde X\in C^\infty(\tilde M;T\tilde M)$. Since $\sigma$ maps the set of lifted unit-speed geodesics in $\tilde \Sigma$ to itself, the deck transformation $\tau$ commutes with the geodesic flow and we can write
\[
    \tau\circ\tilde\varphi_t=\tilde\varphi_t\circ\tau.
\]
Differentiating, we have $\tau_\ast \tilde X=\tilde X$ and hence
\[
    \tau^\ast\circ \mathcal L_{\tilde X} =\mathcal L_{\tilde X}\circ \tau^\ast.
\]
Consider the standard horocycle fields on $\tilde M$ described in \cite[Section V.4.D]{arnold_topological_2021}. We denote them by $U_+$ and $U_-$ and assume they are normalized so that
\begin{equation}\label{eq:horocyclealgebra}
    [\tilde X,U_\pm]=\pm U_\pm.
\end{equation}
With this convention, the field $U_+$ spans the stable bundle of $\tilde X$ and $U_-$ spans the unstable bundle. Together with $\tilde X$, they form a smooth global frame of $\tilde M$. Orientation reversal changes the sign of both horocycle fields, i.e.
\[
    \tau_\ast U_\pm=-U_\pm.
\]
Let $\alpha_0$ be the smooth 1-form dual to $U_+$ in this frame, that is
\[
    \alpha_0(U_+)=1\quad\text{and}\quad \alpha_0(\tilde X)=\alpha_0(U_-)=0.
\]
Because $\tau$ reverses the horocyclic vector $U_+$ to which $\alpha_0$ is dual, we have
\[
    \tau^\ast \alpha_0=-\alpha_0.
\]
In other words, the 1-form $\alpha_0$ is odd under the deck transformation on $\tilde M$ and therefore cannot descend directly to $M$. The key idea is to multiply it by an odd resonant state.

Consider the scalar Laplacian on $\tilde\Sigma$ for the metric $\tilde h$, which we write as
\[
    A:=-\Delta_{\tilde h}=-\operatorname{div}_{\tilde h}\nabla_{\tilde h}.
\]
Since $\sigma$ is an isometry, the operator $A$ commutes with $\sigma^\ast$ and therefore preserves the decomposition
\[
    L^2(\tilde\Sigma)=L^2_+\oplus L^2_-\quad\text{with}\quad L^2_\pm:=\{f\in L^2(\tilde \Sigma):\sigma^\ast f=\pm f\}.
\]
To see that the subspace $L^2_-$ is infinite-dimensional, take a disk $B\subset\tilde\Sigma$ disjoint from $\sigma(B)$. The map $u\mapsto u-\sigma^\ast u$ embeds $C_c^\infty(B)$ into $L^2_-$. The restriction of $A$ to $L^2_-$ is non-negative and self-adjoint with compact resolvent, so its eigenvalues are unbounded. Consequently, there exists a non-zero smooth function $\phi$ such that
\begin{equation}\label{eq:auxiliaryAeigenfunction}
    \sigma^\ast\phi=-\phi, \quad A\phi=\nu\phi, \quad \nu>\frac14.
\end{equation}
We define the auxiliary quantities
\[
    r:=\sqrt{\nu-\frac14}, \quad s:=\frac12+ir \quad\text{and} \quad \rho:=s-1.
\]
Consider the fiber integration operator on smooth functions $u:S\tilde\Sigma\rightarrow\mathbb C$ given by
\begin{equation}\label{eq:fiberintegration}
    (\mathcal I u)(x):=\int_{S_x\tilde\Sigma}u(x,v) dS_x(v).
\end{equation}
Here, $dS_x$ is the usual arclength measure on the unit circle $S_x\tilde\Sigma$. Extend $\mathcal I$ to distributions by duality. Dyatlov, Faure and Guillarmou's description of the Pollicott-Ruelle spectrum for hyperbolic manifolds in \cite[Section 2A]{dyatlov_power_2015} shows that $\mathcal I$ defines an isomorphism
\[
    \mathcal I: \mathcal R_0(\rho)\cap \ker U_-\rightarrow \ker(A-\nu).
\]
From the eigenfunction $\phi$ in \eqref{eq:auxiliaryAeigenfunction} we then get a resonant state $a_\phi\in\mathcal D^\prime(\tilde M)$, with $\operatorname{WF}(a_\phi)\subset \tilde E_u^\ast$, such that
\[
    -\mathcal L_{\tilde X}a_\phi=\rho a_\phi.
\]
It is the inverse image of $\phi$ under $\mathcal I$, i.e. $\mathcal I a_\phi=\phi$. Since $D_x\sigma$ carries the arclength measure on $S_x\tilde\Sigma$ to that on $S_{\sigma(x)}\tilde\Sigma$, fiber integration in \eqref{eq:fiberintegration} satisfies $\mathcal I\circ \tau^\ast =\sigma^\ast \circ \mathcal I$. Therefore, we have
\[
    \mathcal I(\tau^\ast a_\phi)=\sigma^\ast \phi=-\phi=\mathcal I(-a_\phi).
\]
Since $\tau^\ast$ preserves $\mathcal R_0(\rho)\cap\ker U_-$, injectivity of $\mathcal I$ on this space implies
\[
    \tau^\ast a_\phi=-a_\phi.
\]

To end the proof, consider now
\[
    \tilde\alpha:=a_\phi\alpha_0\in \mathcal D^\prime(\tilde M;\Lambda^1 T^\ast \tilde M).
\]
This product is well-defined because $\alpha_0$ is smooth, which also gives $\operatorname{WF}(\tilde\alpha)\subset \tilde E_u^\ast$. Both factors in the definition of $\tilde\alpha $ are odd, so
\[
    \tau^\ast \tilde\alpha =(-a_\phi)(-\alpha_0) =\tilde\alpha.
\]
Consequently, $\tilde\alpha$ descends to the base manifold as a distributional 1-form $\alpha\in\mathcal D^\prime(M;\Lambda^1 T^\ast M)$ with wavefront set $\operatorname{WF}(\alpha)\subset E_u^\ast$. The product rule gives
\[
    -\mathcal L_{\tilde X}\tilde\alpha =(-\mathcal L_{\tilde X}a_\phi)\alpha_0 +a_\phi(-\mathcal L_{\tilde X}\alpha_0)=(\rho+1)a_\phi\alpha_0 =s\tilde\alpha.
\]
Pulling back by $\pi_M$ gives
\[
    \pi_M^\ast (-\mathcal L_X\alpha)=-\mathcal L_{\tilde X}\tilde\alpha =s\tilde\alpha =\pi_M^\ast(s\alpha).
\]
Since pullback by a covering is injective, we can deduce $-\mathcal L_X\alpha=s\alpha$ downstairs. The same argument shows $\iota_X \alpha=0$ from our choice of $\alpha_0$. Now, set $\beta_0:=d\alpha$. Exterior differentiation commutes with the Lie derivative, so
\[
    -\mathcal L_X\beta_0=s\beta_0.
\]
The 2-form $\beta_0$ is automatically closed and its wavefront set satisfies $\operatorname{WF}(\beta_0)\subset E_u^\ast$. Moreover, by Cartan's formula we have
\[
    \iota_X \beta_0 =\iota_X d\alpha=\mathcal L_X\alpha-d(\iota_X\alpha) =-s\alpha\neq0.
\]
We deduce that $s$ is a resonance on closed 2-forms with $\Re s=1/2$. This proves $\Lambda_2=\Lambda_{\operatorname{tw}}\geq1/2$ for the geodesic flow generated by $X$. Using Lemma \ref{lemma:viscous}, we conclude $1/2\leq \gamma_0$ and so $X$ is a kinematic fast dynamo.
\end{proof}

The effect of orientation can be clearly seen in this case. The 1-form $\alpha_0$ on the cover satisfies $-\mathcal L_{\tilde X}\alpha_0=\alpha_0$ by \eqref{eq:horocyclealgebra}. Its growth exponent is therefore 1, which coincides with $h_{\operatorname{top}}(X)$ and hence with the maximal value allowed by the bound in \cite{humbert_critical_2025}. However, its odd parity prevents it from descending to $M$. Instead, we have to multiply $\alpha_0$ by the odd scalar resonant state $a_\phi$ to get an even 1-form that descends to $M$. Its resonance is
\[
    s=\frac{1}{2}+i\sqrt{\nu-\frac{1}{4}}.
\]
The growth penalty for this resonant state is therefore $h_{\operatorname{top}}(X)-\Re s=1/2$.

\section{Proof of Corollary \ref{cor:orientable}}\label{section:upperbound}

This section is divided into two parts. The first is devoted to proving the following upper bound:

\begin{proposition}\label{prop:uppergrowth}
    Let $X\in\mathcal A_\mu$. Its dynamo growth rate satisfies $\gamma_0\leq h_{\operatorname{top}}(X)$.
\end{proposition}

The argument combines ideas from ergodic theory with geometric estimates and proceeds in four steps, one per subsection. In the second part, which occupies the fifth subsection, we prove Corollary \ref{cor:orientable} itself. To this end, we show that $\Lambda_{\operatorname{tw}}$ coincides with the topological entropy when all closed orbits are untwisted, i.e. when $E_u$ is orientable. Theorem \ref{thm:main} then gives the matching lower bound, completing the proof.

\subsection{A pressure bound for the scalar induction operator}\label{sub:pressurebound} Let $W:M\rightarrow \mathbb R$ be a smooth function. For each $\varepsilon>0$, consider the \textit{weighted scalar induction operator}
\begin{equation}\label{eq:scalarinductionoperator}
    A_\varepsilon(W):=-X + \varepsilon\Delta + W.
\end{equation}
Let $\Lambda_\varepsilon(W)$ denote the principal eigenvalue of $A_\varepsilon(W)$. Define
\[
    \Lambda_{\operatorname{sup}}(W):=\limsup_{\varepsilon\to 0^+} \Lambda_\varepsilon(W).
\]
The \textit{unstable} or \textit{geometric potential} $J_u:M\rightarrow\mathbb R$ for the flow generated by $X$ is
\begin{equation}\label{eq:unstablepotential}
    J_u(x):=-\frac{d}{dt}\bigg|_{t=0}\log\big\|D_x\varphi_t|_{E_u(x)}\big\|_g.
\end{equation}
This is a Hölder-continuous function, cf. \cite[Remark 7.4.2]{fisher_hyperbolic_2019}. Let $P$ denote topological pressure, see \cite[Section 20.2]{katok_introduction_1995}. In this subsection we wish to establish an upper bound for $\Lambda_{\operatorname{sup}}(W)$ in terms of $W$ and the stretching provided by the flow $X$. More precisely, we prove the following inequality:
\begin{equation}\label{eq:upperdiffusive}
    \Lambda_{\operatorname{sup}}(W)\leq P(W+J_u).
\end{equation}
Standard elliptic theory shows that, for $\varepsilon>0$, the principal eigenvalue $\Lambda_\varepsilon(W)$ is real and admits a strictly positive eigenfunction
\[
    \phi_\varepsilon:M\rightarrow \mathbb R.
\]
Elliptic regularity gives $\phi_\varepsilon\in C^\infty(M)$. A simple computation shows
\begin{equation}\label{eq:compactnesseigenvalue}
    \min_{x\in M} W(x)\leq \Lambda_\varepsilon(W)\leq \max_{x\in M}W(x).
\end{equation}
Indeed, choose points $x_-,x_+\in M$ where $\phi_\varepsilon$ attains its minimum and maximum, respectively. At these two points, we have $X\phi_\varepsilon(x_\pm)=0$ while
\[
    \Delta \phi_\varepsilon(x_-)\geq 0\quad\text{and}\quad \Delta\phi_\varepsilon(x_+)\leq 0.
\]
The eigenvalue equation at $x_-$ and $x_+$ gives
\begin{equation}\label{eq:auxeigenvalueW1}
    \Lambda_\varepsilon(W) \phi_\varepsilon(x_-) = \varepsilon\Delta\phi_\varepsilon(x_-)+W(x_-)\phi_\varepsilon(x_-)\geq W(x_-)\phi_\varepsilon(x_-)
\end{equation}
and
\begin{equation}\label{eq:auxeigenvalueW2}
    \Lambda_\varepsilon(W) \phi_\varepsilon(x_+) = \varepsilon\Delta\phi_\varepsilon(x_+)+W(x_+)\phi_\varepsilon(x_+)\leq W(x_+)\phi_\varepsilon(x_+).
\end{equation}
Dividing by $\phi_\varepsilon(x_\pm)>0$ yields \eqref{eq:compactnesseigenvalue}. Thus, all principal eigenvalues $\Lambda_\varepsilon(W)$ for $\varepsilon>0$ belong to a compact interval and hence there exists a sequence of diffusivities $\{\varepsilon_j:j\in\mathbb N\}$ with $\varepsilon_j\rightarrow 0$ such that
\[
    \Lambda_{\varepsilon_j}(W)\rightarrow \Lambda_{\operatorname{sup}}(W)\quad\text{as}\quad j\rightarrow\infty.
\]
Consequently, Dyatlov and Zworski's stochastic stability result in \cite{dyatlov_stochastic_2015} implies that $\Lambda_{\operatorname{sup}}(W)$ is a resonance for the scalar operator $-X+W$. Their proof is stated for the unweighted case, but it still goes through after adding $W$ since this is just a zeroth-order additional term.

Now, there are two possible cases we must distinguish. First, assume that the unstable bundle $E_u$ is orientable. Since $TM$ and $\mathbb RX$ are oriented, the invariant splitting in \eqref{eq:invariantbundles} shows that $E_s$ is orientable too. In this case, since $X$ is Anosov and volume-preserving --hence transitive--, Humbert's upper bound in \cite[Lemma 3.4]{humbert_critical_2025} gives \eqref{eq:upperdiffusive} directly. Second, suppose that $E_u$ is non-orientable. In this case, we pass to the orientation double cover
\[
    \tilde M:=\{(x,\mathfrak o_x):x\in M,\,\mathfrak o_x\text{ is an orientation of}\,E_u(x)\}.
\]
The projection is written $\pi:\tilde M\rightarrow M$. This gives a smooth, connected manifold. Equip it with the pullback metric $\tilde g:= \pi^\ast g$. The lift
\[
    \tilde X:\tilde M\rightarrow T\tilde M: \tilde x\mapsto (D_{\tilde x}\pi)^{-1}X(\pi(\tilde x))
\]
is an Anosov vector field on $\tilde M$. Indeed, it can be checked that the invariant splitting in \eqref{eq:invariantbundles} lifts to $\tilde M$ with the same expansion and contraction rates. The unstable direction at $\tilde x\in \tilde M$ is
\begin{equation}\label{eq:liftunstablebundle}
    \tilde E_u(\tilde x)=(D_{\tilde x}\pi)^{-1} E_u(\pi(\tilde x)).
\end{equation}
The stable direction is given by an analogous expression. Let us see how the principal eigenfunction $\phi_\varepsilon$ lifts to $\tilde M$. Since $\pi$ is a local isometry, the scalar Laplacian commutes with pullback by $\pi$, and hence
\begin{equation}\label{eq:liftresonance}
    (-\tilde X+\varepsilon\tilde\Delta+W\circ\pi)(\phi_\varepsilon\circ\pi)=\Lambda_\varepsilon(W)(\phi_\varepsilon\circ\pi).
\end{equation}
The function $\phi_\varepsilon\circ\pi$ is strictly positive, so $\Lambda_\varepsilon(W)$ is also the principal eigenvalue on $\tilde M$. We now give an auxiliary lemma.

\begin{lemma}\label{lemma:pressurelift}
    Let $\tilde P$ denote topological pressure with respect to $\tilde X$. If $V:M\rightarrow \mathbb R$ is a continuous function, then $P(V)=\tilde P(V\circ \pi)$.
\end{lemma}

The proof is in Appendix \ref{sub:lemmapressure}. The lifted unstable bundle is orientable by construction, and the lifted stable bundle is orientable by the same argument as on $M$. The field $\tilde X$ is Anosov and preserves the lift of $\mu$ to the cover $\tilde M$, so it is transitive. Therefore, the orientable case applies on the cover. With the metric $\tilde g$, the unstable potential for $\tilde X$ is just the lift $J_u\circ \pi:\tilde M\rightarrow\mathbb R$ and thus
\[
    \Lambda_{\operatorname{sup}}(W)\leq\tilde P((W+J_u)\circ\pi).
\]
Lemma \ref{lemma:pressurelift} then yields Equation \eqref{eq:upperdiffusive}.

\subsection{An adapted metric for the unstable expansion}\label{sub:adaptedmetricsetup}

The objective of this subsection is to rigorously obtain a smooth potential $V:M\rightarrow \mathbb R$ that encapsulates the flow's stretching and that we can insert into Equation \eqref{eq:upperdiffusive}. This is achieved by first constructing an appropriate metric
\[
    q_0:TM\otimes TM\rightarrow\mathbb R.
\]
For each $x\in M$, recall from \eqref{eq:invariantbundles} that every tangent vector $v\in T_x M$ can be decomposed as a unique sum
\begin{equation}\label{eq:invariantsplitting}
    v= cX(x)+v_s + v_u\quad \text{with}\quad  c\in \mathbb R,\, v_s\in E_s(x),\, v_u\in E_u(x).
\end{equation}
We build $q_0$ by declaring the three bundles $\mathbb RX$, $E_s$ and $E_u$ mutually orthogonal and then specifying how $q_0$ acts on each. For the direction along the flow, we pick the normalization
\begin{equation}\label{eq:normalizedflowdirection}
    q_0(X,X)\equiv 1.
\end{equation}
For the stable and unstable directions, i.e. for $v\in E_u(x)$ or $v\in E_s(x)$, choose a fixed time $T>0$ and set
\[
    q_0(v,v):=\int_0^T|D\varphi_tv|_g^2 dt.
\]
This gives a Hölder-continuous metric that is differentiable along the flow. All in all, we can write
\[
    (q_0)_x(v,v)=c^2+ \int_0^T\big(| D_x\varphi_t(v_s)|_g^2+| D_x\varphi_t(v_u)|_g^2\big)dt.
\]

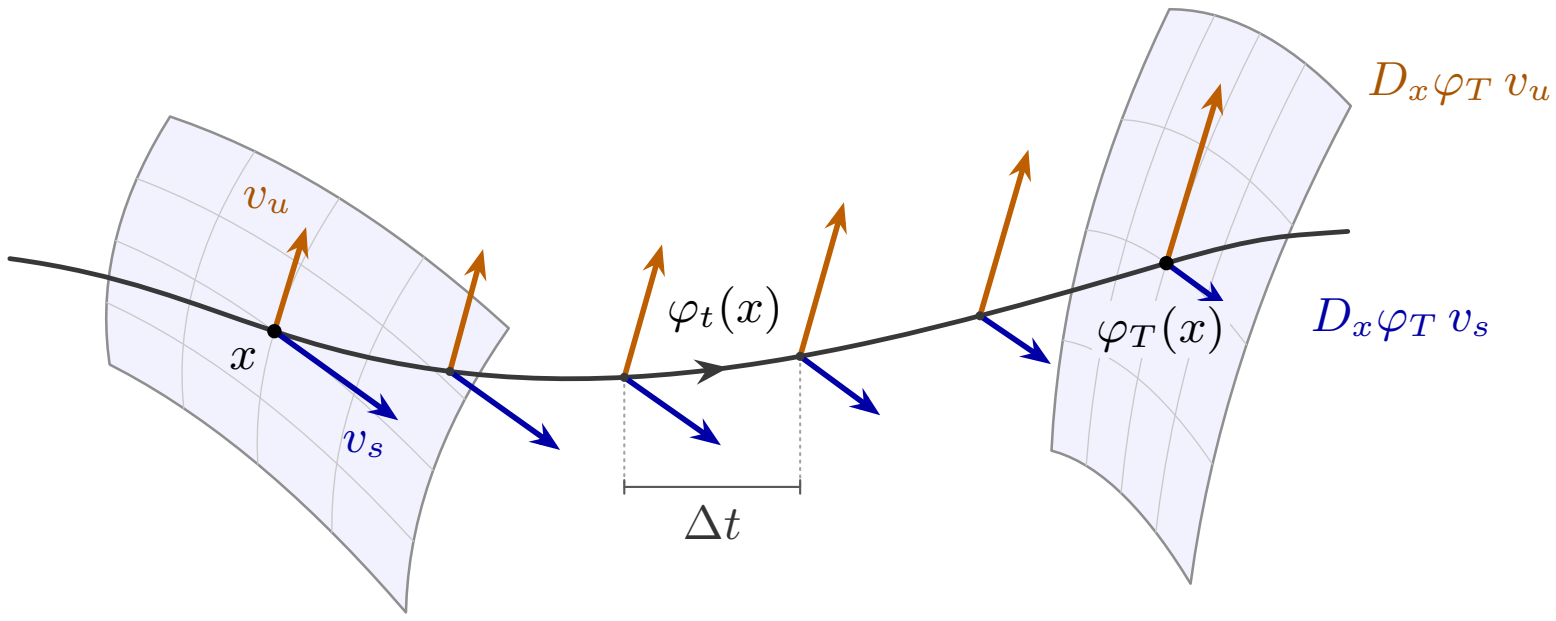
\begin{figure}[htbp]
    \centering
    \begin{tikzpicture}[
        x=1cm, y=1cm, font=\small, line cap=round, line join=round,
        orbit/.style={draw=black!78,line width=.9pt},
        flow arrow/.style={postaction={decorate},decoration={
            markings,mark=at position .505 with {\arrow{Stealth[length=2.2mm]}}}},
        stable/.style={draw=blue!65!black,text=blue!65!black,
            line width=1.05pt,-{Stealth[length=2.0mm,width=1.5mm]}},
        unstable/.style={draw=orange!74!black,text=orange!66!black,
            line width=1.05pt,-{Stealth[length=2.0mm,width=1.5mm]}},
        mesh/.style={draw=black!21,line width=.25pt},
        section edge/.style={draw=black!44,line width=.48pt},
        every node/.style={inner sep=2pt}
    ]
        % A schematic local transverse disk, parametrized by (s,u).
        % At its centre the two parameter directions are the stable and unstable lines.
        \def\diskx#1#2{\sx*(#1)+\ux*(#2)+.16*(#2)^2+.07*(#1)*(#2)}
        \def\disky#1#2{\sy*(#1)+\uy*(#2)-.16*(#1)^2+.06*(#1)*(#2)}
        \def\disk{
            \path[fill=blue!5,section edge]
                plot[domain=-1:1,variable=\t,samples=17] ({\diskx{\t}{-1}},{\disky{\t}{-1}})
                -- plot[domain=-1:1,variable=\t,samples=17] ({\diskx{1}{\t}},{\disky{1}{\t}})
                -- plot[domain=1:-1,variable=\t,samples=17] ({\diskx{\t}{1}},{\disky{\t}{1}})
                -- plot[domain=1:-1,variable=\t,samples=17] ({\diskx{-1}{\t}},{\disky{-1}{\t}})
                -- cycle;
            \foreach \k in {-.5,0,.5}{
                \draw[mesh] plot[domain=-1:1,variable=\t,samples=15] ({\diskx{\k}{\t}},{\disky{\k}{\t}});
                \draw[mesh] plot[domain=-1:1,variable=\t,samples=15] ({\diskx{\t}{\k}},{\disky{\t}{\k}});
            }
        }
        \coordinate (start) at (0,0);
        \coordinate (end) at (5.9,.45);

        % The transverse patch and its transported image.
        \begin{scope}[shift={(start)}]
            \def\sx{1.05}\def\sy{-.76}\def\ux{.27}\def\uy{.88}
            \disk
        \end{scope}
        \begin{scope}[shift={(end)}]
            \def\sx{.53}\def\sy{-.38}\def\ux{.46}\def\uy{1.52}
            \disk
        \end{scope}

        % The single orbit, sampled at the endpoints of five time intervals.
        \draw[orbit] (-1.75,.48) .. controls +(.75,-.10) and +(-.55,.18) .. (start);
        \draw[orbit,flow arrow] (start) .. controls +(1.95,-.66) and +(-2.10,-.62) .. (end)
            coordinate[pos=.2] (s1) coordinate[pos=.4] (s2)
            coordinate[pos=.6] (s3) coordinate[pos=.8] (s4)
            node[pos=.515,above=4pt] {$\varphi_t(x)$};
        \draw[orbit] (end) .. controls +(.65,.19) and +(-.40,-.03) .. (7.10,.66);

        % Project one time interval below the orbit. Its duration weights each squared length.
        \coordinate (level) at (0,-1.03);
        \draw[black!36,densely dotted,thin] (s2) -- (s2 |- level);
        \draw[black!36,densely dotted,thin] (s3) -- (s3 |- level);
        \draw[black!65,thin] (s2 |- level) -- (s3 |- level)
            node[midway,below=1.5pt,text=black!80] {$\Delta t$};
        \foreach \sample in {s2,s3}
            \draw[black!65,thin] (\sample |- level) ++(0,-.045) -- ++(0,.09);

        % Each intermediate pair is based at the same point on the black orbit.
        % Lengths and directions are schematic.
        \foreach \sample/\su/\sv/\uu/\uv in {
            s1/.73/-.52/.22/.81,
            s2/.64/-.45/.25/.88,
            s3/.53/-.39/.29/1.02,
            s4/.47/-.32/.32/1.10}{
            \draw[stable] (\sample) -- ++(\su,\sv);
            \draw[unstable] (\sample) -- ++(\uu,\uv);
            \fill[black!78] (\sample) circle[radius=.85pt];
        }

        % Tangent vectors at t=0 and their images at t=T.
        \draw[stable] (start) -- ++(.82,-.59) node[below left,inner sep=1.5pt] {$v_s$};
        \draw[unstable] (start) -- ++(.21,.69) node[above left] {$v_u$};
        \draw[stable] (end) -- ++(.41,-.30) node[anchor=west,xshift=13pt,yshift=-2pt] {$D_x\varphi_T\,v_s$};
        \draw[unstable] (end) -- ++(.36,1.19) node[right=25pt] {$D_x\varphi_T\,v_u$};
        \fill (start) circle[radius=1.35pt] node[below left=1pt] {$x$};
        \fill (end) circle[radius=1.35pt] node[anchor=north,xshift=-1pt,yshift=-7pt,fill=blue!5,inner sep=.8pt] {$\varphi_T(x)$};

    \end{tikzpicture}
    \caption{Construction of the adapted metric. A transverse coordinate patch through $x$ and its image at time $T$ are shown along the same orbit.}
\end{figure}

Since the three bundles from \eqref{eq:invariantbundles} are orthogonal with respect to $q_0$ and invariant under the flow, the mixed components of $\mathcal L_Xq_0$ are zero. The component of this derivative along the flow direction vanishes too. Now, choose a vector $v\in E_u(x)$. The metric's pullback along this bundle is
\[
    (\varphi_t^\ast q_0)_x(v,v) =\int_t^{T+t}|D\varphi_rv|_g^2 dr.
\]
Differentiating with respect to $t$ at $t=0$ gives
\begin{equation}\label{eq:liederivativebundlemetric}
    (\mathcal L_Xq_0)(v,v)  =\left.\frac{d}{dt}\right|_{t=0} (\varphi_t^\ast q_0)(v,v) =|D\varphi_Tv|_g^2-|v|_g^2.
\end{equation}
The same expression holds for $v\in E_s(x)$. In particular, the Lie derivative $\mathcal L_X q_0$ is continuous. Assume $T$ is sufficiently large that this derivative is positive for all non-zero vectors in $E_u$ and negative for all those in $E_s$. This is possible because $X$ is Anosov. For each $x\in M$, pick $v\in E_u(x)\setminus\{0\}$ and define
\begin{equation}\label{eq:afunctionexpression}
    a:M\rightarrow \mathbb R,\quad a(x):=\frac{(\mathcal L_Xq_0)_x(v,v)}{2(q_0)_x(v,v)}.
\end{equation}
The choice of $v$ is arbitrary since $E_u$ is a line bundle and any rescaling multiplies both the numerator and denominator by the same factor, which then cancels. Therefore, the function $a$ is well-defined and continuous. Compactness of $M$ shows it is bounded below by a positive constant. Since the mixed components of $\mathcal L_Xq_0$ vanish and its stable contribution is non-positive, the decomposition in \eqref{eq:invariantsplitting} gives, for every $v\in T_xM$,
\[
    (\mathcal L_Xq_0)_x(v,v)\leq 2a(x)(q_0)_x(v_u,v_u)\leq 2a(x)(q_0)_x(v,v).
\]
Equality holds for $v\in E_u(x)\setminus\{0\}$, and hence
\begin{equation}\label{eq:ameasuresmaximal}
    \max_{v\in T_xM\setminus\{0\}}\frac{(\mathcal L_Xq_0)_x(v,v)}{2(q_0)_x(v,v)}=a(x).
\end{equation}
That is, we construct $a$ so it gives the maximal instantaneous expansion rate of $X$ over all tangent directions for the metric $q_0$. The explanation of how it relates to the unstable potential $J_u$ is left for later, in Subsection \ref{sub:closingupperbound}. Now, the metric $q_0$ need not be smooth, so we next approximate it while retaining control of its Lie derivative.

\begin{lemma}\label{lemma:potentialV}
    For each $\delta>0$, there exist a smooth positive bundle metric $q:TM\otimes TM\rightarrow\mathbb R$ and a strictly positive function $V\in C^\infty(M)$ such that
    \begin{equation}\label{eq:auxiliaryboundV}
        a_q(x):=\max_{v\in T_xM\setminus\{0\}} \frac{(\mathcal L_Xq)_x(v,v)}{2q_x(v,v)} \leq V(x)\leq a(x)+\delta\quad \text{for all}\; x\in M.
    \end{equation}
\end{lemma}

The proof is in Appendix \ref{sub:lemmaV}. Since induction eigenfields may be complex-valued, in the next subsection $TM$ denotes the complexified tangent bundle and we extend $q$ and $g$ to Hermitian metrics.

\subsection{Geometric bounds on the induction spectrum}\label{sub:ricciestimates} Take $q$ and $V$ as in Lemma \ref{lemma:potentialV}, and fix $1<p<2$. Let us see that there exists a constant $C=C(q,p)>0$ such that, for all $\varepsilon>0$, every eigenvalue $\lambda\in\mathbb C$ of the induction operator $L_\varepsilon$ satisfies
\begin{equation}\label{eq:powernormcomparison}
    p\Re\lambda\leq \Lambda_\varepsilon(pV)+\varepsilon C.
\end{equation}
We first establish some preliminary estimates and then use them to bound the spectrum of the induction operator.

To start with, consider a vector field $B\in C^\infty(M;TM)$. We want to show that $L_\varepsilon$ can be rewritten, in geometric terms, as
\begin{equation}\label{eq:KFDricci}
    L_\varepsilon B = -\nabla_X B + \nabla_B X + \varepsilon\operatorname{tr}(\nabla^2 B)-\varepsilon\operatorname{Ric}^\sharp B.
\end{equation}
Here, we denote by $\nabla$ the Levi-Civita connection for $g$ and $\nabla_X B$ is the covariant derivative of $B$ along $X$. All traces are taken with respect to $g$. This connection is torsion-free, hence
\[
    [X,B]=\nabla_X B - \nabla_B X.
\]
The Hodge Laplacian on vector fields and the one on 2-forms are intertwined via the contraction $B\mapsto \iota_B \mu$, see \eqref{eq:intertwiningdiffusion}. This, in turn, corresponds to the metric identification in \eqref{eq:contractionwithmetric} since $\mu$ satisfies \eqref{eq:volumeform}. The Weitzenböck identity, applied to the 1-form $B^\flat$ and then converted back to vector fields using $\sharp$, gives
\[
    \Delta B=\operatorname{tr}(\nabla^2B)-\operatorname{Ric}^\sharp B.
\]
Equation \eqref{eq:KFDricci} follows. Now, consider the function
\[
    Q:TM\rightarrow\mathbb R:(x,v)\mapsto  q_x(v,v).
\]
We recall that $q_x$ is the metric in Lemma \ref{lemma:potentialV} taken at the point $x\in M$. Define
\begin{equation}\label{eq:auxfexpression}
    F:TM\rightarrow\mathbb R:(x,v)\mapsto \big(Q(x,v)\big)^{p/2}.
\end{equation}
Let us study the derivatives of $F$ away from the zero section. For $v,\xi\in T_x M$ with $v\neq 0$, the derivative of $F$ in the vector variable is the real directional derivative
\[
    D_v F(x,v)(\xi):=\frac{d}{dt}\bigg|_{t=0} F(x,v+t\xi)\quad\text{with}\; t\in\mathbb R.
\]
A computation then shows
\begin{equation}\label{eq:powerhessianaux1}
    D_v F(x,v)(\xi)= p \big(Q(x,v)\big)^{\frac{p}{2}-1}\Re\big(q_x(v,\xi)\big).
\end{equation}
The second derivative of $F$ in the vector variable $v$ is
\[
    D_{vv} F(x,v)(\xi,\xi)=p\big(Q(x,v)\big)^{\frac{p}{2}-1} q_x(\xi,\xi) + p(p-2) \big(Q(x,v)\big)^{\frac{p}{2}-2}\big(\Re q_x(v,\xi)\big)^2.
\]
The factor $p(p-2)$ in the second term is negative. Using the Cauchy--Schwarz inequality, we obtain
\begin{equation}\label{eq:powernormhessian}
     D_{vv} F(x,v)(\xi,\xi) \geq p(p-1) \big(Q(x,v)\big)^{\frac{p}{2}-1}q_x(\xi,\xi).
\end{equation}
Second, consider the derivatives of $F$ with respect to the base variable $x$. More precisely, let $D_x F(x,v)(w)$ be the derivative of $F$ along a curve starting from $x\in M$ and with real initial tangent $w\in T_x M$, obtained while $v$ is parallel transported using $\nabla$. A computation similar to that giving \eqref{eq:powerhessianaux1} shows
\begin{equation}\label{eq:powerhessianaux2}
    D_x F(x,v)(w)=\frac{p}{2} \big(Q(x,v)\big)^{\frac{p}{2}-1}(\nabla_w q)_x (v,v).
\end{equation}
In the estimates below, the implicit constants may depend on $q$ and $p$ and are independent of $\varepsilon$ and the eigenfield. Since $M$ is compact, the first two covariant derivatives of $q$ are bounded, and the two metrics $q$ and $g$ are uniformly equivalent. Consequently, the trace of the second covariant derivative of $F$ in the base variable $x$ satisfies
\begin{equation}\label{eq:powernormbundles}
    |\operatorname{tr} (D_{xx} F(x,v))|\lesssim \big(Q(x,v)\big)^{\frac{p}{2}-1}|v|^2_g + \big(Q(x,v)\big)^{\frac{p}{2}-2}|v|^4_g
    \lesssim \big(Q(x,v)\big)^{\frac{p}{2}}.
\end{equation}
Assume that the direction vector $w$ is normalized, i.e. $|w|_g=1$. The same type of calculation yields
\begin{equation}\label{eq:powernormmixed}
    \begin{aligned}
        |D_{xv}F(x,v)(w,\xi)|&\lesssim \big(\big(Q(x,v)\big)^{\frac{p}{2}-1}|v|_g+\big(Q(x,v)\big)^{\frac{p}{2}-2}|v|_g^3\big)|\xi|_g\\
        &\lesssim \big(Q(x,v)\big)^{\frac{p}{2}-1/2}|\xi|_g.
    \end{aligned}
\end{equation}
The last inequality uses $|v|^2_g\lesssim Q$. This completes the round of preliminary estimates.

Now, let $B$ be a non-zero smooth eigenfield of $L_\varepsilon$ with eigenvalue $\lambda\in\mathbb C$. We connect the previous bounds with the induction equation by setting
\[
    b(x):=F(x,B(x))=|B(x)|_q^p.
\]
In what follows, we work on the open set where $B(x)\neq 0$, so $b$ is smooth. All derivatives of $Q$ and $F$ are now evaluated at $(x,B(x))$. Let $\{e_1,e_2,e_3\}$ be a local real $g$-orthonormal frame. Since $D_vF(\lambda B)=p(\Re\lambda)b$, applying the chain rule and using Equation \eqref{eq:KFDricci} gives
\begin{equation}\label{eq:inductionchainrule}
    \begin{aligned}
        (p\Re\lambda+X-\varepsilon\Delta)b
        &=D_x F(X) + D_v F(\nabla_B X)-\varepsilon D_v F (\operatorname{Ric}^{\sharp}B)-\varepsilon\operatorname{tr}(D_{xx}F)\\
        &\quad-2\varepsilon\sum_i D_{xv} F(e_i,\nabla_{e_i}B) -\varepsilon\sum_i D_{vv}F (\nabla_{e_i}B,\nabla_{e_i}B).
    \end{aligned}
\end{equation}
The proof now consists in bounding all these terms. Expanding the first two with Equations \eqref{eq:powerhessianaux1} and \eqref{eq:powerhessianaux2} gives
\[
    \begin{aligned}
        D_x F(X) + D_v F(\nabla_B X) &=\frac{p}{2} Q^{p/2-1} (\nabla_Xq)(B,B) +p Q^{p/2-1} \Re\big(q(B,\nabla_BX)\big)\\
        &=\frac{p}{2} Q^{p/2-1}  \big((\nabla_Xq)(B,B)+2\Re q(\nabla_BX,B)\big)\\
        &=\frac{p}{2} Q^{p/2-1} (\mathcal L_Xq)(B,B).
    \end{aligned}
\]
The last line follows from the relation between the Lie and covariant derivatives, and the fact that $\nabla$ is torsion-free. Applying \eqref{eq:auxiliaryboundV} separately to the real and imaginary parts of $v$, we obtain
\[
    (\mathcal L_Xq)(v,v)\leq 2V q(v,v).
\]
Thus, we can bound
\[
    D_x F(X) + D_v F(\nabla_B X) \leq p V Q^{\frac{p}{2}-1} q(B,B)= p V b.
\]
Let us now consider the other terms in \eqref{eq:inductionchainrule} that are accompanied by the diffusivity parameter $\varepsilon$. For the Ricci curvature term, a quick check shows
\[
    |D_v F (\operatorname{Ric}^{\sharp}B)|\lesssim Q^{p/2-1} |B|_g^2 \lesssim b.
\]
The trace of the second covariant derivative of $F$ in the base variable is bounded in Equation \eqref{eq:powernormbundles} and gives the same type of estimate. To control the mixed derivatives, we first use the lower bound
\[
    \sum_i D_{vv}F (\nabla_{e_i}B,\nabla_{e_i}B)
    \geq C_1 Q^{p/2-1} |\nabla B|_g^2
\]
for some constant $C_1=C_1(q,p)>0$. This is a consequence of \eqref{eq:powernormhessian} and the uniform equivalence of $q$ and $g$. From this, Equation \eqref{eq:powernormmixed} and a short argument using Young's inequality give
\[
    2\Big|\sum_iD_{xv}F(e_i,\nabla_{e_i}B)\Big|\leq \frac{C_1}{2} Q^{p/2-1} |\nabla B|_g^2 +C_2 Q^{p/2}
\]
for some $C_2=C_2(q,p)>0$. Combining all these estimates, we finally get
\begin{equation}\label{eq:eigenfieldscalarinequality}
    p(\Re\lambda)b\leq A_\varepsilon(pV)b +\varepsilon Cb
\end{equation}
for some $C=C(q,p)>0$, wherever $B(x)\neq 0$. Let $\phi_\varepsilon>0$ be the principal eigenfunction of $A_\varepsilon(pV)$ and let $c$ be the maximum of $b/\phi_\varepsilon$ on $M$. Since $B$ is a non-zero eigenfield, it follows that $c>0$. At a point $x_0$ where this maximum is attained, we have $B(x_0)\neq 0$, so we may apply \eqref{eq:eigenfieldscalarinequality} there. The function $b-c\phi_\varepsilon$ attains its maximum value zero at $x_0$. Its first derivatives vanish there and its Laplacian is non-positive, so
\[
    A_\varepsilon(pV)(b-c\phi_\varepsilon)(x_0)\leq 0.
\]
It follows that
\[
    A_\varepsilon(pV)b(x_0)\leq c\Lambda_\varepsilon(pV)\phi_\varepsilon(x_0)=\Lambda_\varepsilon(pV)b(x_0).
\]
Substituting into \eqref{eq:eigenfieldscalarinequality} and dividing by $b(x_0)>0$ gives \eqref{eq:powernormcomparison}.

\subsection{Completion of the upper bound}\label{sub:closingupperbound} Define
\[
    s_2(\varepsilon):=\sup\{ \Re\lambda:\lambda\in\mathbb C\;\text{is an eigenvalue of}\; L_\varepsilon\;\text{on 2-forms}\}.
\]
By the equivalence established in Appendix \ref{section:appendixB}, Equations \eqref{eq:upperdiffusive} and \eqref{eq:powernormcomparison} then give
\[
    \limsup_{\varepsilon\to 0} s_2(\varepsilon)\leq \frac{1}{p}P(pV + J_u).
\]
For every $x\in M$, choose a non-zero vector $v\in E_u(x)$ and consider
\[
    r:M\rightarrow\mathbb R,\quad r(x)=\log\left(\frac{|v|_{q_0}}{|v|_g}\right).
\]
This is a well-defined, continuous function. Furthermore, it is differentiable along the flow. The reasoning is the same as that used when defining $a$ in Equation \eqref{eq:afunctionexpression}. Let us prove that it is related to the unstable potential through
\begin{equation}\label{eq:closingunstable}
    a+J_u=Xr.
\end{equation}
Let $v_t:= D_x \varphi_t (v)\in E_u(\varphi_t(x))$ denote the unstable vector transported by the flow. The function $r$ changes under this transport as
\[
    r(\varphi_t(x)) =\log|v_t|_{q_0}-\log|v_t|_g.
\]
By the definition of the Lie derivative and that of $a$, we then have
\begin{equation}\label{eq:auxvclosing1}
    \frac{d}{dt}\log|v_t|_{q_0}=\frac{(\mathcal L_Xq_0)_{\varphi_t(x)}(v_t,v_t)}{2(q_0)_{\varphi_t(x)}(v_t,v_t)}=a(\varphi_t(x)).
\end{equation}
Similarly, the definition of the unstable potential gives
\begin{equation}\label{eq:auxvclosing2}
    \frac{d}{dt}\log|v_t|_g=-J_u(\varphi_t(x)).
\end{equation}
Subtracting \eqref{eq:auxvclosing2} from \eqref{eq:auxvclosing1} and evaluating at $t=0$, we conclude \eqref{eq:closingunstable}. Combining this identity with the inequality in Lemma \ref{lemma:potentialV}, we have
\[
    pV + J_u\leq (p-1)a + Xr + p\delta.
\]
Let us now evaluate the topological pressure of both sides. The integral of $Xr$ vanishes for every flow-invariant probability measure, so
\[
    P(pV + J_u)\leq P((p-1)a )+p\delta\leq h_{\operatorname{top}}(X) +(p-1)\|a\|_{\infty}+p\delta.
\]
The second inequality follows from the monotonicity of pressure and the variational principle. Consequently:
\[
    \limsup_{\varepsilon\to 0} s_2(\varepsilon)\leq \delta + \frac{h_{\operatorname{top}}(X)+(p-1)\|a\|_{\infty}}{p}.
\]
This holds for every $\delta>0$ and $1<p<2$, while $a$ is fixed independently of both parameters. Taking first $\delta\rightarrow 0$ and then $p\rightarrow 1^+$, we conclude
\[
    \limsup_{\varepsilon\to 0} s_2(\varepsilon)\leq h_{\operatorname{top}}(X).
\]
Finally, for each fixed $\varepsilon>0$, the induction operator $L_\varepsilon$ has compact resolvent and generates an analytic semigroup on $L^2$. Its growth bound is therefore $s_2(\varepsilon)$, which bounds the growth rate of every divergence-free initial field, cf. \cite[Chapter IV, Corollary 3.12]{engel_heat_2000}. It follows that
\[
    \gamma_0\leq\limsup_{\varepsilon\to 0^+}s_2(\varepsilon)\leq h_{\operatorname{top}}(X).
\]
This completes the proof of Proposition \ref{prop:uppergrowth}.

\subsection{The orientable $\boldsymbol{E_u}$ case}\label{sub:orientable}

In this subsection we prove Corollary \ref{cor:orientable}. We start with the following lemma:

\begin{lemma}\label{lemma:orientabilityorbits}
    Let $X\in\mathcal A_\mu$. The unstable bundle $E_u$ of the field $X$ is orientable if and only if all the orbits $\gamma\in\mathcal P$ are untwisted.
\end{lemma}

The proof is in Appendix \ref{sub:prooforbits}. This means we can assume $\chi_\gamma=+1$ for all orbits $\gamma\in\mathcal P$ and $C_{\operatorname{tw}}$ coincides with the \textit{untwisted orbit sum} $C_{\operatorname{uw}}:\mathbb R\rightarrow\mathbb R$ given by
\begin{equation}
    C_{\operatorname{uw}}(t):=\sum_{\gamma\in\mathcal P,m\geq 1} T_\gamma \Psi(t-mT_\gamma).
\end{equation}
The proof of the corollary itself is divided into three parts. First, let $T_\ast>0$ be the infimum in \eqref{eq:periodsinfimum} and recall the orbit counting function $N(t)$ from \eqref{eq:orbitnumber}. The cutoff $\Psi$ satisfies $\Psi(t)\in[0,1]$ for all $t\in \mathbb R$. Therefore, after some regrouping, we can bound
\begin{equation}\label{eq:corlaorientable1}
    C_{\operatorname{uw}}(t)\leq tN(t).
\end{equation}
Second, choose any number $0<c<e^{-1}$ and take the periodic orbits $\gamma\in\mathcal P$ with $T_\gamma\leq t-1$. For these, the function $\Psi$ satisfies
\[
    \Psi(t-T_\gamma)=e^{-1/(t-T_\gamma)}\geq c.
\]
Therefore, we get
\begin{equation}\label{eq:corlaorientable2}
    C_{\operatorname{uw}}(t) \geq c \sum_{\gamma\in\mathcal P,T_\gamma\leq t-1}T_\gamma \geq c T_\ast N(t-1).
\end{equation}
Consequently, for sufficiently large $t>0$, Equations \eqref{eq:corlaorientable1} and \eqref{eq:corlaorientable2} give
\[
    c T_\ast N(t-1)\leq C_{\operatorname{uw}}(t)\leq tN(t).
\]
Third, observe that the two sides of this inequality have exponential growth rate equal to $h_{\operatorname{top}}(X)$. This basically follows from Bowen's formula \eqref{eq:entropylimit} and some rewriting, e.g. in the case of the right-hand side
\[
    \frac{1}{t}\log\big(tN(t)\big) =\frac{\log t}{t}+\frac{\log N(t)}{t}  \rightarrow h_{\operatorname{top}}(X)\quad\text{as}\; t\rightarrow\infty.
\]
We conclude that
\begin{equation}\label{eq:auxentropy}
    \lim_{t\to\infty}\frac{1}{t}\log\big(1+C_{\operatorname{uw}}(t)\big)=h_{\operatorname{top}}(X).
\end{equation}
Since the sum $C_{\operatorname{tw}}$ coincides with $C_{\operatorname{uw}}$ when $E_u$ is orientable, it follows that $\Lambda_{\operatorname{tw}} = h_{\operatorname{top}}(X)$ in this case. Together with Theorem \ref{thm:main} and Proposition \ref{prop:uppergrowth}, this proves Corollary \ref{cor:orientable}.

\section{Proof of the geometric statements in Theorem \ref{thm:unstablealignment}}\label{section:additionalgeometry}

The objective of this section is to prove the two statements appearing in Theorem \ref{thm:unstablealignment}. The first one is the $L^2$-alignment of the magnetic field with the unstable direction in the limit of vanishing diffusivity. The proof uses an adapted metric and a geometric argument to bound the contribution of diffusion to the energy in the stable and flow directions, similar to what we used in Section \ref{section:upperbound}. The second statement asserts that all positive-order Sobolev norms of the magnetic field blow up if $\Lambda_{\operatorname{tw}}(X)<h_{\operatorname{top}}(X)$. The proof combines the variational principle for pressure with an application of the measurable Liv\v{s}ic theorem to a cohomological equation satisfied by $\log|B(x)|_g$.

\subsection{Alignment with the unstable direction} With the same choices and conventions as in Subsection \ref{sub:adaptedmetricsetup}, choose some time $T>0$ and consider the non-negative quadratic form
\[
        q_\perp(v,v):=\int_0^T|D\varphi_t v_s|_g^2 dt+|c|^2.
\]
It can be checked that $q_\perp$ is continuous and differentiable along the flow. Its kernel is $E_u$, and it is strictly positive on the non-zero vectors of $E_s\oplus\mathbb RX$. Since the manifold $M$ is compact and both $q_\perp$ and $P_u$ are continuous, there exists a constant $c_0>0$ such that
\[
    q_\perp(v,v)\geq c_0|(\operatorname{Id}-P_u)v|_g^2 \quad\text{for every}\;v\in TM.
\]
Substituting an eigenmode $B_\varepsilon$ for $v$ and integrating both sides of this inequality over $M$ gives
\begin{equation}\label{eq:approxboundricci}
    \|(\operatorname{Id}-P_u)B_\varepsilon\|_{L^2(M)}^2\leq\frac1{c_0}\int_Mq_\perp(B_\varepsilon,B_\varepsilon) d\mu.
\end{equation}
Therefore, to prove the first part of Theorem \ref{thm:unstablealignment}, it suffices to show that the integral of $q_\perp$ on the right-hand side tends to zero as diffusivity vanishes. This is divided into three steps.

First, let us approximate $q_\perp$ by a family of smooth, positive bundle metrics. A computation similar to that of Equation \eqref{eq:liederivativebundlemetric} yields, for $T$ large enough,
\begin{equation}\label{eq:approxliemetric}
    (\mathcal L_Xq_\perp)(v,v)=|D\varphi_Tv_s|_g^2-|v_s|_g^2\leq0.
\end{equation}
The inequality is strict whenever $v_s\neq0$.  Both $q_\perp$ and $\mathcal L_Xq_\perp$ are continuous, so the construction in the proof of Lemma \ref{lemma:potentialV} is applicable. Fix a number $\delta>0$. There exists a smooth symmetric tensor
\[
    \widehat q_\delta:TM\otimes TM\rightarrow \mathbb R
\]
that, for a sufficiently small smoothing parameter $\tau$ as in Appendix \ref{sub:lemmaV}, satisfies
\begin{equation}\label{eq:approxtensorestimates}
    \|\widehat q_\delta-q_\perp\|_\infty\leq\delta\quad\text{and}\quad  \|\mathcal L_X\widehat q_\delta-\mathcal L_Xq_\perp\|_\infty\leq\delta.
\end{equation}
Here, for a symmetric tensor $a$, we use the uniform norm
\[
    \|a\|_\infty:=\sup_{x\in M}\sup_{|v|_g=1}|a_x(v,v)|.
\]
As before, when complex magnetic fields are involved, we pass from any metric or symmetric tensor to its Hermitian extension, keeping the notation unchanged. Now, consider
\[
    q_\delta:=\widehat q_\delta+2\delta g:TM\otimes TM\rightarrow \mathbb R.
\]
Since $q_\perp$ is non-negative, the estimates in \eqref{eq:approxtensorestimates} give
\begin{equation}\label{eq:auxricciapproxmetric}
    q_\delta\geq q_\perp+\delta g\geq\delta g\quad\text{and}\quad \|q_\delta-q_\perp\|_\infty\leq3\delta.
\end{equation}
The first inequality shows that $q_\delta$ is a positive bundle metric. The second one gives a bound on how it approximates $q_\perp$ in the uniform norm. Additionally, the estimate in Equation \eqref{eq:approxliemetric} yields
\[
    \begin{aligned}
        \mathcal L_Xq_\delta
        =\mathcal L_Xq_\perp+(\mathcal L_X\widehat q_\delta-\mathcal L_Xq_\perp)+2\delta\mathcal L_Xg\leq\delta g+2\delta g\|\mathcal L_Xg\|_\infty=C\delta g.
    \end{aligned}
\]
The constant $C:=1+2\|\mathcal L_Xg\|_\infty>0$ is independent of $\delta$. We thus retain control of both $q_\delta$ and its Lie derivative.

Second, recall from Subsection \ref{sub:ricciestimates} that the Hodge Laplacian on vector fields can be rewritten thanks to the Weitzenböck identity as
\[
    \Delta B=\operatorname{tr}_g\nabla^2B-\operatorname{Ric}^{\sharp}B.
\]
Fix any $\delta>0$. Let us show that there exists a constant $C_\delta>0$ such that
\begin{equation}\label{eq:ricciassist1}
        \Re\int_Mq_\delta(\Delta B,B) d\mu \leq C_\delta\|B\|_{L^2(M)}^2
\end{equation}
for every field $B\in C^\infty(M;TM)$. Choose a local $g$-orthonormal frame $\{e_1,e_2,e_3\}$ and recall that $\mu$ satisfies \eqref{eq:volumeform}. Since $M$ has no boundary, integration by parts gives
\[
    \begin{aligned}
        \int_M q_\delta( \Delta B,B) d\mu&=-\int_M\sum_j q_\delta(\nabla_{e_j}B,\nabla_{e_j}B) d\mu-\int_M\sum_j(\nabla_{e_j}q_\delta)(\nabla_{e_j}B,B) d\mu\\
            &\qquad-\int_Mq_\delta(\operatorname{Ric}^{\sharp}B,B) d\mu.
    \end{aligned}
\]
For the first of these three integrals, the estimate on the left-hand side of Equation \eqref{eq:auxricciapproxmetric} implies
\begin{equation}\label{eq:integralestimatericci1}
        \sum_jq_\delta(\nabla_{e_j}B,\nabla_{e_j}B)\geq\delta|\nabla B|_g^2.
\end{equation}
For the second integral, observe that $q_\delta$ is smooth and the manifold $M$ is compact. Therefore, the tensor version of the Cauchy--Schwarz inequality implies
\begin{equation}\label{eq:integralestimatericci2}
    \big|\sum_j(\nabla_{e_j}q_\delta)(\nabla_{e_j}B,B)\big| \leq A_\delta|\nabla B|_g|B|_g\quad\text{with}\;A_\delta:=\sup_M|\nabla q_\delta|_g.
\end{equation}
\noeqref{eq:integralestimatericci2}For the third term, we can write
\begin{equation}\label{eq:integralestimatericci3}
    |q_\delta(\operatorname{Ric}^{\sharp}B,B)| \leq K_\delta|B|_g^2\quad\text{with}\;K_\delta:=\|q_\delta\|_\infty\|\operatorname{Ric}^{\sharp}\|_\infty.
\end{equation}
Neither $A_\delta$ nor $K_\delta$ depends on the choice of $B$. Using Equations \eqref{eq:integralestimatericci1}--\eqref{eq:integralestimatericci3} and applying Cauchy--Schwarz to the mixed integral yields
\[
    \Re\int_Mq_\delta(\Delta B,B) d\mu \leq-\delta\|\nabla B\|_{L^2(M)}^2 +A_\delta\|\nabla B\|_{L^2(M)}\|B\|_{L^2(M)} +K_\delta\|B\|_{L^2(M)}^2.
\]
Applying Young's inequality to the second term on the right-hand side gives
\[
    A_\delta\|\nabla B\|_{L^2}\|B\|_{L^2} \leq\frac{\delta}{2}\|\nabla B\|_{L^2}^2 +\frac{A_\delta^2}{2\delta}\|B\|_{L^2}^2.
\]
Therefore, we get the combined bound
\[
    \Re\int_Mq_\delta(\Delta B,B) d\mu
        \leq-\frac{\delta}{2}\|\nabla B\|_{L^2}^2 +\left(\frac{A_\delta^2}{2\delta}+K_\delta\right)\|B\|_{L^2}^2
\]
and \eqref{eq:ricciassist1} follows automatically.

Third, recall that the eigenmodes $B_\varepsilon$ of the family $\mathcal B$ satisfy the eigenvalue equation
\begin{equation}\label{eq:eigenmodeseigenvalue}
    \lambda_\varepsilon B_\varepsilon=-[X,B_\varepsilon]+\varepsilon \Delta  B_\varepsilon.
\end{equation}
Pairing both sides of this equation with $B_\varepsilon$ through $q_\delta$ and taking twice the real part gives
\[
    2\Re\lambda_\varepsilon\,q_\delta(B_\varepsilon,B_\varepsilon) =-2\Re q_\delta([X,B_\varepsilon],B_\varepsilon) +2\varepsilon\Re q_\delta(\Delta B_\varepsilon,B_\varepsilon).
\]
The first term on the right-hand side can be rewritten using the product identity for the Lie derivative, which yields
\[
    2\Re\lambda_\varepsilon\,q_\delta(B_\varepsilon,B_\varepsilon) =(\mathcal L_Xq_\delta)(B_\varepsilon,B_\varepsilon) -X(q_\delta(B_\varepsilon,B_\varepsilon))+2\varepsilon\Re q_\delta(\Delta B_\varepsilon,B_\varepsilon).
\]
The integral of the second term vanishes because $X$ preserves $\mu$. Therefore:
\[
    2\Re\lambda_\varepsilon\int_Mq_\delta
        (B_\varepsilon,B_\varepsilon) d\mu =\int_M(\mathcal L_Xq_\delta)(B_\varepsilon,B_\varepsilon) d\mu +2\varepsilon\Re\int_Mq_\delta(\Delta B_\varepsilon,B_\varepsilon) d\mu.
\]
To bound the first integral on the right-hand side, recall the estimate $\mathcal L_Xq_\delta\leq C\delta g$ and that the fields $B_\varepsilon$ are normalized. For the second integral, we apply Equation \eqref{eq:ricciassist1} directly. After absorbing additional factors into $C_\delta$, we obtain
\[
    2\Re\lambda_\varepsilon\int_Mq_\delta
        (B_\varepsilon,B_\varepsilon) d\mu \leq C\delta +\varepsilon C_\delta.
\]
By Equation \eqref{eq:liminfeigenvalue}, we have $2\Re\lambda_\varepsilon\geq\sigma$ for all sufficiently small $\varepsilon>0$. For these diffusivities $\varepsilon$, we can write
\begin{equation}\label{eq:finalapproxboundricci}
    \int_Mq_\delta(B_\varepsilon,B_\varepsilon) d\mu \leq\frac{C\delta+\varepsilon C_\delta}{\sigma}.
\end{equation}
All in all, we deduce
\[
    \|(\operatorname{Id}-P_u)B_\varepsilon\|_{L^2(M)}^2 \leq\frac{1}{c_0}\int_Mq_\perp(B_\varepsilon,B_\varepsilon) d\mu\leq\frac{C\delta+\varepsilon C_\delta}{c_0\sigma}.
\]
The first inequality comes from Equation \eqref{eq:approxboundricci}. The second one uses \eqref{eq:auxricciapproxmetric} and \eqref{eq:finalapproxboundricci}. The constant $c_0>0$ is independent of $\delta$ and $\varepsilon$. First let $\varepsilon\rightarrow 0^+$ with $\delta$ fixed, and then let $\delta\rightarrow 0$. We thus obtain
\[
    \|(\operatorname{Id}-P_u)B_\varepsilon\|_{L^2(M)}\rightarrow0.
\]
Squaring this proves the second limit in the theorem's statement. The first one follows from the reverse triangle inequality and the normalization $\|B_\varepsilon\|_{L^2(M)}=1$.

\subsection{Formation of arbitrarily fine spatial structures} 

As in the second part of Theorem \ref{thm:unstablealignment}, assume that $\Lambda_{\operatorname{tw}}(X)< h_{\operatorname{top}}(X)$. To prove that all positive-order Sobolev norms of the magnetic fields in $\mathcal B$ diverge, it suffices to establish the weak limit
\begin{equation}\label{eq:weaklimit}
        B_\varepsilon\rightharpoonup 0\quad \text{in}\; L^2(M).
\end{equation}
A Rellich--Kondrachov argument then gives $\|B_\varepsilon\|_{H^s(M)}\rightarrow\infty$ for every $s>0$. We proceed by contradiction. If the magnetic fields $B_\varepsilon$ do not converge weakly to zero in $L^2(M)$, there exist a sequence of diffusivities $\{\varepsilon_j:j\in\mathbb N\}$ with $\varepsilon_j\rightarrow 0$ and a non-zero field $B\in L^2(M;TM)$ such that
\[
    B_{\varepsilon_j}\rightharpoonup B\quad\text{as}\quad j\rightarrow\infty.
\]
Let us denote by $\langle\,\cdot\,,\,\cdot\, \rangle$ the usual $L^2$ pairing, taken here to be linear in the second argument. By density, we can choose a smooth test vector field $\eta$ satisfying
\begin{equation}\label{eq:non-zerobracket}
        \langle\eta,B\rangle\neq0.
\end{equation}
Now, take the eigenvalue equation in \eqref{eq:eigenmodeseigenvalue} and test both sides against $\eta$. Since the Laplacian is self-adjoint in $L^2(M)$, this gives
\[
    \lambda_{\varepsilon_j} \langle\eta,B_{\varepsilon_j}\rangle = \langle-\mathcal L_X ^\ast \eta + \varepsilon_j \Delta \eta,B_{\varepsilon_j}\rangle.
\]
By weak convergence, the pairing $\langle\eta,B_{\varepsilon_j}\rangle$ on the left-hand side converges to $\langle\eta,B\rangle$, which is non-zero by \eqref{eq:non-zerobracket}. On the right-hand side, the diffusive term tends to zero and the remaining term converges to $\langle-\mathcal L_X^\ast\eta,B\rangle$. Dividing by $\langle\eta,B_{\varepsilon_j}\rangle$, we obtain
\[
        \lambda_{\varepsilon_j}\rightarrow \lambda \quad\text{as}\quad j\rightarrow\infty
\]
for some $\lambda\in\mathbb C$. Passing to the limit of vanishing diffusivity therefore yields
\[
        \lambda \langle\eta,B\rangle = \langle-\mathcal L_X ^\ast \eta,B\rangle\quad\text{for all}\; \eta\in C^\infty(M;TM).
\]
In other words,
\[
    -\mathcal L_XB=\lambda B
\]
in the sense of distributions. Equivalently, the field $B$ satisfies
\begin{equation}\label{eq:weaklimittransport}
    D_x\varphi_tB(x)=e^{\lambda t}B(\varphi_t(x))
\end{equation}
for each fixed $t>0$, outside a possibly time-dependent set of measure zero. Choose a measurable representative of $B$ and define
\[
    Z:=\{x\in M:B(x)=0\}.
\]
Since $D_x\varphi_t$ is invertible, Equation \eqref{eq:weaklimittransport} gives
\[
    B(x)=0\quad\Longleftrightarrow\quad B(\varphi_t(x))=0
\]
for each fixed $t>0$ and almost every $x\in M$. Thus, the set $Z$ is invariant under the flow modulo sets of measure zero. By ergodicity and since $B\neq0$ in $L^2(M)$, we have $\mu(Z)=0$. We can therefore define the function
\[
    r:M\rightarrow\mathbb R:x\mapsto
        \begin{cases}
            \log|B(x)|_g&\text{for}\;x\in M\setminus Z,\\
            0 & \text{for}\;x\in Z,
        \end{cases}
\]
and it is measurable. The previous subsection gives the strong limit
\[
    (\operatorname{Id}-P_u)B_{\varepsilon_j}\to0\quad\text{in}\; L^2(M).
\]
The unstable projector $P_u$ is a bounded linear operator on $L^2$. Therefore, passing to the weak limit as $j\rightarrow\infty$ shows that $B(x)\in E_u(x)$ for almost every $x\in M$. Recall the definition in Equation \eqref{eq:unstablepotential} of the unstable potential. It follows, after integrating, that 
\[
    |D_x\varphi_tB(x)|_g =\exp\left(-\int_0^t J_u(\varphi_s(x)) ds\right)|B(x)|_g.
\]
Combining this with \eqref{eq:weaklimittransport} and taking logarithms gives, outside of a time-varying set of measure zero, the following equality:
\begin{equation}\label{eq:weaklimitcoboundary}
    r(\varphi_t(x))-r(x) = \int_0^t\left(-J_u(\varphi_s(x))-\Re\lambda\right) ds.
\end{equation}
This is a cohomological equation with transfer function $r$. The flow generated by $X$ is transitive and the integrand on the right-hand side here is Hölder continuous, so the measurable Liv\v{s}ic theorem --see \cite[Theorem 9]{livsic_cohomology_1972} for the historical version-- gives a continuous representative
\[
    R:M\rightarrow \mathbb R
\]
agreeing with $r$ a.e. By continuity and since $\mu$ has full support, Equation \eqref{eq:weaklimitcoboundary} holds with $R$ in place of $r$ for every $t>0$ and every $x\in M$. Let $\nu$ be any flow-invariant probability measure. Since $M$ is compact, the function $R$ is integrable against $\nu$ and this measure's invariance gives
\[
    \int_M(R\circ\varphi_t-R) d\nu=0.
\]
Now, substitute \eqref{eq:weaklimitcoboundary} in the integral. Boundedness on the finite-measure space $[0,t]\times M$ justifies the use of Fubini's theorem and
\[
    \int_0^t\left(-\int_MJ_u\circ\varphi_s d\nu-\Re\lambda\right)ds=0.
\]
Using the invariance of $\nu$ once more gives
\[
    \int_M J_ud\nu = -\Re\lambda.
\]
A short computation with the variational principle for pressure, cf. \cite[Theorem 4.3.8]{fisher_hyperbolic_2019}, consequently yields
\[
    P(J_u)=h_{\operatorname{top}}(X)-\Re\lambda.
\]
On the other hand, $P(J_u)=0$, so we conclude that
\[
    \Re\lambda=h_{\operatorname{top}}(X).
\]
See \cite[Corollary 7.4.5]{fisher_hyperbolic_2019} for the calculation of the pressure for the unstable potential. Now, by Dyatlov and Zworski's stochastic stability result in \cite{dyatlov_stochastic_2015}, the limit $\lambda$ is a resonance for the transport of 2-forms. Since $\Re\lambda>0$, Lemma \ref{lemma:2formresonanceisomorphism} and Equation \eqref{eq:auxlambdapm2} give $\Re\lambda\leq\Lambda_2\leq\Lambda_{\operatorname{tw}}(X)$. This contradicts our initial assumption $h_{\operatorname{top}}(X)>\Lambda_{\operatorname{tw}}(X)$. Hence, Equation \eqref{eq:weaklimit} holds.

Finally, choose $s>0$. If the Sobolev norms $\|B_\varepsilon\|_{H^s(M)}$ did not tend to infinity, there would exist a vanishing sequence of diffusivities $\{\varepsilon_j:j\in\mathbb N\}$ for which they remain bounded. The compact embedding $H^s(M)\hookrightarrow L^2(M)$ then gives a subsequence converging strongly in $L^2(M)$. By \eqref{eq:weaklimit}, its limit is zero, contradicting the second property of \eqref{eq:propertiesnormalizedeigemodes}.

\section*{Acknowledgements}

This work has received funding from the European Research Council (ERC) under the European Union's Horizon 2020 research and innovation program through the grant agreement 862342 (A.E.). The authors are also supported by the ICMAT--Severo Ochoa grant CEX2023-001347-S (A.E. and D.P.-S.) and by the grants PID2025-168410NB-I00 (A.E. and D.P.-S.) and PID2022-136795NB-I00 (I.B., A.E., and D.P.-S.), all funded by MCIN/AEI/10.13039/501100011033. I.B. holds a fellowship at CSIC under the latter with reference code PREP2022-000014.

\section*{Declaration of AI use}

Work on this project began in October 2025. During the preparation of the article, ChatGPT (OpenAI, versions 6.0--6.3 Astra) assisted with the exposition and organization of the manuscript, the development of minor technical arguments and the verification of details. AI was also used for revision and proofreading, as well as to produce all six figures from hand-drawn sketches. All the fundamental mathematical ideas are due to the authors, who take full responsibility for the mathematical results, arguments and final content of the manuscript.

\appendix

\section{Proof of the auxiliary lemmas}\label{section:appendixA}

In this appendix we collect the proofs of several lemmas used throughout the paper. These are presented separately to make the corresponding subsections easier to follow. The techniques we use range from differential geometry and partial differential equations to ergodic theory and symbolic dynamics.

\subsection{Proof of Lemma \ref{lemma:viscous}}\label{sub:viscous}

The proof is divided into two parts. Let us first see that, for all $\varepsilon>0$, every 2-form eigenmode of the induction operator $L_\varepsilon$ whose eigenvalue has positive real part is closed. Take any non-zero 3-form $\omega\in C^\infty(M;\Lambda^3 T^\ast M)$ such that $L_\varepsilon\omega = \lambda\omega$ for some $\lambda\in\mathbb C$. Since $M$ is orientable, there exists a function $f\in C^\infty(M)$ such that
\[
    \omega = f\mu,
\]
where $\mu$ is the volume form \eqref{eq:volumeform}. Incompressibility of the field $X$ and compatibility of $\mu$ with the metric then give
\begin{equation}\label{eq:3formeigenvaluesaux1}
    L_\varepsilon (f\mu)=(-Xf + \varepsilon\Delta f) \mu.
\end{equation}
Using $L_\varepsilon(f\mu)=\lambda f\mu$, multiplying the resulting equation by $\bar f$, integrating over $M$ and taking real parts gives
\begin{equation}\label{eq:3formeigenvaluesaux2}
    \Re\lambda\|f\|_{L^2(M)}^2 = -\varepsilon\|Df\|_{L^2(M)}^2\leq0.
\end{equation}
Consequently, the eigenvalue $\lambda$ cannot have positive real part. Now, suppose there exists a 2-form $b\in C^\infty(M;\Lambda^2 T^\ast M)$ satisfying
\[
    L_\varepsilon b=\lambda b\quad \text{for some}\;\lambda\in\mathbb C\;\text{with}\;\Re\lambda>0.
\]
The exterior derivative commutes with both the Lie derivative and the Hodge Laplacian, hence
\[
     d(L_\varepsilon b)=L_\varepsilon(db) =\lambda db.
\]
If $db\neq0$, then $\omega=db$ would be a 3-form eigenmode whose eigenvalue $\lambda$ has positive real part, contradicting \eqref{eq:3formeigenvaluesaux2}. We deduce that $b$ is closed.

Second, let us proceed with the stochastic convergence argument. We consider two cases. Suppose first that $\Lambda_2>0$ and choose $0<a<\Lambda_2$. This is depicted in Figure \ref{fig:stochastic}. Since $\Lambda_2$ is defined as a supremum, there exists a 2-form resonance $\lambda\in\mathbb C$ with $\Re(\lambda)>a$. Then, \cite[Theorem 1]{dyatlov_stochastic_2015} implies the existence of a number $\varepsilon_0>0$ and a family of $L^2$ eigenvalues of the induction operator $L_\varepsilon$ on 2-forms
\[
    \{\lambda(\varepsilon):0<\varepsilon<\varepsilon_0\}\subset\mathbb C
\]
such that
\[
    \lambda(\varepsilon)\rightarrow \lambda\;\;\text{in the limit}\;\; \varepsilon\rightarrow 0^+.
\]
For each $0<\varepsilon<\varepsilon_0$, let $b(\varepsilon)$ be an eigenform of $L_\varepsilon$ corresponding to the eigenvalue $\lambda(\varepsilon)$. Reducing $\varepsilon_0$ if necessary, we have $\Re\lambda(\varepsilon)>a$, so these eigenforms are smooth by elliptic regularity and closed by the first part of the proof. By Appendix \ref{section:appendixB}, each of them corresponds to a divergence-free eigenfield with the same eigenvalue. Taking the limit $\varepsilon\rightarrow 0^+$ gives
\[
    \gamma_0\geq \Re\lambda >a.
\]
Letting $a$ tend to $\Lambda_2$, we finally get $\gamma_0\geq \Lambda_2$. Now, consider the case $\Lambda_2=0$. The 2-form
\[
    b_0:=\iota_X\mu
\]
is non-zero, closed, and satisfies
\[
    \mathcal L_X b_0=0.
\]
Fix a sufficiently small disk $D$ of radius $\delta>0$ about the origin and let $\Pi_\varepsilon$ be the corresponding spectral projector of $L_\varepsilon$ on 2-forms. Explicitly,
\[
    \Pi_\varepsilon:=\frac{1}{2\pi i}\oint_{\partial D}(z-L_\varepsilon)^{-1}\,dz.
\]
By convergence of the spectral projectors, see \cite[Proposition 5.3]{dyatlov_stochastic_2015}, we have
\[
    \Pi_\varepsilon b_0\to\Pi_0 b_0=b_0\neq0.
\]
Since $L_\varepsilon$ commutes with the exterior derivative, its spectral projector preserves closed forms, so $d\Pi_\varepsilon b_0=0$. Thus, for all sufficiently small $\varepsilon>0$, the intersection of the range of $\Pi_\varepsilon$ with $\ker d$ is a non-zero finite-dimensional invariant subspace. It therefore contains a closed eigenform with eigenvalue in $D$. Taking the lower limit as $\varepsilon\rightarrow 0^+$ gives
\[
    \gamma_0\geq-\delta.
\]
Since $\delta$ can be made arbitrarily small, we obtain $\gamma_0\geq 0$.

\subsection{Proof of Lemma \ref{lemma:2formresonanceisomorphism}}\label{sub:resonanceisomorphism}

Fix $\lambda\in\mathbb C$ with $\Re\lambda>0$. We first consider the action of the transport generator $-\mathcal L_X$ on functions, that is, on 0-forms. Since $X$ preserves $\mu$, the pullback map
\[
    f\mapsto f\circ\varphi_{-t}
\]
is unitary on $L^2(M,\mu)$. Consequently, the scalar forward resolvent
\[
    (z+\mathcal L_X)^{-1} f =\int_0^\infty e^{-zt}f\circ\varphi_{-t}dt
\]
is holomorphic throughout $\mathbb C_+$. This means there are no scalar resonances in this half-plane, and
\[
    \mathcal R_\lambda^\prime(\Lambda^0 T^\ast M)=\{0\}.
\]
Now, $\mu$ and $\iota_X\mu$ are smooth nowhere-vanishing invariant sections of $\Lambda^3 T^\ast M$ and $\mathcal E_0^{(2)}$, respectively. Arguing as in the first part of Subsection \ref{sub:viscous}, we can then reduce both cases to the scalar transport equation and obtain
\[
    \mathcal R_\lambda^\prime(\Lambda^3 T^\ast M) =\mathcal R_\lambda^\prime(\mathcal E_0^{(2)})=\{0\}.
\]
Choose $\beta\in\mathcal R_\lambda^\prime(\Lambda^2 T^\ast M)$. The differential $d$ commutes with $\mathcal L_X$ and does not enlarge wavefront sets, so
\[
    d\beta\in\mathcal R_\lambda^\prime(\Lambda^3 T^\ast M)=\{0\}.
\]
This proves that every generalized resonant 2-form at $\lambda$ is closed.

It remains to prove that $d$ is an isomorphism. To show that it is injective, take a form $\alpha\in\mathcal R_\lambda^\prime(\mathcal E_0^{(1)})$ with $d\alpha=0$. By definition, we have $\iota_X \alpha=0$ and Cartan's formula gives
\[
    \mathcal L_X\alpha=d(\iota_X \alpha)+\iota_X (d\alpha)=0.
\]
Since $\lambda\neq0$, this implies $\alpha=0$. For the surjectivity claim, take a form $\beta\in\mathcal R_\lambda^\prime(\Lambda^2 T^\ast M)$ and choose $\eta$ in the same space such that $\mathcal L_X\eta=\beta$. This is possible because the restriction of $\mathcal L_X$ to this generalized resonant space is invertible; it can be written as the sum of $-\lambda I$ and a nilpotent operator. We have already shown that $d\eta=0$, so another application of Cartan's formula yields
\[
    \beta=\mathcal L_X\eta=d(\iota_X \eta).
\]
This makes $\iota_X\eta$ a candidate preimage for $\beta$. We have to check that it belongs to the generalized resonant space $\mathcal R_\lambda^\prime(\mathcal E_0^{(1)})$. Since $\iota_X^2=0$, the 1-form $\iota_X\eta$ takes values in the bundle $\mathcal E_0^{(1)}$. Moreover, $\iota_X$ commutes with $\mathcal L_X$, so for some $n\geq1$ we have
\[
    (\mathcal L_X+\lambda)^n(\iota_X\eta)
    =\iota_X(\mathcal L_X+\lambda)^n\eta=0.
\]
Contraction by $X$ does not enlarge wavefront sets and consequently
\[
    \operatorname{WF}(\iota_X\eta) \subset \operatorname{WF}(\eta) \subset E_u^\ast.
\]
This establishes surjectivity and concludes the proof.

\subsection{Proof of Lemma \ref{lemma:pressurelift}}\label{sub:lemmapressure}

The equality of pressures between $X$ and $\tilde X$ can be seen as a particular case of the main statement in Ledrappier and Walters' seminal paper \cite[Theorem 2.1]{ledrappier_variational_1977}. We now give a shorter version, adapted to our setting. Let
\[
    \tilde{\varphi}_t:\tilde M\rightarrow\tilde M
\]
be the flow generated by $\tilde X$ on the double cover $\tilde M$. The objective is to prove
\[
    \tilde P(V\circ\pi)= P(V).
\]
To start with, every $\tilde\varphi_t$-invariant probability measure $\tilde\nu$ on $\tilde M$ projects to a $\varphi_t$-invariant probability measure $\nu=\pi_\ast \tilde\nu$ on $M$. This basically follows from the commutativity of the diagram below:
\[
    \begin{tikzcd}
        \tilde M \arrow[dashed]{d}[swap]{\pi} \arrow{r}{\tilde \varphi_t} & \tilde M \arrow[dashed]{d}{\pi} \\
        M \arrow{r}[swap]{\varphi_t} & M
    \end{tikzcd}
\]
Since $\pi$ is a finite-to-one factor map, it preserves measure-theoretic entropy and thus
\begin{equation}\label{eq:metricentropyequality}
    h_{\tilde\nu}(\tilde\varphi_1) +\int_{\tilde M}V\circ\pi d\tilde\nu = h_\nu(\varphi_1)+\int_M Vd\nu .
\end{equation}
The right-hand side is bounded above by $P(V)$. Taking the supremum of the left-hand side over all invariant probability measures $\tilde\nu$ gives $\tilde P(V\circ\pi)\leq P(V)$.

For the converse inequality, let $\nu$ be an arbitrary $\varphi_t$-invariant probability measure on $M$. Define a new measure $\tilde \nu$ on $\tilde M$ by requiring, for every function $F\in C(\tilde M)$, that
\[
    \int_{\tilde M}F d\tilde\nu :=\int_M\frac{1}{2}\sum_{\tilde x\in\pi^{-1}(x)} F(\tilde x) d\nu(x).
\]
This measure exists and defines an invariant lift of $\nu$. Substituting $\tilde \nu$ in \eqref{eq:metricentropyequality} and taking the supremum on the right-hand side over all flow-invariant probability measures $\nu$ concludes the argument.

\subsection{Proof of Lemma \ref{lemma:potentialV}}\label{sub:lemmaV}

Fix $\delta>0$. Consider a finite family of flow boxes $\{U_i:i\in I\}$ that cover $M$. Let $\mathbf x:=(x,y,z)$ denote coordinates in $\mathbb R^3$ and choose a set of charts $\psi_i:U_i\rightarrow\Omega_i$ satisfying
\begin{equation}\label{eq:diagonalsystemchart}
     (\psi_i)_\ast X = \partial_x\quad\text{for each}\; i\in I.
\end{equation}
The coefficient matrices of $q_0$ and $\mathcal L_X q_0$ in these coordinates are written $Q_i$ and $R_i$, respectively. Now, let $\rho:\mathbb R^3\rightarrow \mathbb R$ be a bump function with support in the unit ball of $\mathbb R^3$ such that
\[
    \int_{\mathbb R^3} \rho(w)dw=1.
\]
Consider a refined covering of flow boxes $\{U_i^\prime:i\in I\}$ satisfying $U_i^\prime\subset\subset U_i$. Take $\tau>0$ sufficiently small and, on every region $\psi_i(U_i^\prime)\subset \Omega_i$, define
\[
    Q_i^\tau(\mathbf x):=\int_{\mathbb R^3} \rho(w) Q_i(\mathbf x -\tau w) dw.
\]
The matrix-valued maps $Q_i^\tau$ are smooth, and Equation \eqref{eq:diagonalsystemchart} gives
\[
    \partial_x Q_i^\tau(\mathbf x)=\int_{\mathbb R^3} \rho(w) R_i(\mathbf x-\tau w) dw.
\]
In each coordinate patch $U_i^\prime$, continuity of $q_0$ and $\mathcal L_X q_0$ implies
\begin{equation}\label{eq:coeffsuniformconvergence}
    Q_i^\tau\rightarrow Q_i\;\;\text{and}\;\;\partial_{x}Q_i^\tau\to R_i\quad \text{uniformly as}\;\tau\rightarrow 0.
\end{equation}
Let $\{\chi_i: i\in I\}$ be a smooth partition of unity subordinate to the flow boxes $U_i^\prime$. For each $i\in I$, let $q_i^\tau$ be the local metric on $U_i^\prime$ whose coefficient matrix is $Q_i^\tau$ and assemble the symmetric tensor $q^\tau:TM\otimes TM\rightarrow\mathbb R$ given by
\[
    q^\tau:=\sum_{i\in I} \chi_i q_i^\tau.
\]
Equation \eqref{eq:coeffsuniformconvergence} gives $q^\tau\rightarrow q_0$ uniformly in the limit $\tau\rightarrow 0$. For the Lie derivative, we expand
\[
    \mathcal L_X q^\tau -\mathcal L_X q_0=\sum_{i\in I}\chi_i(\mathcal L_X q_i^\tau -\mathcal L_X q_0) + \sum_{i\in I}(X\chi_i)(q_i^\tau -q_0).
\]
Both sums on the right-hand side tend to zero uniformly and hence $\mathcal L_X q^\tau\rightarrow \mathcal L_X q_0$ in the same way. Since the manifold $M$ is compact and $q_0$ is continuous and positive-definite, there exists a constant $c>0$ such that
\[
    (q_0)_x(v,v)\geq c g_x(v,v)\quad \text{for all}\, x\in M,\,v\in T_x M.
\]
We write $q_0\geq cg$. Reducing $\tau$ if necessary, we have $q^\tau\geq(c/2)g$ and thus $q^\tau$ can be chosen as a smooth positive bundle metric. All the previous limits imply
\begin{equation}\label{eq:auxlimitquotient}
    \frac{(\mathcal L_Xq^\tau)_x(v,v)}{2q^\tau_x(v,v)} \rightarrow \frac{(\mathcal L_Xq_0)_x(v,v)}{2(q_0)_x(v,v)} \quad\text{for}\,x\in M,\, v\in T_x M\setminus\{0\}.
\end{equation}
The convergence is uniform on the unit tangent bundle of $g$. Let $a_{q^\tau}$ be the function in Equation \eqref{eq:auxiliaryboundV} with the approximating metric $q^\tau$ instead of $q$. Taking maxima in \eqref{eq:auxlimitquotient} over the unit vectors in each fiber and recalling \eqref{eq:ameasuresmaximal}, we finally get
\[
    a_{q^\tau}\rightarrow a\quad\text{uniformly as}\quad \tau\rightarrow 0.
\]
To end the proof, first choose $q$ as any metric $q^\tau$ such that
\begin{equation}\label{eq:auxlimit1}
    a_{q^\tau}\leq a+\delta /4.
\end{equation}
Second, pick a function $b\in C^\infty(M)$ satisfying
\begin{equation}\label{eq:auxlimit2}
    \|b-a\|_\infty< \delta/4
\end{equation}
and set
\[
    V:=b+\delta/2.
\]
Equations \eqref{eq:auxlimit1} and \eqref{eq:auxlimit2} then imply
\[
    a_q\leq a+\frac{\delta}{4} <V<a+\frac{3\delta}{4}<a+\delta.
\]
Since $a>0$, these inequalities give $V>0$.

\subsection{Proof of Lemma \ref{lemma:polynomialorbittubes}}\label{sub:tubesproof}

The field $X$ is Anosov and thus has positive topological entropy. Its flow admits a compact, invariant, locally maximal horseshoe $K\subset M$ with a transverse section $D$ such that, on $K_D:=K\cap D$, the first-return map
\[
    F:K_D\rightarrow K_D
\]
is conjugate to the full two-sided shift on the alphabet $\mathcal A:=\{0,1\}$. Here we use \cite[Theorem 4]{katok_horseshoe_1983} to obtain a suspension over a subshift of finite type of positive entropy. In a higher-block presentation, choose two distinct first-return loops at the same vertex. Restricting to their bi-infinite concatenations and taking the return map to the corresponding cylinder gives the desired full shift. Now, fix an open neighborhood $U\supset K$ such that
\begin{equation}\label{eq:horseshoeisolation}
    K=\bigcap_{t\in\mathbb R} \varphi_t(U).
\end{equation}
Write $K_0,K_1\subset K_D$ for the compact sets corresponding to
the return branches at time zero. These sets are disjoint, and on each of them $F$ agrees locally with a smooth Poincaré map. Let
\[
    \tau:K_D\to(0,\infty)
\]
be the first-return time. We can therefore fix $L>1$ such that
\begin{equation}\label{eq:returnmapbounds}
    \operatorname{Lip}(F)\leq L
\end{equation}
and choose $\tau_\pm>0$ with
\begin{equation}\label{eq:boundstau}
    \tau_-\leq \tau(x) \leq\tau_+ \quad\text{for all}\; x\in K_D.
\end{equation}
Fix $n$ sufficiently large. We shall select orbits for which any two distinct visits to $D$ during one minimal period can be distinguished within the next
\begin{equation}\label{eq:blocklength}
    \ell_n:=\lceil 3\log_2 n\rceil
\end{equation}
symbols. Consider the $2^n$ words of length $n$ on the alphabet $\mathcal A$. Each is written $w=(w_0,\ldots,w_{n-1})$ with $w_i\in \{0,1\}$. Take
\[
    B_i(w):=(w_i,\ldots,w_{i+\ell_n-1})\quad\text{for}\; 0\leq i<n,
\]
where the indices are taken modulo $n$. We want to count the words for which $B_i(w)=B_j(w)$ for at least one pair of indices $i\neq j$. A standard combinatorial argument yields
\[
    \#\{w:B_i(w)=B_j(w)\;\text{for some}\;i\neq j\} \leq \binom n2 2^{n-\ell_n}\leq \frac{2^n}{2n}.
\]
The last inequality follows from the choice of $\ell_n$ in Equation \eqref{eq:blocklength}. Consequently, more than $2^{n-1}$ words $w$ have the property that, when $w$ is written as the repeating string
\begin{equation}\label{eq:cyclicrotation}
    \ldots w_{n-1}w_0w_1\ldots w_{n-1}w_0w_1\ldots,
\end{equation}
the $n$ blocks of length $\ell_n$ starting at the positions $0,\ldots,n-1$ modulo $n$ are pairwise distinct. All these words are in fact minimal, i.e. they cannot be obtained by repeating a shorter word two or more times. Indeed, a cyclic period $p<n$ would give $B_0(w)=B_p(w)$. We recall that a cyclic rotation of $w$ is a sequence of $n$ consecutive symbols in \eqref{eq:cyclicrotation}. The cyclic rotations of $w$ describe the same flow orbit, and injectivity of the first-return coding shows that these are the only words of length $n$ describing this orbit. Therefore, we obtain at least $2^{n-1}/n$ distinct orbits $\gamma\in\mathcal P$ whose periods satisfy
\begin{equation}\label{eq:tubetimescale}
    T_\gamma=\sum_{j=0}^{n-1} \tau(F^j (x)) \in[\tau_- n,\tau_+n]\quad\text{for}\;x\in\gamma\cap D.
\end{equation}
This uses the bounds on $\tau$ in \eqref{eq:boundstau} and the fact that, for each of the orbits considered, the first return to the starting point in $D$ occurs after exactly $n$ visits to the section. Now, cover $[\tau_-n,\tau_+n]$ by at most $C_0n$ intervals of length $1/2$. Among them, choose one containing the periods of as many of these orbits as possible. Let $T_n$ be its midpoint and $\mathcal G_n$ the corresponding family of orbits. Then
\[
    |T_\gamma-T_n|\leq\frac{1}{4}\quad\text{and}\quad 
    \#\mathcal G_n\geq\frac{2^{n-1}}{C_0n^2}\geq e^{cT_n}
\]
for some $c>0$ and all sufficiently large $n$. This proves \eqref{eq:exponentialcount}.

For the tubular neighborhood assertion, fix an orbit $\gamma\in\mathcal G_n$ and write
\[
    \gamma\cap D=\{x_0,\ldots,x_{n-1}\}
    \quad\text{where}\;F(x_j)=x_{j+1},\quad\text{with indices taken modulo}\;n.
\]
If $i\neq j$, then our previous computation with $B_i$ and $B_j$ shows that the $\ell_n$ consecutive symbols starting at $x_i$ and $x_j$ differ in at least one position. Thus, for some $0\leq k<\ell_n$, the points $F^k(x_i)$ and $F^k(x_j)$ belong to different symbol sets. Let
\[
    b:=\operatorname{dist}_g(K_0,K_1)
\]
be the distance between the two return branches. It is positive because $K_0$ and $K_1$ are disjoint and compact. By \eqref{eq:returnmapbounds}, we then have
\[
    b\leq \operatorname{dist}_g(F^k(x_i),F^k(x_j))\leq L^k\operatorname{dist}_g (x_i,x_j).
\]
Since $\ell_n-1\leq 3\log_2 n$ by \eqref{eq:blocklength}, we obtain
\begin{equation}\label{eq:sectionpointseparation}
    \min_{i\neq j}\operatorname{dist}_g(x_i,x_j) \geq bL^{-(\ell_n-1)} \geq bn^{-3\log_2 L}=:\Delta_n.
\end{equation}
We next relate distance from the orbit $\gamma$ to distance from its intersections with $D$. There exist constants $A,\rho>0$, independent of $n$ and $\gamma$, such that, for every $y\in K_D$, the following implication holds:
\begin{equation}\label{eq:sectionprojection}
    \operatorname{dist}_g(y,\gamma)<\rho \quad\Rightarrow\quad \operatorname{dist}_g(y,\gamma\cap D) \leq A\operatorname{dist}_g(y,\gamma).
\end{equation}
Indeed, take a short flow collar of $K_D$. It is open in $K$ and its complement in this suspended horseshoe is compact and disjoint from $K_D$. For $\rho$ sufficiently small, the closest point of $\gamma$ to $y$ therefore lies in this collar. Projecting that point along the flow gives a point of $\gamma\cap D$, whereas the projection fixes $y$. The estimate \eqref{eq:sectionprojection} follows since the flow-box projections are smooth and have a uniform Lipschitz bound near $K_D$. Choose an auxiliary quantity $q>\max\{1,3\log_2 L\}$ and set $d_n:=T_n^{-q}$. By \eqref{eq:tubetimescale} and \eqref{eq:sectionpointseparation}, it follows that
\[
    \frac{d_n}{\Delta_n} \lesssim n^{(3\log_2 L)-q}\rightarrow 0.
\]
Therefore, for all sufficiently large $n$, the $d_n$-neighborhood of $K$ lies in the open neighborhood $U$ from the beginning, and we also have
\begin{equation}\label{eq:tuberadiussmall}
    d_n<\rho \quad\text{and}\quad (1+L)Ad_n<\Delta_n.
\end{equation}
Suppose now that a periodic orbit $\gamma'\in\mathcal P$ is entirely contained in $U_n(\gamma)$. Its trajectory lies in $U$, so \eqref{eq:horseshoeisolation} gives $\gamma'\subset K$. In particular, the orbit $\gamma'$ meets $D$. For every $y\in\gamma'\cap D$, Equation \eqref{eq:sectionprojection} yields a point $p(y)\in\gamma\cap D$ with
\[
    \operatorname{dist}_g(y,p(y))\leq Ad_n.
\]
This point $p(y)$ is unique by \eqref{eq:sectionpointseparation} since $2Ad_n<\Delta_n$. At the next return, both $p(F(y))$ and $F(p(y))$ belong to $\gamma\cap D$. By \eqref{eq:returnmapbounds} and \eqref{eq:tuberadiussmall}, we finally obtain
\[
    \operatorname{dist}_g\big(p(F(y)),F(p(y))\big) \leq \operatorname{dist}_g\big(p(F(y)),F(y)\big) + L \operatorname{dist}_g\big(y,p(y)\big) \leq (1+L)Ad_n<\Delta_n.
\]
Hence, Equation \eqref{eq:sectionpointseparation} forces $p(F(y))=F(p(y))$. Applying this identity at every positive and negative return gives
\[
    \operatorname{dist}_g\big(F^j(y),F^j(p(y))\big) \leq Ad_n<b \quad\text{for every}\; j\in\mathbb Z.
\]
By the definition of $b$, the points $y$ and $p(y)$ have the same two-sided itinerary. Injectivity of the coding gives the equality $y=p(y)$, and hence $\gamma'=\gamma$. Discarding finitely many initial indices and relabeling proves the lemma.

\subsection{Proof of Lemma \ref{lemma:technicalwi}}\label{sub:proofwis}

To simplify the notation, write $T:=T_n$, $\sigma:=\sigma_n$ and $b:=b_n$. Define the map
\[
    h_T:\mathbb R\to \mathbb R:x\mapsto x e^{-(x-T)^2}
\]
and consider its Fourier transform
\[
    \widehat h_T(s) =\int_{\mathbb R} h_T(x) e^{-is x} dx.
\]
A standard computation gives
\[
    \widehat h_T(s) =\sqrt\pi e^{-i sT} \left(T-\frac{i s}{2}\right) e^{-s^2/4}.
\]
Now, fix $\ell\in\mathcal S_n$ and $k\in I_n$, with $k\neq \ell$. The coefficients $\chi_\gamma^m/m$ appearing in $W_\ell$ and $W_k$ have modulus at most one. Therefore, applying the Fourier inversion formula to $h_T(R_\ell)$ and $h_T(R_k)$ yields
\[
    \big|\mathbb E_n (W_\ell\overline{W_k})\big|  \leq \frac{1}{(2\pi)^2} \int_{\mathbb R^2} \Big|\widehat h_T(s) \widehat h_T(t)\,\mathbb E_n\big( \exp(i(b+s) R_\ell +i (t-b) R_k) \,\big)\Big| dsdt.
\]
To bound the expectation on the right-hand side, recall that both $R_\ell$ and $R_k$ are affine functions of the same standard Gaussian vector $\mathbf Z$ in \eqref{eq:periodsrandom}, and so we can rewrite
\[
    \Big|\mathbb E_n\big(\exp(i(b+s) R_\ell +i (t-b) R_k) \,\big)\Big| =
    \exp\left( -\frac{\sigma^2}{2} \big|b(\mathbf{v_\ell}-\mathbf{v_k})+  s \mathbf{v_\ell} +t\mathbf{v_k}\big|^2 \right).
\]
By \eqref{eq:boundintegralvectors}, both $|\mathbf{v_\ell}|$ and $|\mathbf{v_k}|$ are uniformly bounded by $CT$ for some $C>0$. Young's inequality then implies
\[
    \Big| \mathbb E_n\big(\exp(i(b+s) R_\ell +i (t-b) R_k)\,\big)\Big|\leq \exp \left(-\frac{\sigma^2 b^2}{4}|\mathbf{v_\ell}-\mathbf{v_k}|^2 +C\sigma^2 T^2 (s^2 + t^2) \right).
\]
Since $\sigma T\to0$, we have $C\sigma^2 T^2\leq 1/8$ for all sufficiently large $n$. The formula for $\widehat h_T$ then yields
\[
    \big|\mathbb E_n(W_\ell \overline{W_k})\big| \leq C e^{-\sigma^2 b^2|\mathbf{v_\ell }-\mathbf{v_k} |^2/4} \left(\int_{\mathbb R} (T+|s|)e^{-s^2/8} ds \right)^2 \leq C(1+T)^2 e^{-\sigma^2 b^2| \mathbf{v_\ell }-\mathbf{v_k}|^2/4}.
\]
Finally, $\ell$ is a selected index and $k\neq \ell$, so \eqref{eq:orbitintegralseparation} gives $|\mathbf{v_\ell }-\mathbf{v_k}|\geq c\delta_n$. Recalling the choices of $b_n$ and $\delta_n$, we get
\[
    \sigma_n b_n|\mathbf{v_\ell}-\mathbf{v_k} | \geq cT_n^{q+2}\delta_n = \frac{c}{5}T_n^2.
\]
Consequently, taking $c_0:=c^2/100$ for instance, we obtain for all sufficiently large $n$
\[
    \big|\mathbb E_n(W_\ell \overline{W_k})\big| \leq C(1+T_n)^2 e^{-c_0T_n^4} \leq e^{-c_0T_n^4/2}.
\]
Equation \eqref{eq:momentswi} then follows.

\subsection{Proof of Lemma \ref{lemma:contact-aux}}\label{sub:proofcontact}

Let us verify Equation \eqref{eq:ct-essential-multiplier} using the local packets $\phi_\rho$ of \cite[Equation 4.34]{faure_weylfractal_2024}. Write $(y,z)$ for the transverse and flow coordinates, respectively. In the $j$-th chart, multiply the local matrix of $f$ by a fixed smooth function vanishing near the boundary and equal to one near the support of the chart cutoff. Denote by $f_j$ the resulting matrix extended by zero. Removing the complex phase and rescaling about $\rho=(y,z,\xi)$ with the usual $L^2$-normalization gives a packet profile with uniformly bounded Schwartz seminorms, cf. \cite[Lemma 4.21 and Equations 4.44-4.48]{faure_weylfractal_2024}. If a derivative in a rescaled transverse variable falls on $f_j$, it introduces a factor of order $\langle\xi\rangle^{-1/2}$. Derivatives in $z$ act along $-X$. Thus, by the product rule, any fixed finite collection of seminorms of the profile multiplied by $f_j$ is bounded by
\[
    C_m\big(p_{m,X}(f)+\langle\xi\rangle^{-1/2}\|f\|_{C^m}\big)
\]
for sufficiently large $m$, where $C_m>0$ is independent of $f$ and $\rho$. This estimate also accounts for the terms coming from frame changes and cutoffs. In the same chart, put $d_\rho(\rho^\prime ):=\|\rho^\prime -\rho\|_{g_\rho}$. Following the proof of \cite[Theorem 4.51, Equations 4.99-4.102]{faure_weylfractal_2024} at time zero with amplitude $f_j$, we obtain, for any $N>0$ and some $m=m(N)$,
\begin{equation}\label{eq:auxlemmacontact}
    \big|\langle\phi_{\rho^\prime },M_{f_j}\phi_\rho\rangle\big| \leq C_N\langle d_\rho(\rho^\prime )\rangle^{-N} \big(p_{m,X}(f)+\langle\xi\rangle^{-1/2}\|f\|_{C^m}\big).
\end{equation}
Here, the pairing is taken entrywise. The position estimate uses the decay of the two profiles about their centers. For the frequency estimate, one integrates by parts in the rescaled variables.

Let $B_j$ denote the local transform of \cite[Definition 4.16]{faure_weylfractal_2024} and $W_j$ the weight in packet coordinates. The absolute value of each entry of the kernel of the operator
\[
    W_j B_j M_{f_j} B_j^\dagger W_j^{-1}
\]
is the corresponding left-hand side of \eqref{eq:auxlemmacontact} multiplied by $W_j(\rho^\prime )/W_j(\rho)$. The local estimate in \cite[Section A.2.3]{faure_weylfractal_2024} bounds this last ratio by a fixed polynomial in $\langle d_\rho(\rho^\prime )\rangle$. Indeed, for equal orders, the same $\gamma$ and the same packet scales, the weight there is comparable to ours by the equivalence of the norms on vertical vectors, see \cite[Section 5.2.2]{faure_weylfractal_2024}. We take the expanding maps in \cite[Equations 4.50-4.53]{faure_weylfractal_2024} to act separately on $y$ and $z$, so their inverses do not increase $d_\rho(\rho^\prime )$. Choose $N$ large enough to absorb this polynomial and apply Schur's test as in \cite[Equation 4.25 and Lemma 4.38]{faure_weylfractal_2024}. Restricted to input frequencies $|\xi|>R$, the resulting operator has norm at most
\[
    C\big(p_{m,X}(f)+R^{-1/2}\|f\|_{C^m}\big),\quad \text{with}\;R\geq1.
\]
The remaining operator is Hilbert--Schmidt since, for bounded $|\xi|$, the compact support of $f_j$ gives additional rapid decay in the position variable $(y,z)$. By the local version of \eqref{eq:ct-wave-transform}, the direct sum of the above operators sends $W\mathcal Tu$ to $W\mathcal T(M_fu)$ in packet coordinates, cf. \cite[Lemma 4.19 and Definition 4.23]{faure_weylfractal_2024}. Since $W\mathcal T$ is an isometry, applying its adjoint recovers $M_fu$. Letting $R\to\infty$ at fixed $f$ proves \eqref{eq:ct-essential-multiplier}.

\subsection{Proof of Lemma \ref{lemma:orientabilityorbits}}\label{sub:prooforbits}

To start with, fix a point $x_0\in M$ and choose an orientation of the unstable line $E_u(x_0)$. Continuing this orientation along a loop based at $x_0$ gives a sign $+1$ or $-1$ according to whether we recover the initial orientation or its opposite. This sign depends only on the homotopy class of the loop. Since the group $\{\pm1\}$ is abelian, the resulting homomorphism factors through the abelianization of $\pi_1(M,x_0)$, giving
\[
    \varepsilon_u:H_1(M;\mathbb Z)\rightarrow\{\pm1\}.
\]
The bundle $E_u$ is orientable if and only if $\varepsilon_u$ is identically equal to $+1$, in which case we can orient each of its fibers by continuing the chosen orientation of $E_u(x_0)$ independently of the path taken. In algebraic terms, the map $\varepsilon_u$ is equivalent to the first Stiefel--Whitney class of $E_u$.

For any orbit $\gamma\in\mathcal P$ and any point $x\in\gamma$, we have
\begin{equation}\label{eq:stiefelwhitney}
    \varepsilon_u([\gamma]) =\operatorname{sgn}\det\left(D_x\varphi_{T_\gamma}|_{E_u(x)}\right) =\chi_\gamma.
\end{equation}
Indeed, the differential of the flow transports the orientation of the unstable line continuously along $\gamma$. Now, if $E_u$ is orientable, then $\varepsilon_u([\gamma])=+1$ for every $\gamma\in\mathcal P$, so all these orbits are untwisted.

Conversely, suppose that every orbit $\gamma\in\mathcal P$ is untwisted and so has $\chi_\gamma = +1$. Since $X$ is Anosov and preserves the smooth volume $\mu$, it is topologically transitive. It is known that the homology classes of the periodic orbits of a transitive Anosov flow generate the group $H_1(M;\mathbb Z)$, see \cite[Section 7]{parry_chebotarov_1986}. An $m$-fold traversal of the orbit $\gamma$ represents the class $m[\gamma]$ in $H_1(M;\mathbb Z)$, so the orbits in $\mathcal P$ give a set of generators for this group. By the identification \eqref{eq:stiefelwhitney}, the map $\varepsilon_u$ takes the constant value $+1$ coming from the orientation characters $\chi_\gamma$ on a generating set. Therefore, it is trivial on $H_1(M;\mathbb Z)$ and the bundle $E_u$ is orientable.

\section{Differential forms and vector fields} \label{section:appendixB}

In this appendix we identify divergence-free vector fields on $M$ with closed 2-forms. We then define the induction operator $L_\varepsilon$ on 2-forms and show that it is unitarily equivalent to the one on vector fields for every $\varepsilon\geq0$. The identification is independent of $\varepsilon$, so we can also use it when passing to the limit of vanishing diffusivity.

Let $\Gamma$ denote either smooth or distributional sections over $M$. For a brief overview of the theory of distributions on manifolds, see \cite[Sections A.6 and A.7]{dyatlov_scattering_2019}. The key is the contraction against the volume form
\begin{equation}\label{eq:contraction}
    J_\mu:\Gamma(M;TM)\rightarrow \Gamma(M;\Lambda^2 T^\ast M):B\mapsto \iota_B\mu.
\end{equation}
It defines an isomorphism $TM\simeq \Lambda^2 T^\ast M$, as stated in \cite[Chapter III, Definition 1.10]{arnold_topological_2021}. Let
\[
    d:\Gamma(M;\Lambda^k T^\ast M)\rightarrow \Gamma(M;\Lambda^{k+1} T^\ast M)
\]
denote the exterior derivative. It is defined as usual in the smooth case and by duality for distributional $k$-forms. Let $n=\dim M=3$ and consider
\[
    \omega\in \mathcal D^\prime(M;\Lambda^k T^\ast M)\;\;\text{for}\;\;0\leq k\leq n.
\]
Then, $\omega$ acts on smooth test forms $\alpha\in C^\infty(M;\Lambda^{n-k} T^\ast M)$ through the bilinear pairing
\[
    \langle \omega,\alpha\rangle :=\int_M \omega\wedge \alpha.
\]
This is equivalent to seeing $\omega$ as a current, cf. \cite[Section 10.2]{lefeuvre_microlocal_2025}. For $0\leq k<n$, its exterior derivative is defined on smooth test forms $\alpha$ of degree $n-k-1$ by the identity
\begin{equation}\label{eq:distributionaldifferential}
    \langle d\omega,\alpha\rangle :=(-1)^{k+1}\langle\omega,d\alpha\rangle.
\end{equation}
The sign comes from integration by parts.

Now, let $\mathcal L_X$ denote the Lie derivative along $X$ acting on $k$-forms. In the smooth case, we use its usual definition. For distributional forms, set
\begin{equation}\label{eq:liederivativeduality}
    \langle \mathcal L_X\omega,\alpha\rangle :=-\langle \omega,\mathcal L_X\alpha\rangle 
\end{equation}
for $\omega\in\mathcal D^\prime(M;\Lambda^k T^\ast M)$ and all $\alpha\in C^\infty(M;\Lambda^{n-k} T^\ast M)$. Consider the Hodge Laplacian
\begin{equation}\label{eq:hodgelaplacian}
     \Delta:=-(dd^\ast + d^\ast d)\leq 0,
\end{equation}
where $d^\ast$ denotes the formal $L^2$-adjoint of $d$. The induction operator on $k$-forms is defined as the one in \eqref{eq:inductionoperator} but replacing $\mathcal L_X$ and $\Delta$ with their counterparts here. Let us see that the version of $L_\varepsilon$ on vector fields and the one on 2-forms are conjugate through the contraction $J_\mu$ in \eqref{eq:contraction}. We first check the transport term. Consider the commutator identity
\[
    [\mathcal L_X,\iota_B]=\iota_{[X,B]}.
\]
Applying this to $\mu$ gives
\[
    \mathcal L_X(J_\mu B)=\iota_{[X,B]}\mu+\iota_B(\mathcal L_X\mu).
\]
The second term vanishes because of the incompressibility condition \eqref{eq:incompressibility}. Rewriting the first term yields
\begin{equation}\label{eq:intertwiningtransport}
    \mathcal L_X(J_\mu B)=J_\mu([X,B])=J_\mu(\mathcal L_X B).
\end{equation}
The diffusion term satisfies a similar identity. Indeed, since $\mu$ is the Riemannian volume form, we can write \eqref{eq:contraction} as
\begin{equation}\label{eq:contractionwithmetric}
    J_\mu B= \star B^\flat.
\end{equation}
Here $\star$ denotes the Hodge star. Both $\star$ and $\flat$ are extended complex-linearly. Using \eqref{eq:vectorlaplacian} and the fact that $\star$ commutes with the Hodge Laplacian in \eqref{eq:hodgelaplacian}, we find
\begin{equation}\label{eq:intertwiningdiffusion}
    \begin{split}
        \Delta(J_\mu B)&= \Delta(\star B^\flat)\\
        &=\star\Delta(B^\flat)
        \\& = \star(\Delta B)^\flat =J_\mu(\Delta B).
    \end{split}
\end{equation}
Combining transport and diffusion, we then obtain
\[
    L_\varepsilon \circ J_\mu = J_\mu\circ L_\varepsilon.
\]
With $\mu$ as in \eqref{eq:volumeform}, the contraction $J_\mu$ preserves $L^2$ norms by \eqref{eq:contractionwithmetric}, so this is a unitary equivalence between the two operators. It also preserves solenoidality, by which we mean that $B$ is divergence-free if and only if $J_\mu B$ is closed. To see this, let $B\in C^\infty(M; TM)$. On the one hand, directly from \eqref{eq:volumeform} and the definition of the Lie derivative, we have
\begin{equation}\label{eq:closednessaux1}
    \mathcal L_B \mu = (\operatorname{div}_g B)\mu.
\end{equation}
On the other hand, Cartan's formula gives
\begin{equation}\label{eq:closednessaux2}
    \mathcal L_B \mu =d(\iota_B\mu)+\iota_B d\mu.
\end{equation}
Since $\mu$ is a top form on $M$, its differential is zero and hence the second term vanishes. Combining \eqref{eq:closednessaux1} and \eqref{eq:closednessaux2} yields
\begin{equation}\label{eq:closedness}
    d(J_\mu B)=(\operatorname{div}_g B)\mu.
\end{equation}
Altogether, the two versions of the induction operator, and hence of the kinematic dynamo equation, are equivalent. The map $J_\mu$ identifies the corresponding initial data, solutions and eigenmodes and preserves energy growth. Since $J_\mu$ and its inverse act continuously on distributional sections, this identification also passes to distributional limits as $\varepsilon\to0^+$. Moreover, as a smooth bundle isomorphism, $J_\mu$ preserves wavefront sets. Finally, $J_\mu$ intertwines the transport generators and therefore identifies their generalized resonant states.

\bibliographystyle{amsplain}

\begin{thebibliography}{99}

\bibitem{arnold_problems_2005}
V.~I. Arnold (ed.), \emph{Arnold's Problems}, Springer, Berlin, 2005.

\bibitem{arnold_topological_2021}
V.~I. Arnold, B.~A. Khesin, \emph{Topological Methods in Hydrodynamics}, 2nd ed., Applied Mathematical Sciences, vol.~125, Springer, Cham, 2021.

\bibitem{arnold_magnetic_1981}
V.~I. Arnol'd, Ya.~B. Zel'dovich, A.~A. Ruzmaikin, D.~D. Sokolov, {A magnetic field in a stationary flow with stretching in Riemannian space}, Sov. Phys. JETP {54} (1981) 1083--1086.

\bibitem{balmforth_advection_1993}
N.~J. Balmforth, P. Cvitanovi\'{c}, G.~R. Ierley, E.~A. Spiegel, G. Vattay, {Advection of vector fields by chaotic flows}, Ann. N. Y. Acad. Sci. {706} (1993) 148--160.

\bibitem{bayly_dynamos_1986}
B.~J. Bayly, {Fast magnetic dynamos in chaotic flows}, Phys. Rev. Lett. {57} (1986) 2800--2803.

\bibitem{brin_introduction_2002}
M. Brin, G. Stuck, \emph{Introduction to Dynamical Systems}, Cambridge University Press, Cambridge, 2002.

\bibitem{cekic_resonant_2020}
M. Ceki\'{c}, G.~P. Paternain, {Resonant spaces for volume-preserving Anosov flows}, Pure Appl. Anal. {2} (2020) 795--840.

\bibitem{childress_report_1990}
S. Childress, P. Collet, U. Frisch, A.~D. Gilbert, H.~K. Moffatt, G.~M. Zaslavsky, {Report on workshop on small-diffusivity dynamos and dynamical systems held at Observatoire de Nice 25--30 June 1989}, Geophys. Astrophys. Fluid Dyn. {52} (1990) 263--270.

\bibitem{childress_stretch_1995}
S. Childress, A.~D. Gilbert, \emph{Stretch, Twist, Fold: The Fast Dynamo}, Lecture Notes in Physics Monographs, vol.~37, Springer, Berlin, 1995.

\bibitem{cotizelati_r3_2025}
M. Coti Zelati, M. Sorella, D. Villringer, {Alpha-unstable flows and the fast dynamo problem}, {arXiv:2504.00855}.

\bibitem{cotizelati_dynamo_2026}
\bysame, {Smooth autonomous fast dynamo action on the three-torus}, {arXiv:2609.04153}.

\bibitem{dang_fried_2020}
N.~V. Dang, C. Guillarmou, G. Rivi\`ere, S. Shen, {The Fried conjecture in small dimensions}, Invent. Math. {220} (2020) 525--579.

\bibitem{delnin_dynamo_2026}
G. Del Nin, D. Faraco, S. Lindberg, F. Mengual, {Turbulent dynamos on bounded domains and their generalization to the geometric transport equation}, {arXiv:2605.20451}.

\bibitem{dolgopyat_addendum_1998}
D. Dolgopyat, M. Pollicott, {Addendum to ``Periodic orbits and dynamical spectra''}, Ergodic Theory Dynam. Systems {18} (1998) 293--301.

\bibitem{dyatlov_power_2015}
S. Dyatlov, F. Faure, C. Guillarmou, {Power spectrum of the geodesic flow on hyperbolic manifolds}, Anal. PDE {8} (2015) 923--1000.

\bibitem{dyatlov_guillarmou_2016}
S. Dyatlov, C. Guillarmou, {Pollicott--Ruelle resonances for open systems}, Ann. Henri Poincar\'e {17} (2016) 3089--3146.

\bibitem{dyatlov_stochastic_2015}
S. Dyatlov, M. Zworski, {Stochastic stability of Pollicott--Ruelle resonances}, Nonlinearity {28} (2015) 3511--3533.

\bibitem{dyatlov_ruellezeta_2016}
\bysame, {Dynamical zeta functions for Anosov flows via microlocal analysis}, Ann. Sci. \'Ec. Norm. Sup\'er. (4) {49} (2016) 543--577.

\bibitem{dyatlov_scattering_2019}
\bysame, \emph{Mathematical Theory of Scattering Resonances}, Graduate Studies in Mathematics, vol.~200, American Mathematical Society, Providence, RI, 2019.

\bibitem{engel_heat_2000}
K.-J. Engel, R. Nagel, \emph{One-Parameter Semigroups for Linear Evolution Equations}, Graduate Texts in Mathematics, vol.~194, Springer, New York, 2000.

\bibitem{faure_microlocal_2011}
F. Faure, J. Sj\"{o}strand, {Upper bound on the density of Ruelle resonances for Anosov flows}, Comm. Math. Phys. {308} (2011) 325--364.

\bibitem{faure_bands_2024}
F. Faure, M. Tsujii, {Micro-local analysis of contact Anosov flows and band structure of the Ruelle spectrum}, Commun. Amer. Math. Soc. {4} (2024) 641--745.

\bibitem{faure_weylfractal_2024}
\bysame, {Fractal Weyl law for the Ruelle spectrum of Anosov flows}, Ann. H. Lebesgue {6} (2023) 331--426.

\bibitem{faure_global_2017}
F. Faure, T. Weich, {Global normal form and asymptotic spectral gap for open partially expanding maps}, Comm. Math. Phys. {356} (2017) 755--822.

\bibitem{finn_steady_1991}
J.~M. Finn, J.~D. Hanson, I. Kan, E. Ott, {Steady fast dynamo flows}, Phys. Fluids B {3} (1991) 1250--1269.

\bibitem{fisher_hyperbolic_2019}
T. Fisher, B. Hasselblatt, \emph{Hyperbolic Flows}, Zurich Lectures in Advanced Mathematics, European Mathematical Society, Berlin, 2019.

\bibitem{giulietti_anosov_2013}
P. Giulietti, C. Liverani, M. Pollicott, {Anosov flows and dynamical zeta functions}, Ann. of Math. (2) {178} (2013) 687--773.

\bibitem{bonthonneau_perturbation_2020}
Y. Guedes Bonthonneau, {Perturbation of Ruelle resonances and Faure--Sj\"{o}strand anisotropic space}, Rev. Un. Mat. Argentina {61} (2020) 63--72.

\bibitem{guillemin_spectral_1977}
V. Guillemin, {Lectures on spectral theory of elliptic operators}, Duke Math. J. {44} (1977) 485--517.

\bibitem{humbert_critical_2025}
T. Humbert, {First Ruelle resonance for an Anosov flow with smooth potential}, Ergodic Theory Dynam. Systems {45} (2025) 2439--2475.

\bibitem{jin_counting_2024}
L. Jin, Z. Tao, {Counting Pollicott--Ruelle resonances for Axiom A flows}, Comm. Math. Phys. {406} (2025) 26.

\bibitem{katok_horseshoe_1983}
A. Katok, {Nonuniform hyperbolicity and structure of smooth dynamical systems}, in \emph{Proceedings of the International Congress of Mathematicians} (Warsaw, 1983), vol.~2, PWN, Warsaw, 1984, 1245--1253.

\bibitem{katok_introduction_1995}
A. Katok, B. Hasselblatt, \emph{Introduction to the Modern Theory of Dynamical Systems}, Encyclopedia of Mathematics and its Applications, vol.~54, Cambridge University Press, Cambridge, 1995.

\bibitem{klapper_rigorous_1995}
I. Klapper, L.~S. Young, {Rigorous bounds on the fast dynamo growth rate involving topological entropy}, Comm. Math. Phys. {173} (1995) 623--646.

\bibitem{ledrappier_variational_1977}
F. Ledrappier, P. Walters, {A relativised variational principle for continuous transformations}, J. London Math. Soc. (2) {16} (1977) 568--576.

\bibitem{lefeuvre_microlocal_2025}
T. Lefeuvre, \emph{Microlocal analysis in hyperbolic dynamics and geometry}, with a contributed chapter by Y. Chaubet, Cours Sp\'ecialis\'es, vol.~32, Soci\'et\'e Math\'ematique de France, Paris, 2025.

\bibitem{livsic_cohomology_1972}
A.~N. Liv\v{s}ic, {Cohomology of dynamical systems}, Math. USSR-Izv. {6} (1972) 1278--1301.

\bibitem{manning_entropy_1979}
A. Manning, {Topological entropy for geodesic flows}, Ann. of Math. (2) {110} (1979) 567--573.

\bibitem{navarro_growth_2026}
V. Navarro-Fern\'andez, {Exponential growth and decay in the ideal induction equation}, {arXiv:2608.05997}.

\bibitem{niebel_entropy_2026}
L. Niebel, {A fast dynamo with zero topological entropy}, {arXiv:2608.02586}.

\bibitem{parry_chebotarov_1986}
W. Parry, M. Pollicott, {The Chebotarov theorem for Galois coverings of Axiom A flows}, Ergodic Theory Dynam. Systems {6} (1986) 133--148.

\bibitem{parry_zeta_1990}
\bysame, \emph{Zeta functions and the periodic orbit structure of hyperbolic dynamics}, Ast\'erisque, vol.~187--188, Soci\'et\'e Math\'ematique de France, Paris, 1990.

\bibitem{rowan_subsequential_2025}
K. Rowan, {A subsequentially fast dynamo on $\mathbb{T}^3$}, Arch. Ration. Mech. Anal. {250} (2026) 100.

\bibitem{vishik_magnetic_1989}
M.~M. Vishik, {Magnetic field generation by the motion of a highly conducting fluid}, Geophys. Astrophys. Fluid Dyn. {48} (1989) 151--167.

\bibitem{zworski_semiclassical_2012}
M. Zworski, \emph{Semiclassical Analysis}, Graduate Studies in Mathematics, vol.~138, American Mathematical Society, Providence, RI, 2012.

\end{thebibliography}

\end{document}